\documentclass[11pt,a4paper]{amsart}
\usepackage[OT1]{fontenc}
\usepackage{amsmath,amssymb,amsthm,mathtools}
\usepackage[margin=23mm]{geometry}
\usepackage[expansion=false]{microtype}
\newtheorem{theorem}{Theorem}[section]
\newtheorem{lemma}[theorem]{Lemma}
\newtheorem{proposition}[theorem]{Proposition}
\newtheorem{corollary}[theorem]{Corollary}
\newtheorem{example}[theorem]{Example}
\newtheorem*{exampleafter}{Example}

\newcommand{\cB}{\mathcal B}
\newcommand{\cP}{\mathcal P}
\newcommand{\cH}{\mathcal H}
\newcommand{\cA}{\mathcal A}
\newcommand{\Sect}{\mathcal S}
\newcommand{\Comp}{\mathfrak C}
\newcommand{\MM}{\mathcal M}
\newcommand{\ess}{\mathrm{ess}}
\title[Multiplicativity and Approximation]{Multiplicativity and Norm Approximation of Pre-Markov Operators between $C_0$-Spaces}
\author[H. Duru]{H\"ulya Duru}
\address{Department of Mathematics, Faculty of Science, Istanbul University, Vezneciler, 34134 Istanbul, T\"urkiye}
\email{hduru@istanbul.edu.tr}
\thanks{Author for correspondence: H\"ulya Duru.}
\author[A. Kitover]{Arkady Kitover}
\address{Department of Mathematics, Community College of Philadelphia, 1700 Spring Garden Street, Philadelphia, PA 19130, USA}
\email{akitover@ccp.edu}
\author[S. \.{I}lter]{Serkan \.{I}lter}
\address{Department of Mathematics, Faculty of Science, Istanbul University, Vezneciler, 34134 Istanbul, T\"urkiye}
\email{ilters@istanbul.edu.tr}
\author[B. Akay]{Bar\i\c{s} Akay}
\address{Department of Mathematics, Faculty of Science, Istanbul University, Vezneciler, 34134 Istanbul, T\"urkiye}
\email{baris.akay@istanbul.edu.tr}
\date{}
\subjclass[2020]{Primary 47B65; Secondary 46E15, 47B48}
\keywords{Pre-Markov operators, positive operators, algebra homomorphisms, multiplicativity, \mbox{norm approximation}}
\begin{document}
\begin{abstract}
We study norm approximation of positive bounded operators $T:C_0(X,\mathbb C)\to C_0(Y,\mathbb C)$ by pre-Markov operators and algebra homomorphisms, where $X,Y$ are nonempty locally compact Hausdorff spaces. Let $\mu_y=T^*\delta_y$ and $\beta(T)=\|\cB_T\|$, where $\cB_T(f,g)=T(fg)-(Tf)(Tg)$. For pre-Markov $T$ with $\beta(T)<1$, we obtain a unique nearest pre-Markov homomorphism at distance $1-\sqrt{1-\beta(T)}$. We characterize extremally disconnected $Y$ by the existence, for every $X$ and pre-Markov $T$ with $m=\inf_y\sup_x\mu_y(\{x\})>0$, of a nearest pre-Markov homomorphism at distance $2(1-m)$. Put $a(y)=\mu_y(X)$. If $a$ is continuous or one of $X,Y$ is paracompact, we obtain the norm distance $\sup_y(|1-a(y)|+a^*(y)-a(y))$ to the nonempty class of pre-Markov operators, where $a^*$ is the upper semicontinuous envelope of $a$. For positive contractions under these hypotheses we construct one pre-Markov operator giving both norm and essential norm distances. For positive weighted composition operators with a continuous proper map we obtain both distances with one operator without the contraction hypothesis. For positive contractions we determine $\beta(T)$ and, if $\beta(T)<1/4$, obtain a unique nearest bounded algebra homomorphism at distance at most $(1-\sqrt{1-4\beta(T)})/2$; the two bounds cannot be improved. For strongly continuous pre-Markov semigroups we prove that the nearest homomorphisms on an initial interval extend uniquely to a strongly continuous semigroup if $\beta(T_t)<1$ on that interval.
\end{abstract}

\maketitle
\enlargethispage{3pt}
\raggedbottom

\section{Introduction}
We study multiplicativity and norm approximation of pre-Markov operators in terms of the topology of locally compact Hausdorff spaces. Let $X,Y$ be nonempty locally compact Hausdorff spaces. For $Z=X,Y$, $C(Z,\mathbb C)$ and $C(Z,\mathbb R)$ denote the spaces of continuous complex-valued and real-valued functions on $Z$, respectively. Let $C_0(Z)=C_0(Z,\mathbb C)$ be the space of functions $f\in C(Z,\mathbb C)$ for which $\{z:|f(z)|\ge\varepsilon\}$ is compact for every $\varepsilon>0$. With $\|f\|_\infty=\sup_{z\in Z}|f(z)|$, $C_0(Z)$ is a complex Banach lattice and a commutative Banach algebra under pointwise multiplication. By \cite{DDLS}, its bidual with the Arens product is a commutative unital algebra; let $e_Z$ denote its identity.

By \cite{DI}, a positive bounded linear operator $T:C_0(X)\to C_0(Y)$ is \emph{pre-Markov} if $T^{**}e_X=e_Y$. We denote the class of such operators by $\cP(X,Y)$ and the class of its algebra homomorphisms by $\cH(X,Y)$. If $X,Y$ are compact, pre-Markov operators are exactly Markov operators. For $Z=X,Y$ and $z\in Z$, let $\delta_z(f)=f(z)$ ($f\in C_0(Z)$). By the Riesz representation theorem \cite{Rudin}, every $\lambda\in C_0(Z)^*$ has a unique finite complex Radon measure, denoted by $\lambda$, with $\lambda(f)=\int_Z f\,\mathrm d\lambda$. For a bounded linear operator $T$, let $\mu_y=T^*\delta_y$, so $(Tf)(y)=\int_X f\,\mathrm d\mu_y$. If $T\ge0$, then $\mu_y\ge0$.

For pre-Markov operators, $\mu_y(X)=1$ for every $y\in Y$. An operator in $\cH(X,Y)$ has $\mu_y=\delta_{h(y)}$, where $h:Y\to X$ is continuous and proper (see \eqref{eq:hom-class}). A map is proper if its inverse images of compact sets are compact. Positivity and the condition $T^{**}e_X=e_Y$ do not imply multiplicativity. The pointwise distances to Dirac measures need not determine the norm distance to pre-Markov homomorphisms, since the pointwise choices need not give a continuous proper map. Thus we study the norm distance, the existence of a nearest homomorphism and its uniqueness. For a positive bounded operator we study the distance to pre-Markov operators, since the values $\mu_y(X)$ need not be equal to one and need not be continuous in $y$.

For bounded linear $T$, let $\cB_T(f,g)=T(fg)-(Tf)(Tg)$ ($f,g\in C_0(X)$), $\beta(T)=\|\cB_T\|$ and $d(T)=\sup\{\|(Tf)(Tg)\|_\infty: \|f\|_\infty,\|g\|_\infty\le1,\ fg=0\}$. Approximately multiplicative functionals and maps were studied in \cite{Johnson,Johnson1988,Jarosz}. Approximation by homomorphisms between algebras of bounded operators is studied in \cite{CHL}. In \cite[Theorem 1, p.~1232]{Kochanek}, the product in the range is replaced by an almost associative bilinear operation. Ulam stability for approximate $*$-homomorphisms between abelian $C^*$-algebras is proved in \cite[Theorem 3.5, pp.~11--12]{AFT}. By \cite[Proposition 3, p.~39]{Jarosz}, if $K$ is compact Hausdorff, $0<\varepsilon<1/10$ and $F:C(K,\mathbb C)\to\mathbb C$ is linear with $\beta(F)\le\varepsilon$, there is a multiplicative linear functional $\chi$ with $\|F-\chi\|\le10\varepsilon$ (including zero). For the constant function $\mathbf1_K=1$ on $K$, if $F(\mathbf1_K)=1$, then $\chi\ne0$. These results do not require positivity. A Gr\"uss inequality for unital $n$-positive maps ($n\ge3$) is given in \cite{MR}.

For pre-Markov operators we obtain a norm distance equality, not only an upper bound. In Lemma~\ref{lem:bilinear-norm} we determine the bilinear norm for measures. If $\beta(T)<1$, each $\mu_y$ for $T\in\cP(X,Y)$ has a unique point of measure greater than $1/2$. In Theorem~\ref{thm:near} we show that the choices of these points give a continuous proper map without additional topological hypotheses on $X,Y$. We obtain a unique nearest pre-Markov homomorphism at distance $1-\sqrt{1-\beta(T)}$ and a lower bound $1+\sqrt{1-\beta(T)}$ for the distances to all other pre-Markov homomorphisms. This separation gives stability of the choice in the operator norm. For $0<r\le1$ we determine distances to $\cA_r=\{S\in\cP(X,Y):\beta(S)\le1-r^2\}$ and the existence of nearest members (Theorems~\ref{thm:M-distance}, \ref{thm:M-equality}). In Theorem~\ref{thm:Q-choice} we obtain norm-continuous retractions on $\{T\in\cP(X,Y):\beta(T)<1\}$.

Approximation by weighted composition operators was studied in \cite{AF,AF2010}. In \cite[Example~3]{BBP}, invertible weighted composition operators on $C_0(\mathbb R)$ for the map $h(x)=x+1$ are studied. In Theorem~\ref{thm:invertible-nearest} we prove that the nearest homomorphism of an invertible pre-Markov operator is invertible if $\beta(T)<1$ and $(1+\|T^{-1}\|)(1-\sqrt{1-\beta(T)})<4$. Under this condition we determine the norm distance to invertible weighted composition operators. The constant $4$ cannot be increased. For each $\varepsilon>0$, in the example after Theorem~\ref{thm:invertible-nearest} we obtain an invertible pre-Markov $T$ with invertible $H_T$ and $\|T-H_T\|<\varepsilon$ for which $\|T^{-n}f\|\to\infty$ for every nonzero $f$, but $\|H_T^{-n}f\|=\|f\|$. We show that the conclusion on $\|T^{-n}f\|$ can fail without the pre-Markov condition. Norm approximation by disjointness preserving operators on Banach lattices is studied in \cite{OT}. By \cite[Lemma 6.3]{AFpre}, if $K$ is compact Hausdorff and $F:C(K,\mathbb C)\to\mathbb C$ satisfies $\|F\|=1$ and $d(F)\le\varepsilon<2/9$, $\varepsilon>0$, its Radon measure $\lambda$ satisfies $|\lambda|(\{x\})\ge(1+\sqrt{1-4\varepsilon})/2$ for some $x\in K$. Lemma 6.4 of \cite{AFpre} concerns approximation by $c\delta_x$ ($c\in\mathbb C$, $x\in K$). For pre-Markov operators we prove in Proposition~\ref{prop:dp-beta} that $8\beta(T)/9\le4d(T)\le\beta(T)$ and $4d(T)=\beta(T)$ for $\beta(T)<1$. Examples show that $d(T)$ does not determine $\beta(T)$ in general and the converse fails.

When $\beta(T)=1$, the existence of a map giving the least distance depends on the topology of $Y$. For operators with $\mu_y$ supported on $q^{-1}(\{y\})$ for a continuous surjection $q:X\to Y$, the existence of a continuous map $h$ with $q\circ h=\operatorname{id}_Y$ affects both norm and essential norm distances. For proper surjections satisfying \eqref{eq:local-q-condition}, we study the existence of such maps giving the least distance. The equivalence of (i) and (ii) in Theorem~\ref{thm:idempotent-conditions} follows from \cite[Proposition 4.5]{BR}. We prove the operator conditions (iii) and (iv) and the norm distance equality under (iii). For general pre-Markov operators we omit the conditions on the supports of $\mu_y$ and determine the topology needed for the norm approximation property. In Theorem~\ref{thm:extremally-disconnected-distance} we prove that $Y$ is extremally disconnected if and only if for every nonempty locally compact Hausdorff space $X$ and $T\in\cP(X,Y)$ with $m=\inf_y\sup_x\mu_y(\{x\})>0$, the norm distance to $\cH(X,Y)$ is a minimum equal to $2(1-m)$. The nearest homomorphism may be unique and the infimum of the distances to all other homomorphisms equal to the least distance. In Theorem~\ref{thm:second-distance-ed}, for a nearest homomorphism $H_h$, we determine this infimum in terms of $t$ for which $\{y:\sup_{x\ne h(y)}\mu_y(\{x\})\ge t\}$ contains a nonempty open set. We characterize when the infimum is a minimum.

For a bounded linear $A:C_0(X)\to C_0(Y)$, let $\|A\|_{\mathrm{ess}}=\inf\{\|A-K\|:K:C_0(X)\to C_0(Y)\text{ is a compact linear operator}\}$. For positive bounded $T$, the value of $\|e_Y-T^{**}e_X\|$ need not give the norm distance to $\cP(X,Y)$ if $a(y)=\mu_y(X)$ is discontinuous. When $\cP(X,Y)\ne\varnothing$, we determine this distance in terms of $a$ and its upper semicontinuous envelope whenever $a$ is continuous or one of $X,Y$ is paracompact (Theorem~\ref{thm:distance-pre-markov}). For positive contractions we obtain one $S\in\cP(X,Y)$ giving both least distances, with a compact operator $K$ of image dimension at most one giving $\|T-S-K\|=\|T-S\|_{\mathrm{ess}}$. For a fixed pair $(X,Y)$ the norm distance equality for all positive contractions implies the essential norm distance equality with the same $S$. For $\|T\|>1$ and continuous $a$, the essential norm distance need not be given by the equality in Theorem~\ref{thm:distance-pre-markov} for positive contractions. For positive weighted composition operators with a continuous proper map, in Theorem~\ref{thm:weighted-distance} we determine both distances and construct one $S$ without the contraction hypothesis. We characterize zero essential norm distance in Corollary~\ref{cor:zero-essential} without topological restrictions and obtain conditions for the two distance equalities in Corollary~\ref{cor:cardinal-distance}. Example~\ref{ex:distance-failure} shows that these equalities can fail.

For positive contractions, $\beta(T)=0$ does not imply that there is a pre-Markov homomorphism at distance less than two from $T$. In Theorem~\ref{thm:contraction-hom}, we determine the bilinear norm in terms of $\mu_y(X)$ and $\sup_x\mu_y(\{x\})$ and obtain a unique nearest bounded algebra homomorphism, including zero, if $\beta(T)<1/4$. The bound on the distance and the constant $1/4$ cannot be improved. For a strongly continuous pre-Markov semigroup, we study compatibility of the choice of nearest homomorphisms with the semigroup identity. In Theorem~\ref{thm:nearest-semigroup}, we prove that the nearest homomorphisms on an initial interval satisfy the semigroup identity on that interval under the stated condition on the measures and extend uniquely to a strongly continuous semigroup on $[0,\infty)$.

\section{Pre-Markov operators and nearest homomorphisms}

We first obtain the measure conditions for pre-Markov operators and their homomorphisms. We then determine the bilinear norm for measures and obtain a unique nearest homomorphism when $\beta(T)<1$.

For $Z=X,Y$ and $E\subseteq Z$, $\mathbf1_E(z)=1$ if $z\in E$ and $\mathbf1_E(z)=0$ otherwise. We denote by $\mathcal L(C_0(X),C_0(Y))$ the space of bounded linear operators, with the operator norm. For $Z=X,Y$, let $C_b(Z,\mathbb R)$ be the space of bounded continuous real-valued functions with the supremum norm. For $u\in C_b(Y,\mathbb R)$, $u^+(y)=\max\{u(y),0\}$.
For a finite complex Radon measure $\lambda$ on $Z$, the total variation norm is
$\|\lambda\|=\sup_{Z=\bigsqcup_{j=1}^n E_j}\sum_{j=1}^n|\lambda(E_j)|=\sup_{\|f\|_\infty\le1}\left|\int_Z f\,\mathrm d\lambda\right|$,
where the first supremum is over all finite Borel partitions $(E_j)_{j=1}^n$ of $Z$ and $f\in C_0(Z)$.
For finite positive Radon measures $\mu,\nu$ on $X$ with $\mu(X)=\nu(X)=1$, and every Borel set $A\subseteq X$:
\begin{equation}\label{eq:two-measure-variation}
 \|\mu-\nu\|\ge| (\mu-\nu)(A)|+|(\mu-\nu)(X\setminus A)|=2|\mu(A)-\nu(A)|.
\end{equation}
For $x\in X$:
\begin{equation}\label{eq:atom-variation}
\|\mu-\delta_x\|=2(1-\mu(\{x\})).
\end{equation}
This follows from $\mu-\delta_x=\mu|_{X\setminus\{x\}}-(1-\mu(\{x\}))\delta_x$.
For $Z=X,Y$, we show that $\langle e_Z,\lambda\rangle=\lambda(Z)$ for $\lambda\in C_0(Z)^*$. Let $\xi_Z\in C_0(Z)^{**}$ be given by $\langle\xi_Z,\lambda\rangle=\lambda(Z)$; $|\lambda(Z)|\le\|\lambda\|$. For $f\in C_0(Z)$, $(f\lambda)(g)=\lambda(fg)$ ($g\in C_0(Z)$). Since $\xi_Z(f\lambda)=\lambda(f)$, $\xi_Z\cdot f=f$. By Arens regularity and Goldstine's theorem \cite{Goldstine}, $\xi_Z\cdot\xi=\xi$ for every $\xi\in C_0(Z)^{**}$. Thus $\xi_Z=e_Z$.
For $Z=X,Y$, $C_c(Z)=C_c(Z,\mathbb C)$ and $C_c(Z,\mathbb R)$ denote the spaces of continuous complex-valued and real-valued functions with compact support. We give $\mathbb N=\{1,2,\ldots\}$ the discrete topology and write $c_0(\mathbb C)=C_0(\mathbb N,\mathbb C)$.
For a finite positive Radon measure $\lambda$ on $Z$, let $\operatorname{supp}\lambda=Z\setminus\bigcup\{U\subseteq Z:U\text{ is open},\ \lambda(U)=0\}$. By \cite{Rudin}:
\begin{equation}\label{eq:regularity}
 \lambda(A)=\sup_{\substack{K\subseteq A\\K\text{ compact}}}\lambda(K)=\inf_{\substack{U\supseteq A\\U\text{ open}}}\lambda(U)
\end{equation}
for every Borel set $A\subseteq Z$.
For every compact $K\subseteq Z\setminus\operatorname{supp}\lambda$, $\lambda(K)=0$. By \eqref{eq:regularity}:
\begin{equation}\label{eq:support-full}
 \lambda(Z\setminus\operatorname{supp}\lambda)=0.
\end{equation}
For $T\ge0$ and $\eta\in C_0(Y)^{*+}$, we show that
\begin{equation}\label{eq:adjoint-measure-integral}
 \langle T^{**}e_X,\eta\rangle=(T^*\eta)(X)=\int_Y\mu_y(X)\,\mathrm d\eta(y).
\end{equation}
Let $\mathcal F=\{f\in C_c(X,\mathbb R):0\le f\le1\}$ and $v(y)=\sup_{f\in\mathcal F}(Tf)(y)$.
For every compact $K\subseteq X$, there is $f\in\mathcal F$ with $f|_K=1$ by \cite{Rudin}. Then $\mu_y(K)\le(Tf)(y)\le\mu_y(X)$. By \eqref{eq:regularity}, $v(y)=\mu_y(X)$.
Since $0\le v\le\|T\|$ and $\{v>t\}=\bigcup_{f\in\mathcal F}\{Tf>t\}$, $v$ is lower semicontinuous and measurable.
For $a,\varepsilon>0$, we choose $n\in\mathbb N$ with $na\ge\|T\|$. For $s_a=a\sum_{j=1}^n\mathbf1_{\{v>ja\}}$, $0\le v-s_a\le a$. By \eqref{eq:regularity}, there are compact sets $K_j\subseteq\{v>ja\}$ with $\eta(\{v>ja\}\setminus K_j)<\varepsilon/(na)$.
By compactness, we choose $f=\max_{1\le i\le m}g_i$, $g_i\in\mathcal F$, such that $K_j\subseteq\{Tf>ja\}$ for $1\le j\le n$. Then
$a\sum_{j=1}^n\mathbf1_{K_j}\le Tf\le v$.
By the choice of $K_j$ and $0\le v-s_a\le a$, $\int_Y v\,\mathrm d\eta-a\eta(Y)-\varepsilon\le\int_Y Tf\,\mathrm d\eta\le\int_Y v\,\mathrm d\eta$.
For $a,\varepsilon\downarrow0$, we obtain $\int_Y v\,\mathrm d\eta=\sup_{f\in\mathcal F}\int_Y Tf\,\mathrm d\eta=\sup_{f\in\mathcal F}(T^*\eta)(f)=(T^*\eta)(X)$.
If $T^{**}e_X=e_Y$, then $\mu_y(X)=\langle T^{**}e_X,\delta_y\rangle=1$ for every $y\in Y$. Conversely, if $\mu_y(X)=1$ for every $y\in Y$, by \eqref{eq:adjoint-measure-integral}, $\langle T^{**}e_X-e_Y,\eta\rangle=0$ for every $\eta\in C_0(Y)^{*+}$. Hence $T^{**}e_X=e_Y$.
Thus, for $T\ge0$, we obtain $T\in\mathcal P(X,Y)\iff\mu_y(X)=1$ ($y\in Y$). In this case, $\|T\|=1$.
For $T,S\in\mathcal L(C_0(X),C_0(Y))$, let $\nu_y=S^*\delta_y$. Then
\begin{equation}\label{eq:operator-measures-norm}
 \|T-S\|=\sup_{y\in Y}\|\mu_y-\nu_y\|.
\end{equation}

A bilinear map is compact if the image of the product of the closed
unit balls has compact closure.
We show that
\begin{equation}\label{eq:hom-class}
 \cH(X,Y)=\{H_h:h:Y\to X\text{ is continuous and proper}\},\quad H_hf=f\circ h.
\end{equation}
For $H\in\cH(X,Y)$ and $y\in Y$, let $\chi=H^*\delta_y$.
Then $\chi\ge0$, $\chi(X)=1$ and $\chi(fg)=\chi(f)\chi(g)$ for $f,g\in C_0(X)$.
By \eqref{eq:support-full}, $\operatorname{supp}\chi\ne\varnothing$.
Suppose that $x_1,x_2\in\operatorname{supp}\chi$ and $x_1\ne x_2$.
For disjoint open neighborhoods $U_i$ of $x_i$ ($i=1,2$), by \cite{Rudin}, there are $f_i\in C_c(X,\mathbb R)$ with $0\le f_i\le1$,
$f_i(x_i)=1$ and $\operatorname{supp}f_i\subseteq U_i$ ($i=1,2$).
Then $0=\chi(f_1f_2)=\chi(f_1)\chi(f_2)>0$.
Thus we obtain $\operatorname{supp}\chi=\{x\}$ for some $x\in X$.
By \eqref{eq:support-full}, $\chi=\delta_x$. We set $h(y)=x$. For $y_0\in Y$ and an open neighborhood $V$ of $h(y_0)$, we choose $f\in C_c(X)$ with $f(h(y_0))=1$ and $\operatorname{supp}f\subseteq V$. Then $y_0\in\{y:|(Hf)(y)|>1/2\}\subseteq h^{-1}(V)$. Thus $h$ is continuous.
For each compact $K\subseteq X$, we choose $f\in C_c(X)$ with $f|_K=1$. Then $h^{-1}(K)\subseteq\{y:(Hf)(y)=1\}$. Thus $h$ is proper. Conversely, for a continuous proper map $h:Y\to X$, $\{y:|f(h(y))|\ge\varepsilon\}=h^{-1}(\{x:|f(x)|\ge\varepsilon\})$ for $f\in C_0(X)$ and $\varepsilon>0$. Thus $H_hf\in C_0(Y)$. Since $H_h^*\delta_y=\delta_{h(y)}$, $H_h\in\mathcal H(X,Y)$.
By \eqref{eq:atom-variation} and \eqref{eq:operator-measures-norm}, for $T\in\cP(X,Y)$ and $H_h\in\cH(X,Y)$:
\begin{equation}\label{eq:norm-h}
 \|T-H_h\|=2\left(1-\inf_{y\in Y}\mu_y(\{h(y)\})\right).
\end{equation}
For $0<r\le1$, let $p_r=(1+r)/2$. Then $\mathcal A_1=\mathcal H(X,Y)$.
For $T\ge0$, a continuous map $q:X\to Y$ and $y\in Y$, let $F=q^{-1}(\{y\})$. By \eqref{eq:support-full}, $\operatorname{supp}\mu_y\subseteq F\iff\mu_y(X\setminus F)=0$. These conditions are equivalent to $(Tf)(y)=0$ for every $f\in C_0(X)$ with $f|_F=0$.

If $\mu_y(X\setminus F)>0$, by \eqref{eq:regularity} and \cite{Rudin}, we choose a compact $K\subseteq X\setminus F$ with $\mu_y(K)>0$ and $f\in C_c(X,\mathbb R)$ with $0\le f\le1$, $f|_K=1$ and $\operatorname{supp}f\subseteq X\setminus F$. Then $(Tf)(y)\ge\mu_y(K)>0$.

Conversely, if $\mu_y(X\setminus F)=0$ and $f|_F=0$, then $(Tf)(y)=0$.

For a finite positive Radon measure $\mu$ on $X$, let $m(\mu)=\sup_{x\in X}\mu(\{x\})$ and $\cB_\mu(f,g)=\mu(fg)-\mu(f)\mu(g)$ ($f,g\in C_0(X)$).

\begin{lemma}\label{lem:bilinear-norm}
Let $\mu$ be a positive Radon measure on $X$ with $\mu(X)=1$. Then $\|\cB_\mu\|=1-\bigl(\max\{0,2m(\mu)-1\}\bigr)^2$.
\end{lemma}
\begin{proof}
We extend $\cB_\mu$ to $L^2(\mu)\times L^2(\mu)$. For $f\in L^2(\mu)$, $D(f)=\mu(|f|^2)-|\mu(f)|^2=\|f-\mu(f)\mathbf1_X\|_{L^2(\mu)}^2$.
By the Cauchy--Schwarz inequality, $|\cB_\mu(f,g)|\le D(f)^{1/2}D(g)^{1/2}$. Since $\cB_\mu(f,\overline f)=D(f)$, we obtain $\|\cB_\mu\|=\sup_{\|f\|_\infty\le1}D(f)$, where $f\in C_0(X)$.
For a finite measurable partition $(E_j)_{j=1}^n$ of $X$, we take $f=\sum_{j=1}^n z_j\mathbf1_{E_j}$ with $|z_j|\le1$, and $a_j=\mu(E_j)$. For each $j$, with $b=\sum_{i\ne j}a_i z_i$ and $c=\sum_{i\ne j}a_i|z_i|^2-|b|^2$, $D(f)=a_j(1-a_j)|z_j|^2-2a_j\operatorname{Re}(z_j\overline b)+c\le a_j(1-a_j)+2a_j|b|+c$.

Let $f^{(0)}=f$. For $1\le j\le n$, with $b=\mu(f^{(j-1)}\mathbf1_{X\setminus E_j})$, there is $w_j\in\mathbb C$ with $|w_j|=1$ and $w_j\overline b=-|b|$. We set $f^{(j)}=f^{(j-1)}+(w_j-z_j)\mathbf1_{E_j}$. Then $D(f^{(j-1)})\le D(f^{(j)})$ for $1\le j\le n$. Thus $D(f)\le D(f^{(n)})$.
For $f\in L^\infty(\mu)$ with $\|f\|_{L^\infty}\le1$, there are Borel simple functions $f_n$ with $|f_n|\le1$ and $\|f_n-f\|_{L^2}\le1/n$. Then $D(f_n)\to D(f)$.
There are simple functions $u_n$ with $|u_n|=1$ and $D(f_n)\le D(u_n)$. Since $D(u)=1-|\mu(u)|^2$ for $|u|=1$ $\mu$-a.e., $\sup_{\|f\|_{L^\infty}\le1}D(f)=1-\inf_{|u|=1\;\mu\text{-a.e.}}|\mu(u)|^2$, where $f,u\in L^\infty(\mu)$.
Let $m=m(\mu)$. If $m>1/2$, we choose $x_0\in X$ with $\mu(\{x_0\})>1/2$. Since $\mu(\{x\})\le1-\mu(\{x_0\})<1/2$ for $x\ne x_0$, $\mu(\{x_0\})=m$.
For $m>1/2$ and $|u|=1$ $\mu$-a.e., $|\mu(u)|\ge m-(1-m)=2m-1$. We obtain equality for $u=2\mathbf1_{\{x_0\}}-1$.

Suppose $m\le1/2$. For each Borel atom $A$ of $\mu$, by \eqref{eq:regularity}, there is a compact $K\subseteq A$ with $\mu(K)>0$. If $\mu(\{x\})=0$ for every $x\in K$, there are open sets $U_x\ni x$ with $\mu(U_x)<\mu(A)$. Then $\mu(A\cap U_x)=0$. By compactness, there are $x_1,\ldots,x_n\in K$ with $K\subseteq\bigcup_{j=1}^n U_{x_j}$. Then $0<\mu(K)\le\sum_{j=1}^n\mu(A\cap U_{x_j})=0$. Thus $\mu(\{x\})=\mu(A)$ for some $x\in K$.
Let $P=\{x\in X:\mu(\{x\})>0\}$. Since $P=\bigcup_{n\ge1}\{x:\mu(\{x\})\ge1/n\}$ and $\operatorname{card}\{x:\mu(\{x\})\ge1/n\}\le n$, $P$ is at most countable and $\mu|_{X\setminus P}$ is atomless.
For $0<\varepsilon<1/2$, there is a finite $F\subseteq P$ with $\mu(P\setminus F)<\varepsilon$. By \cite{Fremlin}, we choose a finite Borel partition $(F_i)_{i=1}^l$ of $X\setminus P$ with $\mu(F_i)\le\varepsilon$. Together with $\{x\}$, $x\in F$, and $P\setminus F$, the sets $F_i$ give a finite Borel partition $(E_j)_{j=1}^n$ of $X$ with $\mu(E_j)\le1/2$.

For $a_1,\ldots,a_n\ge0$, let $A_n=\sum_{j=1}^n a_j$ and $M_n=\max_{1\le j\le n}a_j$. We show by induction that $\{ |\sum_{j=1}^n a_jz_j|:|z_j|=1\ (1\le j\le n)\}=[\max\{0,2M_n-A_n\},A_n]$. For $n=1$, the equality holds. Suppose it holds for $n$ and write $l=\max\{0,2M_n-A_n\}$. For $s=\sum_{j=1}^n a_jz_j$ with $|s|=t$, $\{|s+a_{n+1}z|:|z|=1\}=[|t-a_{n+1}|,t+a_{n+1}]$. Thus $\bigcup_{l\le t\le A_n}[|t-a_{n+1}|,t+a_{n+1}]=[\max\{0,2M_{n+1}-A_{n+1}\},A_{n+1}]$. The union is the image of $[l,A_n]\times[0,1]$ under the continuous map $(t,s)\mapsto(1-s)|t-a_{n+1}|+s(t+a_{n+1})$.
For $a_j=\mu(E_j)$, $A_n=1$ and $M_n\le1/2$. Hence there are $z_j\in\mathbb C$ with $|z_j|=1$ and $\sum_{j=1}^n a_jz_j=0$. For $u=\sum_{j=1}^n z_j\mathbf1_{E_j}$, $|u|=1$ and $\mu(u)=0$.

For a Borel set $E\subseteq X$ and $\varepsilon>0$, by \eqref{eq:regularity}, there are a compact set $K$ and an open set $U$ with $K\subseteq E\subseteq U$ and $\mu(U\setminus K)<\varepsilon$. By \cite{Rudin}, there is $\varphi\in C_c(X,\mathbb R)$ with $0\le\varphi\le1$, $\varphi|_K=1$ and $\operatorname{supp}\varphi\subseteq U$. Then
\begin{equation}\label{eq:L2-indicator}
 \|\varphi-\mathbf1_E\|_{L^2(\mu)}^2\le\mu(U\setminus K)<\varepsilon.
\end{equation}
For a simple function $s=\sum_{j=1}^n c_j\mathbf1_{E_j}$ with Borel sets $E_j$, by \eqref{eq:L2-indicator}, there are $\varphi_j\in C_c(X)$ such that $\|s-\sum_{j=1}^n c_j\varphi_j\|_{L^2(\mu)}<\varepsilon$. Thus $C_c(X)$ is dense in $L^2(\mu)$.
For $u\in L^\infty(\mu)$ with $\|u\|_{L^\infty}\le1$, we choose $v_n\in C_c(X)$ with $\|v_n-u\|_{L^2(\mu)}\to0$. For $w_n=v_n/\max\{1,|v_n|\}$, $w_n\in C_c(X)$, $\|w_n\|_\infty\le1$ and $\|w_n-u\|_{L^2(\mu)}\le\|v_n-u\|_{L^2(\mu)}\to0$.
By continuity of $D$ in $L^2(\mu)$, we obtain $\|\cB_\mu\|=\sup_{\|f\|_{L^\infty}\le1}D(f)=1-(\max\{0,2m-1\})^2$, where $f\in L^\infty(\mu)$.
\end{proof}
The condition $\mu(X)=1$ in Lemma~\ref{lem:bilinear-norm} is necessary: for $\mu=\frac12\delta_x$, $\|\cB_\mu\|=\frac14$ while $1-(\max\{0,2m(\mu)-1\})^2=1$. Theorem~\ref{thm:contraction-hom} concerns $\mu(X)\le1$.

\begin{proposition}\label{prop:dp-beta}
For $T\in\cP(X,Y)$, $\frac89\beta(T)\le4d(T)\le\beta(T)$. If $\beta(T)<1$, then $4d(T)=\beta(T)$. The coefficient $8/9$ cannot be increased and the coefficient $1$ cannot be reduced.
\end{proposition}
\begin{proof}
For a positive Radon measure $\mu$ with $\mu(X)=1$, let $d(\mu)=\sup_{A\text{ Borel}}\mu(A)(1-\mu(A))$. We first show that $d(T)=\sup_{y\in Y}d(\mu_y)$. If $fg=0$ and $\|f\|_\infty,\|g\|_\infty\le1$, the Borel set $A=\{f\ne0\}$ gives $|\mu_y(f)\mu_y(g)|\le\mu_y(A)(1-\mu_y(A))$. Conversely, for each Borel $A$ and $\varepsilon>0$, by \eqref{eq:regularity} we choose compact sets $K\subseteq A$, $L\subseteq X\setminus A$ with $\mu_y(A\setminus K),\mu_y((X\setminus A)\setminus L)<\varepsilon$. By \cite{Rudin}, there are $f,g\in C_c(X,\mathbb R)$ with $0\le f,g\le1$, $f|_K=g|_L=1$ and disjoint supports. Hence $d(T)\ge\mu_y(K)\mu_y(L)$, and letting $\varepsilon\downarrow0$ gives the equality.

Let $m=m(\mu)$. If $m>1/2$, there is $x\in X$ with $\mu(\{x\})=m$. For each Borel $A$, $\mu(A)\in[0,1-m]\cup[m,1]$. Taking $A=\{x\}$ gives $d(\mu)=m(1-m)$. By Lemma~\ref{lem:bilinear-norm}, $4d(\mu)=\|\cB_\mu\|$. If $m\le1/2$, we take the finite Borel partition $(E_j)_{j=1}^n$ from the proof of Lemma~\ref{lem:bilinear-norm}, with $\mu(E_j)\le1/2$. If some $\mu(E_j)\ge1/3$, take $A=E_j$. Otherwise let $k=\min\{i\in\{1,\ldots,n\}:\sum_{j=1}^i\mu(E_j)\ge1/3\}$ and take $A=\bigcup_{j=1}^k E_j$. Then $1/3\le\mu(A)\le2/3$. Thus $2/9\le d(\mu)\le1/4$, and $\|\cB_\mu\|=1$ by Lemma~\ref{lem:bilinear-norm}.
With $\beta(T)=\sup_{y\in Y}\|\cB_{\mu_y}\|$, we obtain both inequalities. If $\beta(T)<1$, Lemma~\ref{lem:bilinear-norm} gives $m(\mu_y)>1/2$ for all $y\in Y$, so $4d(T)=\beta(T)$.
To show that the coefficients cannot be improved, for $Y$ a singleton we take $\mu=(\delta_1+\delta_2+\delta_3)/3$ on $X=\{1,2,3\}$ and $\mu=(\delta_1+\delta_2)/2$ on $X=\{1,2\}$. In both cases $\beta(T)=1$, while $4d(T)=8/9$ and $4d(T)=1$, respectively.
\end{proof}
The next two measures show why $d(T)$ does not determine $\beta(T)$. The scalar example at the end shows the need for the pre-Markov assumption in Proposition~\ref{prop:dp-beta}.

For $Y=\{y\}$ and $X=\{1,2,3\}$, the measures $\frac23\delta_1+\frac13\delta_2$ and $\frac13(\delta_1+\delta_2+\delta_3)$ give $d(T)=2/9$ for $(Tf)(y)=\int_X f\,\mathrm d\mu$ in both cases, but $\beta(T)=8/9$ and $\beta(T)=1$, respectively. For $Y=\{y\}$ and $(Tf)(y)=\frac12f(x)$, $d(T)=0$ and $\beta(T)=1/4$, so the pre-Markov condition cannot be omitted from the lower inequality.

For $T\in\cP(X,Y)$, by Lemma~\ref{lem:bilinear-norm}, $\beta(T)=\sup_{y\in Y}\|\cB_{\mu_y}\|\le1$. Let $r(T)=\sqrt{1-\beta(T)}$ and $\gamma(\mu)=\max\{0,2m(\mu)-1\}$ for positive Radon measures $\mu$ with $\mu(X)=1$. Then
\begin{equation}\label{eq:gamma-r}
 r(T)=\inf_{y\in Y}\gamma(\mu_y).
\end{equation}
Let $\cP_{<1}=\{T\in\cP(X,Y):\beta(T)<1\}$.

For $T\in\cP(X,Y)$, suppose that $h:Y\to X$ satisfies
\begin{equation}\label{eq:atom-map}
 \mu_y(\{h(y)\})>1/2\qquad(y\in Y).
\end{equation}
For $y_0\in Y$ and an open neighborhood $V$ of $h(y_0)$, we choose $f\in C_c(X,\mathbb R)$ with $0\le f\le1$, $f(h(y_0))=1$ and $\operatorname{supp}f\subseteq V$. Then $y_0\in\{y:(Tf)(y)>1/2\}\subseteq h^{-1}(V)$. Thus $h$ is continuous.
For a compact $K\subseteq X$, there is $g\in C_c(X,\mathbb R)$ with $0\le g\le1$ and $g|_K=1$. Then $h^{-1}(K)\subseteq\{y:(Tg)(y)\ge1/2\}$. Thus $h$ is proper.

The condition $\beta(T)<1$ gives a lower bound greater than $1/2$ on the measures of the chosen points. We obtain a continuous proper map by the argument above. We now determine the distance to the homomorphism given by this map and the distances to all other homomorphisms.

\begin{theorem}\label{thm:near}
If $T\in\cP_{<1}$, there is a unique $H_h\in\cH(X,Y)$ with $\|T-H_h\|=\allowbreak\min_{G\in\cH(X,Y)}\|T-G\|=1-r(T)$.
\end{theorem}
\begin{proof}
We write $r=r(T)>0$. By Lemma~\ref{lem:bilinear-norm}, for each $y\in Y$, there is a unique $h(y)\in X$ with $\mu_y(\{h(y)\})\ge p_r>1/2$. By the argument after \eqref{eq:atom-map} and \eqref{eq:hom-class}, $H_h\in\cH(X,Y)$. By \eqref{eq:gamma-r} and \eqref{eq:norm-h}, we obtain $\|T-H_h\|=2(1-\inf_{y\in Y}\mu_y(\{h(y)\}))=1-r$.
For $H_k\in\cH(X,Y)$ with $H_k\ne H_h$, we choose $y_0\in Y$ with $k(y_0)\ne h(y_0)$. By \eqref{eq:norm-h}, we have $\|T-H_k\|\ge2(1-\mu_{y_0}(\{k(y_0)\}))\ge2p_r=1+r>1-r=\|T-H_h\|$.
\end{proof}
For $T\in\cP_{<1}$, we denote by $H_T$ and $h_T$ the operator and map given in Theorem~\ref{thm:near}.

The next example gives a unique nearest homomorphism, but $\inf_y\sup_x\mu_y(\{x\})$ is not a value of $y\mapsto\sup_x\mu_y(\{x\})$.

\begin{example}\label{ex:unique-homomorphism}
Let $Y=\mathbb N$, $X=\mathbb N\times\{0,1\}$ and $q(n,j)=n$. Take the operator $T:C_0(X)\to c_0(\mathbb C)$ given by $(Tf)(n)=(\frac34+\frac1{8n})f(n,0)+(\frac14-\frac1{8n})f(n,1)$. Then $T\in\cP_{<1}$, $(H_Tf)(n)=f(n,0)$, $\beta(T)=3/4$ and $\|T-H_T\|=1/2$.
\end{example}
\begin{proof}
For $f\in C_0(X)$, $|(Tf)(n)|\le\max_{j=0,1}|f(n,j)|\to0$. Since $T\ge0$ and $\mu_n(X)=1$, $T\in\cP(X,Y)$. By Lemma~\ref{lem:bilinear-norm}, $\beta(T)=\sup_{n\ge1}4(\frac34+\frac1{8n})(\frac14-\frac1{8n})=3/4$. By Theorem~\ref{thm:near}, we obtain $\|T-H_T\|=1/2$ and $h_T(n)=(n,0)$.
\end{proof}

If $T$ in Theorem~\ref{thm:near} is invertible, we study conditions for $H_T$ to be invertible and the distance to invertible weighted composition operators. For a homeomorphism $k:Y\to X$ and $w\in C(Y,\mathbb C)$ with $0<\inf_y|w(y)|\le\sup_y|w(y)|<\infty$, take $(wH_k)f=w(f\circ k)$. Let $\mathcal W(X,Y)$ be the class of these operators.

\begin{theorem}\label{thm:invertible-nearest}
Let $T\in\cP_{<1}$ be invertible. If $(1+\|T^{-1}\|)(1-r(T))<4$, then $H_T$ is invertible and $h_T$ is a homeomorphism. In this case
\[
\min_{W\in\mathcal W(X,Y)}\|T-W\|=\|T-p_{r(T)}H_T\|=(1-r(T))/2.
\]
The constant $4$ cannot be increased.
\end{theorem}
\begin{proof}
Let $r=r(T)$, $p=p_r$ and $q=1-p$. By the proof of Theorem~\ref{thm:near}, $\mu_y(\{h_T(y)\})\ge p$ for every $y$ and $\inf_y\sup_x\mu_y(\{x\})=p$. Suppose $h_T(Y)\ne X$. Since $h_T$ is proper, $h_T(Y)$ is closed. We choose $x\in X\setminus h_T(Y)$ and $f\in C_c(X,\mathbb R)$ with $0\le f\le1$, $f(x)=1$ and $\operatorname{supp}f\subseteq X\setminus h_T(Y)$. Then $0\le Tf\le q$. For $\nu=(T^{-1})^*\delta_x$ we have $\nu(Y)=1$ by $T^{**}e_X=e_Y$. Since $T\overline g=\overline{Tg}$, $\nu=\overline\nu$. For its positive part $\nu^+$,
$1=\nu(Tf)\le q\nu^+(Y)=q(1+\|\nu\|)/2\le q(1+\|T^{-1}\|)/2<1$.
Hence $h_T$ is surjective and $\|H_Tg\|_\infty=\|g\|_\infty$ for every $g\in C_0(X)$.
For $s\in[0,1]$, put $A_s=(1-s)H_T+sT$. Since $\|T-H_T\|=1-r$, we have $\|A_sg\|_\infty\ge r\|g\|_\infty$. The set of $s$ for which $A_s$ is invertible is open and closed in $[0,1]$: for invertible $A_s$, $\|A_s^{-1}\|\le1/r$, so $A_t$ is invertible if $\|A_t-A_s\|<r$. Since $A_1=T$, $H_T=A_0$ is invertible. As $H_T$ is surjective, $h_T$ is injective. Hence the continuous proper map $h_T$ is a homeomorphism.
For $W=wH_k\in\mathcal W(X,Y)$, we obtain by \eqref{eq:operator-measures-norm}
$\|T-W\|=\sup_y(1-\mu_y(\{k(y)\})+|\mu_y(\{k(y)\})-w(y)|)\ge1-p$.
For $W=pH_T$, $\mu_y(\{h_T(y)\})\ge p$ gives $\|T-W\|=1-p$. Thus we obtain the norm distance equality.
For $X=Y=\{1,2\}$ and $0<q<1/2$, we take $T(z_1,z_2)=(z_1,(1-q)z_1+qz_2)$. Then $T\in\cP_{<1}$, $r(T)=1-2q$ and $H_T(z_1,z_2)=(z_1,z_1)$ is not invertible. Since $T^{-1}(z_1,z_2)=(z_1,(z_2-(1-q)z_1)/q)$, we obtain $\|T^{-1}\|=2/q-1$. Thus $(1+\|T^{-1}\|)(1-r(T))=4$.
\end{proof}

For a weighted composition operator $W=wH_h$ as in \cite[Example~3]{BBP}, $W\in\cP(\mathbb R,\mathbb R)$ if and only if $w=1$. In this case $\|W^nf\|=\|f\|$ for every $n\in\mathbb Z$. In the next example we obtain an invertible pre-Markov operator $T$ for which $\|T^{-n}f\|\to\infty$ for every nonzero $f$. We show that this conclusion can fail without the pre-Markov condition, with the same norm distances to pre-Markov homomorphisms and invertible weighted composition operators.

\begin{exampleafter}
For $0<q<1/8$, put $p=1-q$ and let $Uf(x)=f(x+1)$ for $f\in C_0(\mathbb R)$. Take $T=pI+qU$ and $A=(1+q)I+qU$. Both operators are positive and invertible, but only $T$ is pre-Markov. Then $\beta(T)=4pq$, $H_T=I$ and $\beta(A)\le6q+4q^2<1$, with $I$ the unique nearest pre-Markov homomorphism to $A$. We have $\|T-I\|=\|A-I\|=2q$ and
\[
\min_{W\in\mathcal W(\mathbb R,\mathbb R)}\|T-W\|=\min_{W\in\mathcal W(\mathbb R,\mathbb R)}\|A-W\|=q.
\]
For each nonzero $f\in C_0(\mathbb R)$,
\[
\|T^{-n}f\|\to\infty,\quad \|H_T^{-n}f\|=\|f\|,\quad \|A^{-n}f\|\le\|f\|,
\]
and $\inf_{\|f\|=1}\|T^{-n}f\|=1$ for every $n\ge1$.
\end{exampleafter}
\begin{proof}
We have $T^*\delta_x=p\delta_x+q\delta_{x+1}$, so $T$ is pre-Markov. By Lemma~\ref{lem:bilinear-norm}, $\beta(T)=4pq$ and $r(T)=p-q$. Since $p>q$, $T$ is invertible with $\|T^{-1}\|\le1/(p-q)$ and $(1+\|T^{-1}\|)(1-r(T))<4$. By Theorems~\ref{thm:near} and \ref{thm:invertible-nearest}, we obtain $H_T=I$ and both norm distance equalities for $T$.
For $0\le k\le n$, let $a_{n,k}=\binom nk p^{n-k}q^k$ and put $a_{n,-1}=a_{n,n+1}=0$. Since $a_{n,k+1}\ge a_{n,k}$ if and only if $k\le nq-p$ for $0\le k<n$, we obtain $\|T^n(I-U)\|\le\sum_{k=0}^{n+1}|a_{n,k}-a_{n,k-1}|=2\max_k a_{n,k}$. For $0\le k\le n$, $a_{n,k}=(2\pi)^{-1}\int_0^{2\pi}(p+qe^{it})^ne^{-ikt}\,dt$. Thus for $0<\eta<\pi$, $a_{n,k}\le\eta/\pi+\max_{\eta\le t\le2\pi-\eta}|p+qe^{it}|^n$. Since $|p+qe^{it}|<1$ for $0<t<2\pi$, for $n\to\infty$ and then $\eta\downarrow0$ we obtain $\max_k a_{n,k}\to0$. Since $f\in C_0(\mathbb R)$, $Uf=f$ implies $f=0$. For $f\ne0$, we have $0<\|(I-U)f\|\le\|T^n(I-U)\|\|T^{-n}f\|$ and conclude $\|T^{-n}f\|\to\infty$. Since $T^n$ is pre-Markov, $\|T^n\|=1$ and $\inf_{\|f\|=1}\|T^{-n}f\|=1/\|T^n\|=1$.

For $A$, $A^*\delta_x=(1+q)\delta_x+q\delta_{x+1}$, $A^{**}e_{\mathbb R}=(1+2q)e_{\mathbb R}$ and $\|A-I\|=2q$. Since $1+q>q$, $A$ is invertible with $\|A^{-1}\|\le1$. For $\|f\|,\|g\|\le1$, we have $\|\cB_A(f,g)\|\le\|(A-I)(fg)\|+\|(Af-f)Ag\|+\|f(Ag-g)\|\le\|A-I\|(2+\|A\|)$. Thus $\beta(A)\le6q+4q^2$. If $H_h\ne I$, we choose $x$ with $h(x)\ne x$ and obtain $\|A-H_h\|\ge\|(1+q)\delta_x+q\delta_{x+1}-\delta_{h(x)}\|\ge2$. Thus $I$ is the unique nearest pre-Markov homomorphism to $A$. For $W=wH_h\in\mathcal W(\mathbb R,\mathbb R)$, by \eqref{eq:operator-measures-norm}, $\|A-W\|\ge q$, and $\|A-(1+q)I\|=q$.
\end{proof}

For general pre-Markov operators we next study the existence of a continuous proper map.

\begin{theorem}\label{thm:top}
These conditions are equivalent:
\begin{enumerate}
\item[(i)] There is a continuous proper map $h:Y\to X$.
\item[(ii)] $\cH(X,Y)\ne\varnothing$.
\item[(iii)] $\cP_{<1}\ne\varnothing$.
\end{enumerate}
If these conditions fail, then for each $T\in\cP(X,Y)$, $\beta(T)=1$ and there is $y\in Y$ with $\mu_y(\{x\})\le1/2$ for every $x\in X$.
\end{theorem}
\begin{proof}
By \eqref{eq:hom-class}, (i) and (ii) are equivalent. $H\in\cH(X,Y)\Rightarrow\beta(H)=0$. By Theorem~\ref{thm:near}, we obtain (ii) from (iii).
If (iii) fails, we have $\beta(T)=1$ for every $T\in\cP(X,Y)$. Suppose that for each $y\in Y$ there is $h(y)\in X$ with $\mu_y(\{h(y)\})>1/2$. By the argument after \eqref{eq:atom-map}, we obtain a continuous proper map $h$, a contradiction to the failure of (i).
\end{proof}

The existence of a pre-Markov operator does not imply the existence of a pre-Markov algebra homomorphism. The next example shows that the proper-map condition in Theorem~\ref{thm:top}(i) can fail with $\cP(X,Y)\ne\varnothing$.

\begin{example}\label{ex:c0-R}
$\cP(\mathbb N,\mathbb R)\ne\varnothing$ and $\cH(\mathbb N,\mathbb R)=\varnothing$.
For $k\in\mathbb Z$, take the function $\varphi_k(t)=\max\{0,1-|t-k|\}$, with $\iota(k)=2k+1$ if $k\ge0$ and $\iota(k)=2|k|$ if $k<0$.
For $x\in c_0(\mathbb C)$, set $(Tx)(t)=\sum_{k\in\mathbb Z}\varphi_k(t)x_{\iota(k)}$. For $t\in[k,k+1]$, $(Tx)(t)=(k+1-t)x_{\iota(k)}+(t-k)x_{\iota(k+1)}$.
Since $\iota(k)\to\infty$ as $|k|\to\infty$ and $|(Tx)(t)|\le\max\{|x_{\iota(k)}|,|x_{\iota(k+1)}|\}$, $Tx\in C_0(\mathbb R)$.
For $t\in[k,k+1]$, $\mu_t=(k+1-t)\delta_{\iota(k)}+(t-k)\delta_{\iota(k+1)}$. Thus $T\ge0$, $\mu_t(\mathbb N)=1$ and $T\in\cP(\mathbb N,\mathbb R)$.
Every continuous map $h:\mathbb R\to\mathbb N$ is constant and is not proper. By Theorem~\ref{thm:top}, $\cH(\mathbb N,\mathbb R)=\varnothing$ and $\beta(T)=1$.
\end{example}

The next example shows that $\beta(T)<1$ and a Markov extension to the one-point compactifications do not imply the existence of a pre-Markov homomorphism.

\begin{example}\label{ex:markov-extension-R}
Let $\mathbb N^*=\mathbb N\cup\{\infty_X\}$ and $\mathbb R^*=\mathbb R\cup\{\infty_Y\}$ be the one-point compactifications. For $\varphi(t)=\max\{0,1-|t|\}$, take the operator $M:C(\mathbb N^*,\mathbb C)\to C(\mathbb R^*,\mathbb C)$ given by $(Mg)(t)=\varphi(t)g(1)+(1-\varphi(t))g(\infty_X)$ for $t\in\mathbb R$ and $(Mg)(\infty_Y)=g(\infty_X)$. Then $M\ge0$ and $M\mathbf1_{\mathbb N^*}=\mathbf1_{\mathbb R^*}$. Its restriction $A:c_0(\mathbb C)\to C_0(\mathbb R)$ satisfies $(Ax)(t)=\varphi(t)x_1$. $A\ge0$, $\|A\|=1$ and $\langle A^{**}e_X,\delta_t\rangle=\varphi(t)=0$ for $|t|\ge1$. Thus $A\notin\cP(\mathbb N,\mathbb R)$. Since $\cB_A(x,z)=x_1z_1\varphi(1-\varphi)$, $\beta(A)=1/4$ and $\cB_A$ is compact. By Example~\ref{ex:c0-R}, $\cH(\mathbb N,\mathbb R)=\varnothing$.
\end{example}

We show that positivity and the condition $A^{**}e_X=e_Y$ cannot be omitted separately.
For $X=Y=\{1,2\}$, take $A(z_1,z_2)=(z_1,0)$. Then $A\ge0$, $\|A\|=1$, $\beta(A)=0$ and $A(1,1)\ne(1,1)$. For $G_1(z_1,z_2)=(z_1,z_1)$ and $G_2(z_1,z_2)=(z_1,z_2)$, $G_1,G_2\in\cH(X,Y)$ and $\|A-G_1\|=\|A-G_2\|=1$. Since $(A-G)(1,1)=(0,-1)$ for every $G\in\cH(X,Y)$, $\min_{G\in\cH(X,Y)}\|A-G\|=1$.
Thus $A^{**}e_X=e_Y$ fails and both the distance equality and uniqueness in Theorem~\ref{thm:near} fail for this $A$ with $\beta(A)=0$.
For $0<a<(\sqrt2-1)/2$, take $L:C(\{1,2\},\mathbb C)\to\mathbb C$ given by $L(z_1,z_2)=(1+a)z_1-az_2$. Then $L(1,1)=1$, $L\not\ge0$ and $\cB_L(z,w)=-a(1+a)(z_1-z_2)(w_1-w_2)$. Hence $\beta(L)=4a(1+a)<1$.
$\|L-\delta_1\|=2a$ and $\|L-\delta_2\|=2(1+a)$. Since $(1-2a)^2>1-\beta(L)$, $\min_{i=1,2}\|L-\delta_i\|<1-\sqrt{1-\beta(L)}$.
The operator $L$ preserves the unit but is not positive; the distance equality in Theorem~\ref{thm:near} fails.

\section{Multiplicativity and norm inequalities}
In Theorem~\ref{thm:near} we obtained a unique nearest pre-Markov homomorphism for each $T\in\cP_{<1}$. To study the dependence of this homomorphism on $T$, we first give a lower bound on the distance between operators with different nearest homomorphisms in terms of their values of $r$. This gives stability of the choice in the operator norm.

\begin{proposition}\label{prop:sep}
If $T,S\in\cP_{<1}$ and $H_T\ne H_S$, then $\|T-S\|\ge r(T)+r(S)$. For every $r,s\in(0,1]$, equality holds for some $T,S\in\cP_{<1}$, $X=Y=\mathbb N$, with $r(T)=r$ and $r(S)=s$.
\end{proposition}
\begin{proof}
For $r=r(T)$ and $s=r(S)$, we choose $y\in Y$ with $a=h_T(y)\ne h_S(y)=b$. Since $\mu_y(\{a\})\ge p_r$ and $\nu_y(\{b\})\ge p_s$, $\nu_y(\{a\})\le1-p_s$. By \eqref{eq:two-measure-variation} and \eqref{eq:operator-measures-norm}, we obtain $\|T-S\|\ge\|\mu_y-\nu_y\|\ge2|\mu_y(\{a\})-\nu_y(\{a\})|\ge r+s$.
To verify equality for $r,s\in(0,1]$, for $f\in c_0(\mathbb C)$ we take $(Tf)(n)=p_rf(2n)+(1-p_r)f(2n+1)$ and $(Sf)(n)=(1-p_s)f(2n)+p_sf(2n+1)$. Since $|(Tf)(n)|,|(Sf)(n)|\le\max\{|f(2n)|,|f(2n+1)|\}\to0$, $T,S\in\cP(\mathbb N,\mathbb N)$. By Lemma~\ref{lem:bilinear-norm} and Theorem~\ref{thm:near}, $r(T)=r$, $r(S)=s$, $h_T(n)=2n$ and $h_S(n)=2n+1$. By \eqref{eq:operator-measures-norm}, we obtain $\|T-S\|=r+s$.
\end{proof}

\begin{corollary}\label{cor:two-fixed}
For $H_h\in\cH(X,Y)$ and $0<r\le1$, let $\cA_r(H_h)=\{T\in\cP(X,Y):(T^*\delta_y)(\{h(y)\})\ge p_r,\ y\in Y\}$. Then
\[
\cA_r(H_h)=p_rH_h+(1-p_r)\cP(X,Y)=\{T\in\cP(X,Y):\|T-H_h\|\le1-r\}.
\]
If $H_k\in\cH(X,Y)$, $H_k\ne H_h$ and $0<s\le1$, then $\min_{T\in\cA_r(H_h),\,S\in\cA_s(H_k)}\|T-S\|=r+s$.
\end{corollary}
\begin{proof}
By \eqref{eq:norm-h}, we obtain the norm condition for $\cA_r(H_h)$. For $r<1$, the measure inequalities give $T\in\cA_r(H_h)\iff(T-p_rH_h)/(1-p_r)\in\cP(X,Y)$. For $r=1$, $\cA_1(H_h)=\{H_h\}$. For $T\in\cA_r(H_h)$ and $S\in\cA_s(H_k)$, by Theorem~\ref{thm:near}, $H_T=H_h$, $H_S=H_k$, $r(T)\ge r$ and $r(S)\ge s$. By Proposition~\ref{prop:sep}, $\|T-S\|\ge r+s$.
We take $T_0=p_rH_h+(1-p_r)H_k$ and $S_0=(1-p_s)H_h+p_sH_k$. Then $T_0\in\cA_r(H_h)$ and $S_0\in\cA_s(H_k)$. Since $\|H_h-H_k\|=2$, we obtain $\|T_0-S_0\|=r+s$.
\end{proof}

Operators with equal $\beta$ values can have different nearest homomorphisms. The next example shows that such operators cannot be joined by a norm-continuous curve in $\cP_{<1}$ and gives their distances to operators with $\beta=1$.

\begin{example}\label{ex:distinct-homomorphisms}
Take $X,Y$ as in Example~\ref{ex:unique-homomorphism}. For $0<\varepsilon<1/2$ and $\sigma=(\sigma_n)_{n\ge1}\in\{-1,1\}^{\mathbb N}$, take the operator $T_\sigma:C_0(X)\to C_0(Y)$ given by $(T_\sigma f)(n)=(\frac12+\varepsilon\sigma_n)f(n,0)+(\frac12-\varepsilon\sigma_n)f(n,1)$.
Then $T_\sigma\in\cP_{<1}$, $\beta(T_\sigma)=1-4\varepsilon^2$ and $\|T_\sigma-H_{T_\sigma}\|=1-2\varepsilon$, where $h_{T_\sigma}(n)=(n,0)$ if $\sigma_n=1$ and $h_{T_\sigma}(n)=(n,1)$ if $\sigma_n=-1$.
If $\sigma\ne\tau$, there is no norm-continuous map $S:[0,1]\to\cP_{<1}$ with $S(0)=T_\sigma$ and $S(1)=T_\tau$. The set $\{T_\sigma:\sigma\in\{-1,1\}^{\mathbb N}\}$ has cardinality $2^{\aleph_0}$.
For $(T^{(0)}f)(n)=\frac12(f(n,0)+f(n,1))$, $\beta(T^{(0)})=1$ and $\|T_\sigma-T^{(0)}\|=2\varepsilon$.
\end{example}
\begin{proof}
As in Example~\ref{ex:unique-homomorphism}, $T_\sigma,T^{(0)}\in\cP(X,Y)$. By Lemma~\ref{lem:bilinear-norm}, $\beta(T_\sigma)=1-4\varepsilon^2$ and $\beta(T^{(0)})=1$. By Theorem~\ref{thm:near}, we obtain $h_{T_\sigma}$ as above and $\|T_\sigma-H_{T_\sigma}\|=1-2\varepsilon$.
For $\sigma\ne\tau$, $h_{T_\sigma}\ne h_{T_\tau}$. By Corollary~\ref{cor:continuous-maps}, we conclude that no such map $S$ exists. By \eqref{eq:operator-measures-norm}, we obtain $\|T_\sigma-T^{(0)}\|=2\varepsilon$.
\end{proof}

\begin{proposition}\label{prop:lip}
For $T,S\in\cP(X,Y)$, $|r(T)-r(S)|\le\|T-S\|$. The coefficient $1$ cannot be reduced for the class of all nonempty locally compact Hausdorff spaces $X,Y$.
\end{proposition}
\begin{proof}
By \eqref{eq:two-measure-variation}, for positive Radon measures $\mu,\nu$ with $\mu(X)=\nu(X)=1$, $|m(\mu)-m(\nu)|\le\frac12\|\mu-\nu\|$. Thus $|\gamma(\mu)-\gamma(\nu)|\le\|\mu-\nu\|$. By \eqref{eq:gamma-r} and \eqref{eq:operator-measures-norm}, we obtain $|r(T)-r(S)|\le\sup_{y\in Y}|\gamma(\mu_y)-\gamma(\nu_y)|\le\|T-S\|$.
To show that the coefficient $1$ cannot be reduced, for $X=\mathbb N$, $Y=\{0\}$ and $0<a\le1$ we take $(T_af)(0)=p_af(1)+(1-p_a)f(2)$. We have $r(T_a)=a$ and $\|T_a-T_b\|=|a-b|$ for $a,b\in(0,1]$.
\end{proof}

\begin{corollary}\label{cor:convex}
Let $T,S\in\cP_{<1}$ and $0\le t\le1$.
\begin{enumerate}
\item[(i)] For $R_t=(1-t)H_T+tT$, $R_t\in\cP_{<1}$, $H_{R_t}=H_T$ and $\beta(R_t)=2t\|T-H_T\|-t^2\|T-H_T\|^2$.
\item[(ii)] If $H_T=H_S$, then $r((1-t)T+tS)\ge(1-t)r(T)+tr(S)$.
\end{enumerate}
\end{corollary}
\begin{proof}
For $H_T=H_S=H_h$, let $P_t=(1-t)T+tS$ and $\lambda_{y,t}=P_t^*\delta_y$. We have $\lambda_{y,t}(\{h(y)\})=(1-t)\mu_y(\{h(y)\})+t\nu_y(\{h(y)\})\ge(1-t)p_{r(T)}+tp_{r(S)}>1/2$. By \eqref{eq:gamma-r}, $r(P_t)\ge(1-t)r(T)+tr(S)>0$. We conclude (ii).
For $H=H_T$ and $d=\|T-H\|$, we take $R_t=(1-t)H+tT$. By \eqref{eq:norm-h}, $\inf_y (R_t^*\delta_y)(\{h_T(y)\})=1-td/2>1/2$. Hence $R_t\in\cP_{<1}$, $H_{R_t}=H$ and $r(R_t)=1-td$ by Theorem~\ref{thm:near} and \eqref{eq:gamma-r}. We conclude (i).
\end{proof}

\begin{corollary}\label{cor:stability}
Let $T\in\cP_{<1}$, $S\in\cP(X,Y)$ and $d=\|T-S\|$. If $d<r(T)$, then $\beta(S)\le1-(r(T)-d)^2<1$ and $H_S=H_T$. The conclusion may fail when $d=r(T)$.
\end{corollary}
\begin{proof}
By Proposition~\ref{prop:lip}, we have $r(S)\ge r(T)-d>0$. If $H_S\ne H_T$, by Proposition~\ref{prop:sep} we obtain $d\ge r(T)+r(S)>r(T)>d$.
The strict inequality $d<r(T)$ in the corollary cannot be replaced by $d\le r(T)$. At this boundary $S$ can fail to belong to $\cP_{<1}$.
For $0<r\le1$, we take $T$ as in the proof of Proposition~\ref{prop:sep} and define $(Sf)(n)=\frac12(f(2n)+f(2n+1))$. Then $r(T)=r$, $\|T-S\|=r$ and $\beta(S)=1$.
\end{proof}

\begin{proposition}\label{prop:beta-one-distance}
Suppose $\operatorname{card}(X)\ge2$. For $T\in\cP(X,Y)$, $\min_{R\in\cP(X,Y),\,\beta(R)=1}\|T-R\|=r(T)$.
If $0<\beta(T)<1$, let $r=r(T)$. For $1\le t\le(1-r)^{-1}$, $R_t=H_T+t(T-H_T)$ belongs to $\cP(X,Y)$, and $\beta(R_t)=1-(1-t(1-r))^2$, $\|T-R_t\|=(t-1)(1-r)$. For $t=(1-r)^{-1}$, $R_t=(T-rH_T)/(1-r)$.
\end{proposition}
\begin{proof}
For $R\in\cP(X,Y)$ with $\beta(R)=1$, by Proposition~\ref{prop:lip}, $\|T-R\|\ge r(T)$. If $\beta(T)=1$, we take $R=T$.

Suppose $0<\beta(T)<1$. By Theorem~\ref{thm:near} and \eqref{eq:gamma-r}, we have $\inf_{y\in Y}\mu_y(\{h_T(y)\})=p_r$.
For $R_t$ as above, we write $\nu_{y,t}=R_t^*\delta_y=t\mu_y+(1-t)\delta_{h_T(y)}$. Then $\nu_{y,t}(\{h_T(y)\})=1-t(1-\mu_y(\{h_T(y)\}))\ge1-t(1-r)/2\ge1/2$. Thus $\nu_{y,t}\ge0$, $\nu_{y,t}(X)=1$ and $R_t\in\cP(X,Y)$.
By Lemma~\ref{lem:bilinear-norm} and \eqref{eq:gamma-r}, we obtain $r(R_t)=1-t(1-r)$. By Theorem~\ref{thm:near}, $\|T-R_t\|=(t-1)\|T-H_T\|=(t-1)(1-r)$. For $t=(1-r)^{-1}$, we obtain $\beta(R_t)=1$ and $\|T-R_t\|=r$.

Suppose $\beta(T)=0$. Then $T=H_T$. We choose $y_0\in Y$, $x_1\in X\setminus\{h_T(y_0)\}$ and $\psi\in C_c(Y,\mathbb R)$ with $0\le\psi\le1$ and $\psi(y_0)=1$. For $Rf=(1-\psi/2)H_Tf+(\psi/2)f(x_1)$, $Rf\in C_0(Y)$ and $R^*\delta_y=(1-\psi(y)/2)\delta_{h_T(y)}+(\psi(y)/2)\delta_{x_1}\ge0$. Thus $R\in\cP(X,Y)$.
Since $R^*\delta_{y_0}=(\delta_{h_T(y_0)}+\delta_{x_1})/2$, by Lemma~\ref{lem:bilinear-norm}, $\beta(R)=1$. By \eqref{eq:operator-measures-norm}, we obtain $\|T-R\|\le\|\psi\|_\infty=1$. By Proposition~\ref{prop:lip}, $\|T-R\|\ge r(T)=1$.
\end{proof}

The metric conclusions above need not hold for positive contractions. For $X=\{1,2\}$, $Y=\{0\}$ and $0<c<1$, take $A_c=c\delta_1$ and $B_c=c\delta_2$. Their unique nearest members of $\cH(X,Y)$ are $\delta_1,\delta_2$, at distance $1-c$; $\beta(A_c)=\beta(B_c)=c(1-c)$. For these examples set $r(A)=\sqrt{1-\beta(A)}$.

For $c=4/5$, $\|A_c-B_c\|=8/5<2\sqrt{21}/5=2r(A_c)$, so Proposition~\ref{prop:sep} fails. For $c=1/4$, $\|A_c-B_c\|=1/2<r(A_c)$ but the nearest homomorphisms differ, contradicting Corollary~\ref{cor:stability} with positive contractions.

For $P=(\delta_1+\delta_2)/2$ and $A=cP$, $0<c<1$, $\beta(P)=1$ and $\beta(A)=c$ by Theorem~\ref{thm:contraction-hom}. Hence $|r(A)-r(P)|=\sqrt{1-c}>1-c=\|A-P\|$, contrary to Proposition~\ref{prop:lip}. For $R_t=(1-t)\delta_1+tA_c$, $\beta(R_t)=t(1-c)-t^2(1-c)^2\ne2t(1-c)-t^2(1-c)^2$ for $t>0$, contrary to Corollary~\ref{cor:convex}(i). In Corollary~\ref{cor:two-fixed}, $c\delta_1$ belongs to the ball of radius $1-r$ about $\delta_1$ for $r\le c<p_r$ (take $c=r=1/2$).

For Corollary~\ref{cor:convex}(ii), $A_{1/10}$ and $A_{9/10}$ have the same nearest pre-Markov homomorphism and equal $r$ values, but $r(A_{1/2})<r(A_{1/10})$. For Proposition~\ref{prop:beta-one-distance}, $\beta(A_{1/2})=1/4$, $\beta(P)=1$ and $\|A_{1/2}-P\|=1/2<r(A_{1/2})$.

\section{Norm approximation}
The inequalities above describe operators with $\beta(T)<1$. If $\beta(T)=1$, then $r(T)=0$ and the conclusion of Theorem~\ref{thm:near} need not hold. To determine the distance to $\cA_r$ for an arbitrary pre-Markov operator, we consider the infimum of the values $\mu_y(\{h(y)\})$ for each continuous proper map $h$.

For $T\in\cP(X,Y)$ and $H_h\in\cH(X,Y)$, let $m_h(T)=\inf_{y\in Y}\mu_y(\{h(y)\})$. If $\cH(X,Y)\ne\varnothing$, let $M(T)=\sup_{H_h\in\cH(X,Y)}m_h(T)$.

\begin{theorem}\label{thm:M-distance}
Let $T\in\cP(X,Y)$ and $0<r\le1$. If $\cH(X,Y)\ne\varnothing$, then
\begin{equation}\label{eq:M-distance}
\inf_{S\in\cA_r}\|T-S\|=\max\{0,1+r-2M(T)\}.
\end{equation}
In this case, $\operatorname{dist}(T,\cA_r)=\max\{0,r-1+\operatorname{dist}(T,\cH(X,Y))\}$. If $\cH(X,Y)=\varnothing$, then $\cA_r=\varnothing$.
\end{theorem}
\begin{proof}
If $\cH(X,Y)=\varnothing$, by Theorem~\ref{thm:top}, $\cA_r=\varnothing$. Suppose $\cH(X,Y)\ne\varnothing$. For $S\in\cA_r$, we take $h=h_S$. By Theorem~\ref{thm:near}, $\nu_y(\{h(y)\})\ge p_r$ for $y\in Y$. By \eqref{eq:two-measure-variation} and \eqref{eq:operator-measures-norm}, $\|T-S\|\ge\max\{0,2(p_r-m_h(T))\}\ge\max\{0,2(p_r-M(T))\}$.

For $H_h\in\cH(X,Y)$, we take $m=m_h(T)$ and set
\begin{equation}\label{eq:common-Ar-construction}
t=\max\{0,(p_r-m)/(1-m)\}\ (m<1),\quad t=0\ (m=1),\quad S=(1-t)T+tH_h.
\end{equation}
Then $S\in\cP(X,Y)$ and $\nu_y(\{h(y)\})\ge(1-t)m+t\ge p_r$. By Lemma~\ref{lem:bilinear-norm}, $S\in\cA_r$. By \eqref{eq:norm-h} we obtain
\begin{equation}\label{eq:common-Ar-norm}
\|T-S\|=t\|T-H_h\|=\max\{0,2(p_r-m_h(T))\}.
\end{equation}
Thus we obtain $\inf_{S\in\cA_r}\|T-S\|\le\inf_{H_h\in\cH(X,Y)}\max\{0,2(p_r-m_h(T))\}=\max\{0,2(p_r-M(T))\}$.
\end{proof}

The next example shows that $\inf_y\sup_x\mu_y(\{x\})=1/2$ does not imply $M(T)=1/2$, even for a proper surjection with two continuous inverse maps on open sets.

\begin{example}\label{ex:connected-space}
Let $Y=\mathbb R$, $X=Y\times\{0,1\}$, $q(t,j)=t$ and $(Tf)(t)=w(t)f(t,0)+(1-w(t))f(t,1)$. For each of the functions $w$ below, $T\in\cP(X,Y)$ and $\beta(T)=1$. For $0<r\le1$:
\begin{enumerate}
\item[(i)] If $w(t)=1/2+a\tanh t$, $0<a<1/2$, then $M(T)=1/2-a$ and $\min_{S\in\cA_r}\|T-S\|=r+2a$.
\item[(ii)] If $w(t)=e^t/(1+e^t)$, then $M(T)=0$ and $\min_{S\in\cA_r}\|T-S\|=1+r$.
\end{enumerate}
\end{example}
\begin{proof}
Since $w\in C_b(Y,\mathbb R)$ and $0\le w\le1$, $Tf\in C_0(Y)$ for $f\in C_0(X)$ and $\mu_t=w(t)\delta_{(t,0)}+(1-w(t))\delta_{(t,1)}$. Thus $T\in\cP(X,Y)$. Since $w(0)=1/2$, $\beta(T)=1$ by Lemma~\ref{lem:bilinear-norm}.
We write $h_j(t)=(t,j)$ for $j=0,1$. By connectedness of $Y$, these are the only continuous maps $h:Y\to X$ with $q\circ h=\operatorname{id}_Y$. If $q\circ h\ne\operatorname{id}_Y$, then $m_h(T)=0$. In (i), $m_{h_0}(T)=m_{h_1}(T)=1/2-a$; in (ii), $m_{h_0}(T)=m_{h_1}(T)=0$. For $h=h_0$ in \eqref{eq:common-Ar-construction}, we obtain both least distances by \eqref{eq:M-distance} and \eqref{eq:common-Ar-norm}.

In both cases $\inf_t\max\{w(t),1-w(t)\}=1/2$, but $M(T)<1/2$. The space $Y=\mathbb R$ has no compact open basis. The set $(0,1)$ is the nonzero set of a continuous function on $Y$. Its closure is not open. The hypotheses of Theorems~\ref{thm:condition-B} and \ref{thm:compact-open-basis} fail, as does condition (i) of Theorem~\ref{thm:extremally-disconnected-distance}. Their distance equality would give $r$, but in this example we obtain $r+2a$ or $1+r$.
\end{proof}

\begin{corollary}\label{cor:M-closure}
Let $T\in\cP(X,Y)$ with $\cH(X,Y)\ne\varnothing$. Then $\inf_{S\in\cP_{<1}}\|T-S\|=\max\{0,1-2M(T)\}$. In particular, $T\in\overline{\cP_{<1}}$ if and only if $M(T)\ge1/2$, where the closure is in the operator norm.
\end{corollary}
\begin{proof}
We have $\cP_{<1}=\bigcup_{0<r\le1}\cA_r$. By Theorem~\ref{thm:M-distance}, we obtain $\inf_{0<r\le1}\max\{0,1+r-2M(T)\}=\max\{0,1-2M(T)\}$.
\end{proof}

The condition on $M(T)$ in Corollary~\ref{cor:M-closure} cannot be replaced by a condition only on $\beta(T)$. The next two operators have $\beta=1$, but only the first belongs to the norm closure of $\cP_{<1}$.

\begin{example}\label{ex:closure}
Let $X=Y=\mathbb N$. For $d=2,3$, take $(T_df)(n)=\frac1d\sum_{j=0}^{d-1}f(dn+j)$, $f\in c_0(\mathbb C)$. Then $T_d\in\cP(X,Y)$. For $h(n)=dn$, $m_h(T_d)=1/d$ and $\mu_n(\{x\})\le1/d$ for $n,x\in\mathbb N$. Thus $M(T_d)=1/d$ and $\beta(T_d)=1$. By Corollary~\ref{cor:M-closure}, $\inf_{S\in\cP_{<1}}\|T_2-S\|=0$ and $\inf_{S\in\cP_{<1}}\|T_3-S\|=1/3$.
\end{example}

The strict inequality $\beta(T)<1$ in Theorem~\ref{thm:near} is necessary for its distance equality and its uniqueness conclusion. The next example has three nearest homomorphisms at distance $4/3$, while $1-r(T)=1$.

\begin{example}\label{ex:three-point-distance}
Let $Y=\{0\}$ and $X=\{1,2,3\}$. Take $(Tf)(0)=(f(1)+f(2)+f(3))/3$, $f\in C_0(X)$. Then $T\in\cP(X,Y)$, $\beta(T)=1$ and $\min_{S\in\cA_r}\|T-S\|=r+1/3$ for $0<r\le1$. For every $H\in\cH(X,Y)$, $\|T-H\|=4/3$.
\end{example}
\begin{proof}
$\mu_0=(\delta_1+\delta_2+\delta_3)/3$. By Lemma~\ref{lem:bilinear-norm}, $\beta(T)=1$. By \eqref{eq:hom-class}, we have $\cH(X,Y)=\{H_i:1\le i\le3\}$, where $h_i(0)=i$ and $(H_if)(0)=f(i)$. Thus $m_{h_i}(T)=M(T)=1/3$.
For $H_h=H_1$ in \eqref{eq:common-Ar-construction}, we obtain by \eqref{eq:M-distance} and \eqref{eq:common-Ar-norm} $\min_{S\in\cA_r}\|T-S\|=r+1/3$. By \eqref{eq:norm-h}, we have $\|T-H_i\|=4/3$ for $i=1,2,3$.
\end{proof}

Theorem~\ref{thm:M-distance} gives the infimum of the distances. We next show that the existence of a nearest member of $\cA_r$ for all $r$ is equivalent to the existence of a nearest homomorphism.

\begin{theorem}\label{thm:M-equality}
Let $T\in\cP(X,Y)$ with $\cH(X,Y)\ne\varnothing$. These conditions are equivalent.
\begin{enumerate}
\item[(i)] There is $H_h\in\cH(X,Y)$ with $m_h(T)=M(T)$.
\item[(ii)] For some $r\in(0,1]$, there is $S\in\cA_r$ with $\|T-S\|=\inf_{R\in\cA_r}\|T-R\|$.
\item[(iii)] For every $r\in(0,1]$, there is $S\in\cA_r$ with $\|T-S\|=\inf_{R\in\cA_r}\|T-R\|$.
\end{enumerate}
If $M(T)>1/2$, then $\operatorname{card}\{H_h\in\cH(X,Y):m_h(T)>1/2\}=1$.
\end{theorem}
\begin{proof}
If $M(T)>1/2$, we choose $H_h\in\cH(X,Y)$ with $m_h(T)>1/2$. For $H_k\ne H_h$, $H_k\in\cH(X,Y)$, there is $y\in Y$ with $k(y)\ne h(y)$. Then $m_k(T)\le1-\mu_y(\{h(y)\})\le1-m_h(T)<1/2$. Thus $m_h(T)=M(T)$ and $\operatorname{card}\{H_k\in\cH(X,Y):m_k(T)>1/2\}=1$.

Suppose (i) holds. For $r\in(0,1]$, we take $H_h$ as in (i) and $m=M(T)$ in \eqref{eq:common-Ar-construction}. By \eqref{eq:M-distance} and \eqref{eq:common-Ar-norm}, the operator $S$ satisfies $S\in\cA_r$ and $\|T-S\|=\inf_{R\in\cA_r}\|T-R\|$. Then (iii) holds, and (iii) implies (ii).

Suppose (ii) holds. If $M(T)\ge p_r$, then (i) holds by the first paragraph.
If $M(T)<p_r$, we take $h=h_S$. By Theorem~\ref{thm:near}, \eqref{eq:two-measure-variation} and \eqref{eq:operator-measures-norm}, $\|T-S\|\ge2(p_r-m_h(T))$. By (ii) and \eqref{eq:M-distance}, $2(p_r-M(T))=\|T-S\|\ge2(p_r-m_h(T))\ge2(p_r-M(T))$. Thus we obtain $m_h(T)=M(T)$.
\end{proof}

\begin{corollary}\label{cor:M-lip}
Suppose $\cH(X,Y)\ne\varnothing$. For $T,S\in\cP(X,Y)$, $|M(T)-M(S)|\le\frac12\|T-S\|$. The coefficient $1/2$ cannot be reduced for the class of all nonempty locally compact Hausdorff spaces $X,Y$ with $\cH(X,Y)\ne\varnothing$.
\end{corollary}
\begin{proof}
For $H_h\in\cH(X,Y)$, by \eqref{eq:two-measure-variation} and \eqref{eq:operator-measures-norm}, we have $|\mu_y(\{h(y)\})-\nu_y(\{h(y)\})|\le\frac12\|T-S\|$ for $y\in Y$. Thus we obtain $|m_h(T)-m_h(S)|\le\frac12\|T-S\|$, and $|M(T)-M(S)|\le\frac12\|T-S\|$.
For $0<s\le1$, take $T_s$ as the operator $T$ with $r=s$ in the proof of Proposition~\ref{prop:sep}. Then we obtain $M(T_s)=p_s$ and $\|T_s-T_t\|=|s-t|$ for $s,t\in(0,1]$.
\end{proof}

By Proposition~\ref{prop:lip}, $\cP_{<1}$ is open in $\cP(X,Y)$. By Corollary~\ref{cor:stability}, for $S,T\in\cP_{<1}$:
\begin{equation}\label{eq:nearest-map-equality}
\|S-T\|<r(T)\Longrightarrow H_S=H_T.
\end{equation}

The choice of $H_T$ is constant on an open neighborhood of $T$ by \eqref{eq:nearest-map-equality}. We use this property to obtain continuous maps giving nearest members of $\cA_r$.

\begin{theorem}\label{thm:Q-choice}
For every $0<r\le1$, there is a norm-continuous map $Q_r:\cP_{<1}\to\cA_r$ such that, for $T\in\cP_{<1}$,
\begin{enumerate}
\item[(i)] $Q_r(T)=T$ if $T\in\cA_r$.
\item[(ii)] $\|T-Q_r(T)\|=\min_{S\in\cA_r}\|T-S\|=\max\{0,r-r(T)\}$.
\item[(iii)] $Q_r(Q_s(T))=Q_s(Q_r(T))=Q_{\max\{r,s\}}(T)$ for $0<s\le1$.
\end{enumerate}
For $0<r,s\le1$:
\begin{equation}\label{eq:Q-param}
\|Q_r(T)-Q_s(T)\|=|\min\{1-r(T),1-r\}-\min\{1-r(T),1-s\}|\le|r-s|.
\end{equation}
For $r_n,r\in(0,1]$ and $T_n,T\in\cP_{<1}$, if $r_n\to r$ and $\|T_n-T\|\to0$, then $\|Q_{r_n}(T_n)-Q_r(T)\|\to0$.
\end{theorem}
\begin{proof}
For $H=H_T$ and $d=\|T-H\|=1-r(T)$, let $c_r(T)=\min\{1,(1-r)/d\}$ if $d>0$ and $c_r(T)=1$ if $d=0$. We define $Q_r(T)=H+c_r(T)(T-H)$.
For $0\le u\le1$, we take $T_u=H+u(T-H)$. By Corollary~\ref{cor:convex}(i), $T_u\in\cP_{<1}$, $H_{T_u}=H$ and
\begin{equation}\label{eq:Q-line}
r(T_u)=1-ud,\qquad\|T-T_u\|=(1-u)d.
\end{equation}
For $u=c_r(T)$, by \eqref{eq:Q-line}, $r(Q_r(T))=1-\min\{d,1-r\}=\max\{r(T),r\}\ge r$. Thus $Q_r(T)\in\cA_r$ and $\|T-Q_r(T)\|=d-\min\{d,1-r\}=\max\{0,r-r(T)\}$. For $S\in\cA_r$, by Proposition~\ref{prop:lip}, $\|T-S\|\ge r(S)-r(T)\ge r-r(T)$. If $T\in\cA_r$, then $d\le1-r$ and $c_r(T)=1$.
If $d=0$, then $Q_r(Q_s(T))=Q_s(Q_r(T))=T$. If $d>0$, we write $S=Q_s(T)$. Since $H_S=H$, $\|S-H\|=\min\{d,1-s\}$ and $\|Q_r(S)-H\|=\min\{d,1-s,1-r\}$. By the definition of $Q_r$, $Q_r(Q_s(T))=H+d^{-1}\min\{d,1-s,1-r\}(T-H)=Q_{\max\{r,s\}}(T)=Q_s(Q_r(T))$. $\|Q_r(T)-Q_s(T)\|=d|c_r(T)-c_s(T)|$, which gives \eqref{eq:Q-param}.

Suppose $r_n\to r$ and $\|T_n-T\|\to0$. By \eqref{eq:nearest-map-equality}, there is $n_0\in\mathbb N$ such that $H_{T_n}=H$ for $n\ge n_0$. If $d=0$, then $\|Q_{r_n}(T_n)-H\|\le\|T_n-H\|\to0$. If $d>0$, we write $d_n=\|T_n-H\|\to d$. Then $c_{r_n}(T_n)=\min\{1,(1-r_n)/d_n\}\to c_r(T)$. By the definition of $Q_r$, we obtain $\|Q_{r_n}(T_n)-Q_r(T)\|\to0$.
\end{proof}

\begin{corollary}\label{cor:continuous-maps}
For $T,S\in\cP_{<1}$, these conditions are equivalent.
\begin{enumerate}
\item[(i)] There is a norm-continuous map $F:[0,1]\to\cP_{<1}$ with $F(0)=T$ and $F(1)=S$.
\item[(ii)] $H_T=H_S$.
\end{enumerate}
\end{corollary}
\begin{proof}
Suppose (i) holds. We put $E=\{t\in[0,1]:H_{F(t)}=H_T\}$. Then by \eqref{eq:nearest-map-equality}, $E$ and $[0,1]\setminus E$ are open in $[0,1]$. Since $0\in E$, we obtain $E=[0,1]$.

Conversely, we define $F(t)=(1-t)T+tS$. By Corollary~\ref{cor:convex}(ii), $r(F(t))\ge(1-t)r(T)+tr(S)>0$.
\end{proof}

The conclusions for norm distances need $T\in\cP(X,Y)$. Use the same classes $\cA_r,\cP_{<1}$ and define $m_h,M$ for positive contractions by the preceding equalities. On $X=\{1,2\}$, $Y=\{0\}$, take $T=c\delta_1$, $1/2<c<1$. Then $M(T)=c$ and
$\min_{S\in\cA_r}\|T-S\|=\inf_{S\in\cP_{<1}}\|T-S\|=1-c$ (use $\delta_1$). For $r=1$, \eqref{eq:M-distance} would give $2(1-c)$; Corollary~\ref{cor:M-closure} and Theorem~\ref{thm:Q-choice}(ii) with $r=1/2$ would give zero. For $S=\delta_1$, $|M(T)-M(S)|=1-c=\|T-S\|$, contrary to Corollary~\ref{cor:M-lip}.

For Corollary~\ref{cor:continuous-maps}, the path $F(t)=\tfrac14((1-t)\delta_1+t\delta_2)$ consists of positive contractions with $\beta(F(t))\le1/4$ by Theorem~\ref{thm:contraction-hom}, but its endpoints have different unique nearest members of $\cH(X,Y)$.

\section{Operators associated with continuous surjections}
In Theorem~\ref{thm:M-distance}, $M(T)$ depends on continuous proper maps from $Y$ to $X$. For a continuous surjection $q:X\to Y$ with the measures $\mu_y$ supported on $q^{-1}(\{y\})$, a map $h$ with $q(h(y))\ne y$ at some point gives $m_h(T)=0$. Thus the existence of a continuous map $h$ with $q\circ h=\operatorname{id}_Y$ is needed for $M(T)>0$. We first study the case where such a continuous map does not exist.

\begin{theorem}\label{thm:surjection-distance}
Let $q:X\to Y$ be a continuous surjection such that $q\circ h\ne\operatorname{id}_Y$ for every continuous map $h:Y\to X$. If $T\in\cP(X,Y)$ satisfies $\operatorname{supp}\mu_y\subseteq q^{-1}(\{y\})$ for every $y\in Y$, then
$\|T-S\|\ge1+r(S)$ for $S\in\cP_{<1}$.
\end{theorem}
\begin{proof}
For $S\in\cP_{<1}$, we choose $y\in Y$ with $q(h_S(y))\ne y$. Then $\mu_y(\{h_S(y)\})=0$ and, by Theorem~\ref{thm:near}, $\nu_y(\{h_S(y)\})\ge p_{r(S)}$. By \eqref{eq:two-measure-variation} and \eqref{eq:operator-measures-norm}, we obtain $\|T-S\|\ge\|\mu_y-\nu_y\|\ge2\nu_y(\{h_S(y)\})\ge1+r(S)$.
\end{proof}

The next example shows equality in Theorem~\ref{thm:surjection-distance} for every value of $\beta(S)$ in $[0,1)$. It concerns a continuous proper surjection with two inverse maps on open sets, but no continuous $h:Y\to X$ satisfies $q\circ h=\operatorname{id}_Y$.

\begin{example}\label{ex:square-root}
Let $X=Y=\mathbb C\setminus\{0\}$ and $q(z)=z^2$. If $h:Y\to X$ is continuous with $q\circ h=\operatorname{id}_Y$, then $v(t)=h(e^{it})e^{-it/2}\in\{-1,1\}$ for $t\in[0,2\pi]$. Since $v$ is continuous, $v(0)=v(2\pi)=-v(0)$. This is impossible since $v(0)\in\{-1,1\}$.
For $w\in Y$ and $z\in q^{-1}(\{w\})$, take $(Tf)(w)=\frac12(f(z)+f(-z))$ and $Hf=f$.
For $w_0\in Y$, choose $U=\{w\in Y:|w-w_0|<|w_0|/2\}$ and a continuous map $z:U\to X$ with $z(w)^2=w$. Then $(Tf)|_U=(f\circ z+f\circ(-z))/2$ is continuous. For $\varepsilon>0$, $\{w:|(Tf)(w)|\ge\varepsilon\}\subseteq q(\{z:|f(z)|\ge\varepsilon\})$. Thus $Tf\in C_0(Y)$.
Since $\mu_w=\frac12(\delta_z+\delta_{-z})$ for $z^2=w$, $T\in\cP(X,Y)$ and $H\in\cH(X,Y)$. By Lemma~\ref{lem:bilinear-norm}, $\beta(T)=1$. By Theorem~\ref{thm:surjection-distance}, $\|T-G\|=2$ for every $G\in\cH(X,Y)$.

For $1/2<\lambda\le1$, take $S_\lambda=\lambda H+(1-\lambda)T$. Then $S_\lambda\in\cP(X,Y)$. $m(S_\lambda^*\delta_w)=\lambda$ for $w\ne1$ and $m(S_\lambda^*\delta_1)=(1+\lambda)/2$. By Lemma~\ref{lem:bilinear-norm}:
\begin{equation}\label{eq:square-root-equality}
\beta(S_\lambda)=4\lambda(1-\lambda),\quad\|T-S_\lambda\|=2\lambda=1+r(S_\lambda).
\end{equation}
For $b\in[0,1)$, choose $\lambda=(1+\sqrt{1-b})/2$. Then $\beta(S_\lambda)=b$.
For each compact $K\subseteq\mathbb C\setminus\{0\}$, choose $b>0$ such that $|w|\le b$ on $K$. Then $q^{-1}(K)$ is closed in $\mathbb C$ and contained in $\{z:|z|\le\sqrt b\}$, so $q$ is proper. It satisfies \eqref{eq:local-q-condition} with $d=2$, but no continuous $h:Y\to X$ satisfies $q\circ h=\operatorname{id}_Y$. Without this existence hypothesis in Corollary~\ref{cor:uniform-coefficients}, its distance conclusion would give $r$; the value in Corollary~\ref{cor:square-root-distance} is $1+r$.
\end{example}

\begin{corollary}\label{cor:square-root-distance}
For $T$ as in Example~\ref{ex:square-root} and $0<r\le1$, $\min_{S\in\cA_r}\|T-S\|=1+r$ and $\inf_{S\in\cP_{<1}}\|T-S\|=1$. $\|T-S\|>1$ for every $S\in\cP_{<1}$.
\end{corollary}
\begin{proof}
By Theorem~\ref{thm:surjection-distance}, $\|T-S\|\ge1+r(S)>1$ for $S\in\cP_{<1}$. For $S\in\cA_r$, $r(S)\ge r$. We take $\lambda=p_r$ in \eqref{eq:square-root-equality}. We obtain $S_{p_r}\in\cA_r$ and $\|T-S_{p_r}\|=1+r$. For $\lambda\downarrow1/2$, $\|T-S_\lambda\|\to1$.
\end{proof}

The norm bound obtained above depends on the failure of the equality $q\circ h=\operatorname{id}_Y$ at some point. For the essential norm, we need this failure outside every compact set.

\begin{theorem}\label{thm:outside-compact}
Let $Y$ be noncompact and $q:X\to Y$ be a continuous surjection. Suppose that for every compact $L\subseteq Y$ and every continuous map $h:Y\setminus L\to X$, $q\circ h\ne\operatorname{id}_{Y\setminus L}$. If $T\in\cP(X,Y)$ satisfies $\operatorname{supp}\mu_y\subseteq q^{-1}(\{y\})$ for every $y\in Y$, then
$\|T-S\|_{\ess}\ge1+r(S)$ for $S\in\cP_{<1}$.
\end{theorem}
\begin{proof}
For $S\in\cP_{<1}$ and every compact $L\subseteq Y$, we choose $y\in Y\setminus L$ with $q(h_S(y))\ne y$. As in the proof of Theorem~\ref{thm:surjection-distance}, $\|(T-S)^*\delta_y\|\ge1+r(S)$.
For a compact operator $K\in\mathcal L(C_0(X),C_0(Y))$ and $\varepsilon>0$, we choose $g_1,\ldots,g_n\in C_0(Y)$ such that $\min_{1\le j\le n}\|Kf-g_j\|_\infty<\varepsilon/3$ whenever $\|f\|_\infty\le1$. The compact set $L=\bigcup_{j=1}^n\{y\in Y:|g_j(y)|\ge\varepsilon/3\}$ satisfies $\sup_{y\in Y\setminus L}\|K^*\delta_y\|\le2\varepsilon/3<\varepsilon$.
For $y\in Y\setminus L$ as above, $\|T-S-K\|\ge\|(T-S)^*\delta_y\|-\|K^*\delta_y\|\ge1+r(S)-\varepsilon$. Thus we obtain $\|T-S\|_{\ess}\ge1+r(S)$.
\end{proof}

The same example gives equality in the essential norm bound of Theorem~\ref{thm:outside-compact}. For any compact $L\subseteq Y$, no continuous $h:Y\setminus L\to X$ satisfies $q\circ h=\operatorname{id}_{Y\setminus L}$.

\begin{corollary}\label{cor:square-root-essential}
Let $X,Y,q,T,H$ and $S_\lambda$ be as in Example~\ref{ex:square-root}. Then
\begin{equation}\label{eq:square-root-essential}
\|T-S_\lambda\|_{\ess}=2\lambda=1+r(S_\lambda).
\end{equation}
For every $0<r\le1$, $\min_{S\in\cA_r}\|T-S\|_{\ess}=1+r$.
\end{corollary}
\begin{proof}
For every compact $L\subseteq Y$, there is $R>0$ with $L\subseteq\{w:|w|<R\}$. If a continuous map $h:Y\setminus L\to X$ satisfies $q\circ h=\operatorname{id}_{Y\setminus L}$, we take $a>R$ and $v(t)=a^{-1/2}h(ae^{it})e^{-it/2}$ for $t\in[0,2\pi]$. As in Example~\ref{ex:square-root}, $v(0)=v(2\pi)=-v(0)$, a contradiction since $v(0)\in\{-1,1\}$.
By Theorem~\ref{thm:outside-compact} and \eqref{eq:square-root-equality}, we obtain $2\lambda=1+r(S_\lambda)\le\|T-S_\lambda\|_{\ess}\le\|T-S_\lambda\|=2\lambda$.
For $S\in\cA_r$, by Theorem~\ref{thm:outside-compact}, $\|T-S\|_{\ess}\ge1+r$. We take $\lambda=p_r$ in \eqref{eq:square-root-essential}.
\end{proof}

The condition $T\in\cP(X,Y)$ is needed in Theorems~\ref{thm:surjection-distance}, \ref{thm:outside-compact} and Corollaries~\ref{cor:square-root-distance}, \ref{cor:square-root-essential}. With the spaces and maps in Example~\ref{ex:square-root}, take $A=0$. Then $\operatorname{supp}(A^*\delta_y)=\varnothing$, $\|A-H\|=1<1+r(H)=2$, and $\|A-H\|_{\ess}\le1$. Its distance to each nonempty $\cA_r$ in norm is $1$, and in essential norm at most $1$, not $1+r$.

\section{Approximation for continuous proper surjections}
We now consider the case where there is a continuous map $h$ with $q\circ h=\operatorname{id}_Y$. For proper surjections with inverse images of fixed finite cardinality and continuous inverse maps on open neighborhoods, the values of $\mu_y$ on singletons can be given by continuous functions on these neighborhoods. But a continuous map giving the maximal value at each point need not exist. We examine how the topology of $Y$ determines the existence of nearest operators.

Whenever \eqref{eq:local-q-condition} is used, we assume that $q:X\to Y$ is a continuous proper surjection. For some $d\in\mathbb N$ and every $y\in Y$, there are an open neighborhood $U$ of $y$ and pairwise disjoint open sets $V_1,\ldots,V_d\subseteq X$ with
\begin{equation}\label{eq:local-q-condition}
q^{-1}(U)=\bigsqcup_{i=1}^d V_i,\quad q|_{V_i}:V_i\to U\text{ is a homeomorphism }(1\le i\le d).
\end{equation}
Let $\Sect(q)=\{h:Y\to X:h\text{ is continuous},\ q\circ h=\operatorname{id}_Y\}$. For $h\in\Sect(q)$ and compact $K\subseteq X$, $h^{-1}(K)$ is a closed subset of $q(K)$. Thus $h$ is proper. For $T\in\cP(X,Y)$ with $\operatorname{supp}\mu_y\subseteq q^{-1}(\{y\})$ for every $y\in Y$ and $\Sect(q)\ne\varnothing$, let $M(T,q)=\sup_{h\in\Sect(q)}m_h(T)$.

\begin{corollary}\label{cor:q-distance}
Suppose $q$ satisfies \eqref{eq:local-q-condition}, $\Sect(q)\ne\varnothing$ and $T\in\cP(X,Y)$ with $\operatorname{supp}\mu_y\subseteq q^{-1}(\{y\})$ for every $y\in Y$. Then, for $0<r\le1$, $\inf_{S\in\cA_r}\|T-S\|=\max\{0,1+r-2M(T,q)\}$. The infimum is a minimum for some (equivalently, every) $r\in(0,1]$ if and only if there is $h\in\Sect(q)$ with $m_h(T)=M(T,q)$.
\end{corollary}
\begin{proof}
For $H_h\in\cH(X,Y)$ with $h\notin\Sect(q)$, $m_h(T)=0$. Thus we have $M(T)=M(T,q)$. If $M(T,q)=0$, then $m_h(T)=M(T,q)$ for every $h\in\Sect(q)$. If $M(T,q)>0$, then $m_h(T)=M(T)$ implies $h\in\Sect(q)$. We obtain the conclusion from Theorems~\ref{thm:M-distance} and~\ref{thm:M-equality}.
\end{proof}
\begin{corollary}\label{cor:uniform-coefficients}
Suppose $q$ satisfies \eqref{eq:local-q-condition} with $d\ge2$ and $\Sect(q)\ne\varnothing$. For $f\in C_0(X)$, put $(Tf)(y)=d^{-1}\sum_{x\in q^{-1}(\{y\})}f(x)$. Then, for $0<r\le1$, $\min_{S\in\cA_r}\|T-S\|=1+r-2/d$.
\end{corollary}
\begin{proof}
For $U,V_i$ as in \eqref{eq:local-q-condition}, we write $h_i=(q|_{V_i})^{-1}$, $1\le i\le d$. Then $(Tf)|_U=d^{-1}\sum_{i=1}^d f\circ h_i$ is continuous. For $\varepsilon>0$, $\{y:|(Tf)(y)|\ge\varepsilon\}\subseteq q(\{x:|f(x)|\ge\varepsilon\})$. Thus $Tf\in C_0(Y)$. Since $\mu_y=d^{-1}\sum_{x\in q^{-1}(\{y\})}\delta_x$, $T\in\cP(X,Y)$. For every $h\in\Sect(q)$, we obtain $m_h(T)=M(T,q)=1/d$. By Corollary~\ref{cor:q-distance}, we obtain the minimum.
\end{proof}
The example below shows that a nearest member of $\cA_r$ need not exist under \eqref{eq:local-q-condition} for paracompact $Y$ with a compact open basis.

\begin{example}\label{ex:no-minimum}
Let $K=\{0\}\cup\{\pm1/n:n\in\mathbb N\}\subseteq\mathbb R$, $Y=K\sqcup\mathbb N$ with the disjoint union topology, $X=Y\times\{0,1\}$ and $q(y,i)=y$. Then $q$ satisfies \eqref{eq:local-q-condition} with $d=2$ and $\Sect(q)\ne\varnothing$. The space $Y$ is noncompact and $\sigma$-compact. The singletons of $Y\setminus\{0\}$ and the sets $\{0\}\cup\{\pm1/n:n\ge N\}$, $N\in\mathbb N$, give a basis of compact open sets of $Y$.
Take the function $a(y)=1/2+y/4$ for $y\in K$ and $a(y)=1/2$ for $y\in\mathbb N$. For $f\in C_0(X)$, take $(Tf)(y)=a(y)f(y,0)+(1-a(y))f(y,1)$. Then $T\in\cP(X,Y)$, and for every $r\in(0,1]$, $\inf_{S\in\cA_r}\|T-S\|=r<\|T-S_0\|$ for every $S_0\in\cA_r$.
\end{example}
\begin{proof}
Since $a\in C_b(Y,\mathbb R)$ and $0\le a\le1$, as in Example~\ref{ex:connected-space}, we obtain $T\in\cP(X,Y)$ and $\mu_y=a(y)\delta_{(y,0)}+(1-a(y))\delta_{(y,1)}$.
For $h\in\Sect(q)$ with $h(y)=(y,s(y))$, $s:Y\to\{0,1\}$ continuous, we choose $N\in\mathbb N$ with $s(1/n)=s(-1/n)=s(0)$ for $n\ge N$. Then $\min\{\mu_{1/n}(\{h(1/n)\}),\mu_{-1/n}(\{h(-1/n)\})\}=1/2-1/(4n)$. Thus we obtain $m_h(T)<1/2$.
For $n\ge1$, we take $F_n=\{-1/j:1\le j\le n\}$ as a subset of $K$ and $h_n(y)=(y,\mathbf1_{F_n}(y))$. Since $F_n$ is open and closed, $h_n\in\Sect(q)$. $m_{h_n}(T)=1/2-1/(4(n+1))$, and hence $M(T,q)=1/2$. By Corollary~\ref{cor:q-distance}, $\inf_{S\in\cA_r}\|T-S\|=r$. For $H_{h_n}$ in \eqref{eq:common-Ar-construction}, denote the operator by $S_n$. By \eqref{eq:common-Ar-norm}, $\|T-S_n\|=r+1/(2(n+1))\to r$, with $S_n\in\cA_r$.
The space $Y$ is paracompact as a disjoint union of a compact space and a discrete space. The sets $\{1/n:n\in\mathbb N\}$ and $\{-1/n:n\in\mathbb N\}$ are nonzero sets of continuous functions on $Y$. Both closures contain $0$. The first closure is not open. The sets cannot be separated by an open and closed set. Thus the hypotheses of Theorem~\ref{thm:condition-B} and condition (i) in Theorems~\ref{thm:idempotent-conditions} and \ref{thm:extremally-disconnected-distance} fail. We obtain $\inf_y\sup_x\mu_y(\{x\})=1/2$, but $m_h(T)<1/2$ for every $h\in\Sect(q)$. Thus the infimum $r$ is not a minimum.
\end{proof}
For Theorem~\ref{thm:M-equality} and Corollary~\ref{cor:q-distance}, take the spaces and $q$ of Example~\ref{ex:no-minimum}. Put $A=\tfrac45 T$ on $K$ and $(Af)(n)=\tfrac25 f(n,0)$ on $\mathbb N$. This positive contraction satisfies $(A^*\delta_y)(X)=4/5$ on $K$ and $2/5$ on $\mathbb N$. By the maps $h_n$ of that example, we obtain $M(A)=M(A,q)=2/5$, but $m_h(A)<2/5$ for every $H_h\in\cH(X,Y)$.

For $r=1/10$, we take $(Sf)(y)=\tfrac{11}{20}f(y,0)+\tfrac9{20}f(y,1)$ on $K$ and $(Sf)(n)=f(n,0)$ on $\mathbb N$. Then $S\in\cA_{1/10}$. On $K$, $\|(A-S)^*\delta_y\|\le1/2$ since the two coefficients of $A$ are $2/5\pm y/5$, $|y|\le1$. On $\mathbb N$, $\|(A-S)^*\delta_n\|=3/5$ and every pre-Markov approximant has distance at least $3/5$. Thus we obtain $\min_{S\in\cA_{1/10}}\|A-S\|=3/5$. For $r=1$, every $h\in\Sect(q)$ gives distance greater than $1$ on $K$, since $1+4/5-2(A^*\delta_y)(\{h(y)\})>1$ for some $y\in K$; if $q\circ h\ne\operatorname{id}_Y$, then $\|A-H_h\|\ge7/5$. For the maps $h_n$, $\|A-H_{h_n}\|\to1$. A minimum for one $r$ need not imply a minimum for every $r$.

\begin{theorem}\label{thm:open-connected-sets}
Suppose $q$ satisfies \eqref{eq:local-q-condition} and $\Sect(q)\ne\varnothing$. Let $\Comp(Y)$ be the family of maximal connected subsets of $Y$. Suppose that every $C\in\Comp(Y)$ is open. Let $T\in\cP(X,Y)$ satisfy $\operatorname{supp}\mu_y\subseteq q^{-1}(\{y\})$ for every $y\in Y$. For $C\in\Comp(Y)$, let $\Sect_C=\{h:C\to X:h\text{ is continuous},\ q\circ h=\operatorname{id}_C\}$. Then $1\le\operatorname{card}(\Sect_C)\le d$.
For $C\in\Comp(Y)$, let $M_C=\max_{h\in\Sect_C}\inf_{y\in C}\mu_y(\{h(y)\})$. Then there is $h\in\Sect(q)$ such that $m_h(T)=M(T,q)=\inf_{C\in\Comp(Y)}M_C$. For $0<r\le1$, $\min_{S\in\cA_r}\|T-S\|=\max\{0,1+r-2M(T,q)\}$. The set $\Sect(q)$ is compact in the topology of pointwise convergence and $h\mapsto m_h(T)$ is upper semicontinuous on $\Sect(q)$.
\end{theorem}
\begin{proof}
For each $C\in\Comp(Y)$, we choose $y_C\in C$. Since $\Sect(q)\ne\varnothing$, $\Sect_C\ne\varnothing$. For $h,k\in\Sect_C$, let $E=\{y\in C:h(y)=k(y)\}$. Then $E$ is closed in $C$. For $y\in E$, we take $U,V_i$ as in \eqref{eq:local-q-condition} with $h(y)=k(y)\in V_i$. For $W=C\cap U\cap h^{-1}(V_i)\cap k^{-1}(V_i)$, $h|_W=k|_W=(q|_{V_i})^{-1}|_W$. Thus $E$ is open in $C$, and $E\ne\varnothing$ implies $E=C$. The map $\Phi_C:\Sect_C\to q^{-1}(\{y_C\})$, $\Phi_C(h)=h(y_C)$, is injective and $\operatorname{card}(\Sect_C)\le d$.
For $h\in\Sect(q)$, $h|_C\in\Sect_C$ and $m_h(T)\le\inf_{C\in\Comp(Y)}M_C$. For each $C\in\Comp(Y)$, we choose $h_C\in\Sect_C$ with $\inf_{y\in C}\mu_y(\{h_C(y)\})=M_C$. Since each $C$ is open, we define $h|_C=h_C$ and obtain $h\in\Sect(q)$. Hence $m_h(T)=\inf_{C\in\Comp(Y)}M_C=M(T,q)$. The distance equality follows from Corollary~\ref{cor:q-distance}.
Each $\Sect_C$, with the topology of pointwise convergence, is discrete by the injectivity of $\Phi_C$. We define $\Phi:\Sect(q)\to\prod_{C\in\Comp(Y)}\Sect_C$ by $\Phi(h)=(h|_C)_C$. We conclude that $\Phi$ is a homeomorphism. By Tychonoff's theorem, $\Sect(q)$ is compact. For each $y\in Y$, the map $h\mapsto\mu_y(\{h(y)\})$ is continuous on $\Sect(q)$, since $q^{-1}(\{y\})$ is finite and discrete. Thus $h\mapsto m_h(T)$ is upper semicontinuous.
\end{proof}

For $u\in C(Y,\mathbb R)$, let $U(u)=\{y\in Y:u(y)\ne0\}$ and $Z(u)=Y\setminus U(u)$. We use condition $(\mathrm B)$ on $Y$: $\overline{U(u)}$ is open for every $u\in C(Y,\mathbb R)$; see \cite{GJ}.

Suppose $Y$ is paracompact and has a basis of compact open sets. By \cite[Theorem 5.1.27]{Engelking}, $Y$ is the disjoint union of open Lindel\"of sets, each $\sigma$-compact by local compactness. On each such set $Z$, write $Z=\bigcup_{n\ge1}C_n$ with $C_n$ compact. We choose compact open sets $K_n\subseteq Z$ with $K_0=\varnothing$ and $K_{n-1}\cup C_n\subseteq K_n$. Then $Z=\bigcup_{n\ge1}K_n$. Suppose $q$ satisfies \eqref{eq:local-q-condition}. For $A_n=K_n\setminus K_{n-1}\ne\varnothing$, take compact open sets $W_{n,j}$, $1\le j\le l_n$, contained in $A_n$ with $A_n=\bigcup_{j=1}^{l_n}W_{n,j}$, each contained in some $U$ as in \eqref{eq:local-q-condition}. If $A_n=\varnothing$, we take $l_n=0$. Let $W'_{n,j}=W_{n,j}\setminus\bigcup_{i<j}W_{n,i}$. The nonempty sets $W'_{n,j}$ are compact and open, and
\begin{equation}\label{eq:compact-open-partition}
Z=\bigsqcup_{\substack{n\ge1,\,1\le j\le l_n\\W'_{n,j}\ne\varnothing}} W'_{n,j}.
\end{equation}
Taking these partitions for all $Z$, we obtain a compact open partition of $Y$, each member contained in some $U$ as in \eqref{eq:local-q-condition}. Suppose $Y$ has a basis of compact open sets. For $U,V_i$ as in \eqref{eq:local-q-condition}, we take $h_i=(q|_{V_i})^{-1}$. For $T\in\cP(X,Y)$ with $\operatorname{supp}\mu_y\subseteq q^{-1}(\{y\})$ for every $y\in Y$, let $a_i(y)=\mu_y(\{h_i(y)\})$, $y\in U$. For each compact open $W\subseteq U$, $h_i(W)$ is compact and open in $X$, and
\begin{equation}\label{eq:local-atom-continuity}
a_i(y)=(T\mathbf1_{h_i(W)})(y)\quad(y\in W).
\end{equation}
Thus $a_i\in C(U,\mathbb R)$. For a continuous map $k:U\to X$ with $q\circ k=\operatorname{id}_U$, let $a_k(y)=\mu_y(\{k(y)\})$. Since $a_k|_{k^{-1}(V_i)}=a_i|_{k^{-1}(V_i)}$:
\begin{equation}\label{eq:local-map-continuity}
a_k\in C(U,\mathbb R).
\end{equation}
These continuity statements do not require paracompactness.
\begin{theorem}\label{thm:condition-B}
Let $Y$ be paracompact and satisfy $(\mathrm B)$. Suppose $q$ satisfies \eqref{eq:local-q-condition} with $d\ge2$. Let $T\in\cP(X,Y)$ satisfy $\operatorname{supp}\mu_y\subseteq q^{-1}(\{y\})$ for every $y\in Y$. Let $a(y)=\max_{x\in q^{-1}(\{y\})}\mu_y(\{x\})$ and $m=\inf_{y\in Y}a(y)$. Then $a\in C_b(Y,\mathbb R)$, $m\ge1/d$, and there is $h\in\Sect(q)$ such that $\mu_y(\{h(y)\})=a(y)$ for every $y\in Y$. For $0<r\le1$, $\min_{S\in\cA_r}\|T-S\|=\max\{0,1+r-2m\}$.
\end{theorem}
\begin{proof}
For an open neighborhood $U$ of $y\in Y$, we choose $f\in C_c(Y,\mathbb R)$ with $0\le f\le1$, $f(y)=1$ and $\operatorname{supp}f\subseteq U$. Since $Y$ satisfies $(\mathrm B)$, $\overline{U(f)}$ is a compact open neighborhood of $y$ contained in $U$.
We take a compact open partition $(V_j)_j$ of $Y$ as in \eqref{eq:compact-open-partition} and continuous maps $h_{j,i}:V_j\to X$, $1\le i\le d$, obtained by restricting the inverses in \eqref{eq:local-q-condition}. By \eqref{eq:local-atom-continuity}, the functions $a_{j,i}(y)=\mu_y(\{h_{j,i}(y)\})$ belong to $C(V_j,\mathbb R)$. Since $a|_{V_j}=\max_{1\le i\le d}a_{j,i}$, $a\in C_b(Y,\mathbb R)$.
For continuous maps $k,l:V_j\to X$ with $q\circ k=q\circ l=\operatorname{id}_{V_j}$, we write $u=a_k$ and $v=a_l$ as in \eqref{eq:local-map-continuity}. The function $w\in C(Y,\mathbb R)$ satisfies $w|_{V_j}=(u-v)^+$ and $w|_{Y\setminus V_j}=0$. The set $E=\overline{U(w)}$ is open and closed in $Y$, with $E\subseteq V_j$. $u\ge v$ on $E$ and $u\le v$ on $V_j\setminus E$. For $k_1|_E=k|_E$ and $k_1|_{V_j\setminus E}=l|_{V_j\setminus E}$, $k_1$ is continuous, $q\circ k_1=\operatorname{id}_{V_j}$ and $a_{k_1}=\max\{u,v\}$.
By induction on $d$, there are continuous maps $h_j:V_j\to X$ with $q\circ h_j=\operatorname{id}_{V_j}$ and $a_{h_j}=\max_{1\le i\le d}a_{j,i}$. We define $h|_{V_j}=h_j$. Then $h\in\Sect(q)$ and $\mu_y(\{h(y)\})=a(y)$ for every $y\in Y$. Since $\operatorname{card}(q^{-1}(\{y\}))=d$ and $\mu_y(X)=1$, $a(y)\ge1/d$. For $k\in\Sect(q)$, $m_k(T)\le m=m_h(T)$. Thus we have $M(T,q)=m$ and obtain the conclusion by Corollary~\ref{cor:q-distance}.
\end{proof}
\begin{theorem}\label{thm:compact-open-basis}
Let $Y$ be paracompact with a basis of compact open sets. Suppose $q$ satisfies \eqref{eq:local-q-condition} with $d\ge2$ and $T\in\cP(X,Y)$ with $\operatorname{supp}\mu_y\subseteq q^{-1}(\{y\})$ for every $y\in Y$. Let $a$ and $m$ be as in Theorem~\ref{thm:condition-B}. Then $a\in C_b(Y,\mathbb R)$, and for every $\varepsilon>0$, there is $h\in\Sect(q)$ such that $\mu_y(\{h(y)\})\ge a(y)-\varepsilon$ for every $y\in Y$. For $0<r\le1$, $\inf_{S\in\cA_r}\|T-S\|=\max\{0,1+r-2m\}$. The infimum need not be a minimum.
\end{theorem}
\begin{proof}
We take $V_j,h_{j,i}$ and $a_{j,i}$ as in the proof of Theorem~\ref{thm:condition-B}. Then $a|_{V_j}=\max_{1\le i\le d}a_{j,i}$, and $a\in C_b(Y,\mathbb R)$.
For $\varepsilon>0$ and $y\in V_j$, there is $i$ with $a_{j,i}(y)=a(y)$ and there is a compact open neighborhood $W\subseteq V_j$ of $y$ with $a_{j,i}|_W>a|_W-\varepsilon$. By compactness, we choose $W_1,\ldots,W_n$ with $V_j=\bigcup_{k=1}^n W_k$ and $a_{j,i_k}|_{W_k}>a|_{W_k}-\varepsilon$. As in \eqref{eq:compact-open-partition}, the nonempty sets $W'_k=W_k\setminus\bigcup_{l<k}W_l$ partition $V_j$. We define $h_j|_{W'_k}=h_{j,i_k}|_{W'_k}$ and $h|_{V_j}=h_j$. Then $h\in\Sect(q)$ and $\mu_y(\{h(y)\})\ge a(y)-\varepsilon$ for every $y\in Y$.
For $k\in\Sect(q)$, $m_k(T)\le m$. For every $\varepsilon>0$, the map $h$ above satisfies $m_h(T)\ge m-\varepsilon$. Thus we obtain $M(T,q)=m$. By Corollary~\ref{cor:q-distance}, we obtain $\inf_{S\in\cA_r}\|T-S\|=\max\{0,1+r-2m\}$. By Example~\ref{ex:no-minimum}, this infimum need not be a minimum.
\end{proof}

For Theorems~\ref{thm:open-connected-sets}, \ref{thm:condition-B}, \ref{thm:compact-open-basis}, take $Y=\{0\}$, $X=\{0,1\}$, $q(i)=0$ and $A=\tfrac12\delta_0$. Then $m=M(A,q)=1/2$, but $\operatorname{dist}(A,\cA_r)=1/2$, not $r$ (take $r=1$). For $A=\tfrac14\delta_0$, $m=1/4<1/d=1/2$. The selection and compactness conclusions still hold for positive contractions satisfying the support condition, since their proofs use continuity of the coefficients. For Corollary~\ref{cor:uniform-coefficients}, take $A=(\delta_0+\delta_1)/4$ and $r=1/4$. Then $\operatorname{dist}(A,\cA_r)=1/2$ (use coefficients $5/8,3/8$), not $1/4$.

\section{Idempotents and nearest homomorphisms}
The existence of a map selecting a point of maximal measure in each inverse image was studied above under conditions on $Y$. For two continuous functions on $Y$, the choice of a point giving the greater value is related to separation by open and closed sets. We give an operator characterization of this property. We then study extremally disconnected spaces for general pre-Markov operators, without the conditions on the surjection $q$.

By \cite[Proposition 4.5]{BR} and \cite{Tlh}, $Y$ is a $U$-space if and only if for disjoint $A=U(f), B=U(g)$ ($f,g\in C(Y,\mathbb R)$) there is an open and closed set $E$ with $A\subseteq E\subseteq Y\setminus B$. Condition (ii) below gives this property in terms of idempotents. We prove its equivalence with the operator conditions (iii) and (iv), under the stated hypotheses, and obtain the norm distance equality.

\begin{theorem}\label{thm:idempotent-conditions}
Let $Y$ be paracompact. Conditions (i)--(iii) are equivalent. If $Y$ has a basis of compact open sets, they are equivalent to (iv).
\begin{enumerate}
\item[(i)] $Y$ is a $U$-space.
\item[(ii)] For every $u\in C_b(Y,\mathbb R)$, there is an idempotent $e\in C_b(Y,\mathbb R)$ with $eu=u^+$.
\item[(iii)] For every nonempty locally compact Hausdorff space $X$, let $q:X\to Y$ satisfy \eqref{eq:local-q-condition}. For every $T\in\cP(X,Y)$ with $\operatorname{supp}\mu_y\subseteq q^{-1}(\{y\})$ for $y\in Y$, there is $h\in\Sect(q)$ such that $\mu_y(\{h(y)\})=\max_{x\in q^{-1}(\{y\})}\mu_y(\{x\})$ for every $y\in Y$.
\item[(iv)] For $X=Y\times\{0,1\}$, every $T\in\cP(X,Y)$ with $\operatorname{supp}\mu_y\subseteq\{(y,0),(y,1)\}$ for $y\in Y$ satisfies $\|T-H\|=\inf_{G\in\cH(X,Y)}\|T-G\|$ for some $H\in\cH(X,Y)$.
\end{enumerate}
Under (iii), for $q,T$ as in (iii) and $m$ as in Theorem~\ref{thm:condition-B}, $\min_{S\in\cA_r}\|T-S\|=\max\{0,1+r-2m\}$ for $0<r\le1$.
\end{theorem}
\begin{proof}
By the separation property in \cite[Proposition 4.5]{BR}, for disjoint sets $\{u>0\}$ and $\{u<0\}$, the separating open and closed set $E$ gives $e=\mathbf1_E$ with $eu=u^+$. Conversely, for disjoint $U(f),U(g)$, we take $u=|f|/(1+|f|)-|g|/(1+|g|)$. Then $E=\{e=1\}$ from (ii) separates $U(f)$ and $U(g)$. This proves (i)$\Leftrightarrow$(ii).

Suppose (ii) holds. For $y\in U$ with $U$ open, we choose $f\in C_c(Y,\mathbb R)$ with $0\le f\le1$, $f(y)=1$ and $\operatorname{supp}f\subseteq U$. For $u=f-1/2$, (ii) gives $y\in\{e=1\}\subseteq\{f\ge1/2\}\subseteq U$. Thus $Y$ has a compact open basis. We take the partition $(V_j)_j$ in \eqref{eq:compact-open-partition}. For continuous $k,l:V_j\to X$ with $q\circ k=q\circ l=\operatorname{id}_{V_j}$, take $e$ by (ii) for $u=a_l-a_k$ extended by zero. The map equal to $l$ on $V_j\cap\{e=1\}$ and $k$ elsewhere in $V_j$ is continuous and its coefficient equals $\max\{a_k,a_l\}$. By induction on $d$ we obtain $h_j:V_j\to X$ with $q\circ h_j=\operatorname{id}_{V_j}$ and $a_{h_j}=\max_{1\le i\le d}a_{j,i}$. The map $h$ given by $h|_{V_j}=h_j$ satisfies (iii), as in Theorem~\ref{thm:condition-B}.

For (iii)$\Rightarrow$(ii), let $v\in C_b(Y,\mathbb R)$, $\|v\|_\infty\le1$, $X=Y\times\{0,1\}$ and $q(y,i)=y$. We take the operator $T_v$ given by
\begin{equation}\label{eq:idempotent-example}
(T_vf)(y)=\frac{1+v(y)}2 f(y,0)+\frac{1-v(y)}2 f(y,1).
\end{equation}
As in Example~\ref{ex:connected-space}, $T_v\in\cP(X,Y)$ and $T_v^*\delta_y=\frac{1+v(y)}2\delta_{(y,0)}+\frac{1-v(y)}2\delta_{(y,1)}$. By (iii), we choose $k\in\Sect(q)$, $k(y)=(y,s(y))$. Then $v(y)>0\Rightarrow s(y)=0$ and $v(y)<0\Rightarrow s(y)=1$. For $e=\mathbf1_{\{s=0\}}$, $e^2=e$ and $ev=v^+$. For arbitrary $u\ne0$, take $v=u/\|u\|_\infty$. Then $eu=\|u\|_\infty ev=u^+$. For $u=0$, take $e=0$.

Suppose (iii) holds. The map $h$ in (iii) satisfies $m_h(T)=m=M(T,q)$. By Corollary~\ref{cor:q-distance} we obtain the distance to $\cA_r$ for every $0<r\le1$. For $T$ as in (iv), by \eqref{eq:norm-h}, $\|T-H_h\|=\min_{G\in\cH(X,Y)}\|T-G\|=2(1-m)$.

Suppose (iv) holds and $Y$ has a basis of compact open sets. For $u\in C_b(Y,\mathbb R)$, if $u=0$ or $Z(u)=\varnothing$, take $e=0$ or $e=\mathbf1_{\{u>0\}}$, respectively. Then $e^2=e$ and $eu=u^+$. Otherwise, set $v=u/\|u\|_\infty$ in \eqref{eq:idempotent-example}. Since $\inf_{y\in Y}|v(y)|=0$, by Theorem~\ref{thm:compact-open-basis} with $r=1$, $\inf_{G\in\cH(X,Y)}\|T_v-G\|=1$. By (iv), we choose $H_k\in\cH(X,Y)$ with $\|T_v-H_k\|=1$. By \eqref{eq:norm-h}, we obtain $\inf_{y\in Y}(T_v^*\delta_y)(\{k(y)\})=1/2$. Thus $k\in\Sect(q)$, and $k(y)=(y,s(y))$ with $s:Y\to\{0,1\}$ continuous. As above, $e=\mathbf1_{\{s=0\}}$ gives $eu=u^+$.
\end{proof}
Without a basis of compact open sets, (iv) of Theorem~\ref{thm:idempotent-conditions} does not imply (i). For $Y=\mathbb R$ and $X=Y\times\{0,1\}$, $\Sect(q)=\{h_0,h_1\}$ for $q(y,i)=y$ and $h_i(y)=(y,i)$. For every $T$ as in (iv), $\|T-H_k\|=2$ if $k\notin\Sect(q)$ by \eqref{eq:norm-h}, and the distances to $H_{h_0},H_{h_1}$ are at most $2$. Thus (iv) holds. For $u(y)=\tanh y$, (ii) fails since every continuous idempotent on $\mathbb R$ is constant.
The two half-lines are nonzero sets of continuous functions and cannot be separated by an open and closed set. Hence (i) fails.

\begin{theorem}\label{thm:homomorphisms-for-two-values}
Suppose $Y$ is paracompact and satisfies Theorem~\ref{thm:idempotent-conditions}(i). For $u\in C_b(Y,\mathbb R)$ with $\|u\|_\infty\le1$, put $X=Y\times\{0,1\}$, $q(y,i)=y$ and $m_u=\inf_{y\in Y}|u(y)|$. Let $T_u$ be as in \eqref{eq:idempotent-example}.
For every open and closed set $E\subseteq Y$, let $h_E(y)=(y,1-\mathbf1_E(y))$. Then $h_E\in\Sect(q)$ and $H_Ef=f\circ h_E$. Let $\MM=\{H\in\cH(X,Y):\|T_u-H\|=\inf_{G\in\cH(X,Y)}\|T_u-G\|\}$. Then:
\begin{enumerate}
\item[(i)] $\min_{H\in\cH(X,Y)}\|T_u-H\|=1-m_u$ and $\MM=\{H_E:E\text{ is open and closed},\ \{u>0\}\subseteq E\subseteq\{u\ge0\}\}$.
\item[(ii)] $\operatorname{card}(\MM)=1$ if and only if $\operatorname{int}Z(u)=\varnothing$.
\item[(iii)] For every $H\in\MM$, $\inf_{G\in\cH(X,Y)\setminus\{H\}}\|T_u-G\|=1+m_u$. This infimum is a minimum if and only if $\operatorname{int}\{y\in Y:|u(y)|=m_u\}\ne\varnothing$.
\end{enumerate}
\end{theorem}
\begin{proof}
For $H_k\in\cH(X,Y)$ with $k\notin\Sect(q)$, $m_k(T_u)=0$, and by \eqref{eq:norm-h}, we obtain $\|T_u-H_k\|=2$. Otherwise, $H_k=H_E$ for some open and closed set $E\subseteq Y$.
We write $s_E=2\mathbf1_E-1$. Then $(T_u^*\delta_y)(\{h_E(y)\})=(1+s_E(y)u(y))/2$. By \eqref{eq:norm-h}:
\begin{equation}\label{eq:two-values-fixed}
\|T_u-H_E\|=1-\inf_{y\in Y}s_E(y)u(y).
\end{equation}
Since $s_Eu\le|u|$, $\|T_u-H_E\|\ge1-m_u$. By Theorem~\ref{thm:idempotent-conditions}(ii), we choose an idempotent $e$ with $eu=u^+$. For $E_0=\{e=1\}$, $s_{E_0}u=|u|$ and $\|T_u-H_{E_0}\|=1-m_u$. If $s_E(y)u(y)<0$ for some $y\in Y$, then $\|T_u-H_E\|>1\ge1-m_u$. Thus $H_E\in\MM\iff s_Eu=|u|\iff\{u>0\}\subseteq E\subseteq\{u\ge0\}$.
For $E,B\subseteq Y$, write $E\triangle B=(E\setminus B)\cup(B\setminus E)$. For $H_{E_0}\in\MM$, we obtain $\MM=\{H_{E_0\triangle B}:B\subseteq Z(u),\ B\text{ is open and closed in }Y\}$. If $\operatorname{int}Z(u)\ne\varnothing$, there is a nonempty compact open set $B\subseteq Z(u)$. Then $H_{E_0\triangle B}\in\MM\setminus\{H_{E_0}\}$. Conversely, for distinct $H_E,H_F\in\MM$, $\varnothing\ne E\triangle F\subseteq\operatorname{int}Z(u)$.
For $H=H_E\in\MM$ and a nonempty open and closed set $B\subseteq Y$, set $E_B=E\triangle B$. Since $s_Eu=|u|$, $s_{E_B}u=|u|$ on $Y\setminus B$ and $s_{E_B}u=-|u|$ on $B$. By \eqref{eq:two-values-fixed}:
\begin{equation}\label{eq:two-values-other-fixed}
\|T_u-H_{E_B}\|=1+\sup_{y\in B}|u(y)|.
\end{equation}
For every $G\in\cH(X,Y)\setminus\{H\}$, if $G=H_{E_B}$ for some nonempty open and closed $B\subseteq Y$, use \eqref{eq:two-values-other-fixed}; otherwise $\|T_u-G\|=2$. Thus $\|T_u-G\|\ge1+m_u$. For $\varepsilon>0$, take a nonempty compact open set $B\subseteq\{y:|u(y)|<m_u+\varepsilon\}$. By \eqref{eq:two-values-other-fixed}, we obtain $\|T_u-H_{E_B}\|\le1+m_u+\varepsilon$.

Suppose $G=H_k\ne H$ and $\|T_u-G\|=1+m_u$. If $k\in\Sect(q)$, $G=H_{E_B}$ for some nonempty open and closed $B\subseteq Y$. By \eqref{eq:two-values-other-fixed}, we obtain $\sup_{y\in B}|u(y)|=m_u$, and hence $B\subseteq\{y:|u(y)|=m_u\}$. If $k\notin\Sect(q)$, then $2=1+m_u$ and $\{y:|u(y)|=m_u\}=Y$.
If $\operatorname{int}\{y:|u(y)|=m_u\}\ne\varnothing$, we choose a nonempty compact open set $B$ contained in this interior. By \eqref{eq:two-values-other-fixed}, we obtain $\|T_u-H_{E_B}\|=1+m_u$, with $H_{E_B}\ne H_E$.
\end{proof}
\begin{corollary}\label{cor:two-values-cases}
Suppose the assumptions of Theorem~\ref{thm:homomorphisms-for-two-values} hold. Then:
\begin{enumerate}
\item[(i)] If $m_u>0$, then $\MM=\{H\}$ and $\|T_u-G\|\ge\|T_u-H\|+2m_u$ for every $G\in\cH(X,Y)\setminus\{H\}$.
\item[(ii)] If $m_u=0$ and $\operatorname{int}Z(u)=\varnothing$, then $\MM=\{H\}$, and there are pairwise distinct $G_n\in\cH(X,Y)\setminus\{H\}$ with $\|T_u-G_n\|\to\|T_u-H\|$.
\item[(iii)] If $\operatorname{int}Z(u)\ne\varnothing$, then $\operatorname{card}(\MM)\ge2$.
\end{enumerate}
\end{corollary}
\begin{proof}
By Theorem~\ref{thm:homomorphisms-for-two-values}, (i) and (iii) hold. For (ii), let $H=H_{E_0}$. Since $m_u=0$ and $\operatorname{int}Z(u)=\varnothing$, we choose nonempty compact open sets $B_n$ with $0<\sup_{y\in B_n}|u(y)|<1/n$. The family $\{B_n:n\in\mathbb N\}$ is infinite. We pass to a subsequence of pairwise distinct sets, again denoted by $(B_n)$. For $G_n=H_{E_0\triangle B_n}$, we obtain by \eqref{eq:two-values-other-fixed} $\|T_u-G_n\|\to\|T_u-H\|$.
\end{proof}

A Hausdorff space $Y$ is called extremally disconnected if the closure of every open subset of $Y$ is open. The compact case of the topological argument below is given in \cite[Lemma 2.3]{Gleason}.

To pass from inverse images of finite cardinality to general measures $\mu_y$, we do not need a map giving $\sup_x\mu_y(\{x\})$ for every $y$. By \eqref{eq:norm-h}, a continuous proper map $h$ with $\mu_y(\{h(y)\})\ge\inf_z\sup_x\mu_z(\{x\})$ for every $y$ gives the least distance.

\begin{lemma}\label{lem:extremally-disconnected-selection}
Let $X,Y$ be nonempty locally compact Hausdorff spaces and let $Y$ be extremally disconnected. Suppose that $T\in\cP(X,Y)$ and $m=\inf_{y\in Y}\sup_{x\in X}\mu_y(\{x\})>0$. Then there is a continuous proper map $h:Y\to X$ such that $\mu_y(\{h(y)\})\ge m$ for every $y\in Y$. In particular, $m_h(T)=m$.
\end{lemma}
\begin{proof}
We put $F=\{(y,x)\in Y\times X:\mu_y(\{x\})\ge m\}$. Since each $\mu_y$ is a positive Radon measure with $\mu_y(X)=1$, the set of points $x\in X$ satisfying $\mu_y(\{x\})\ge m/2$ is finite and nonempty. Hence for each $y\in Y$ there is $x\in X$ with $\mu_y(\{x\})=\sup_{z\in X}\mu_y(\{z\})$. The projection $p:F\to Y$, $p(y,x)=y$, is surjective.

Suppose $(y_0,x_0)\notin F$. By the regularity of $\mu_{y_0}$, we choose $f\in C_c(X,\mathbb R)$ with $0\le f\le1$, $f=1$ on an open neighborhood $V$ of $x_0$ and $(Tf)(y_0)<m$. Since $Tf\in C_0(Y)$, there is an open neighborhood $U$ of $y_0$ such that $(Tf)(y)<m$ for $y\in U$. For $(y,x)\in U\times V$, $\mu_y(\{x\})\le(Tf)(y)<m$. Thus $F$ is closed in $Y\times X$.
Let $C\subseteq Y$ be nonempty and compact. For each $y\in C$, there is $f_y\in C_c(X,\mathbb R)$ with $0\le f_y\le1$ and $(Tf_y)(y)>1-m/2$. By compactness and the continuity of $Tf_y$, we choose $y_1,\ldots,y_n\in C$ such that for $f=\max_{1\le j\le n}f_{y_j}$, $(Tf)(z)>1-m/2$ for every $z\in C$. Let $K=\operatorname{supp}f$. Then $\mu_z(X\setminus K)<m/2$ for $z\in C$. Consequently, $p^{-1}(C)=F\cap(C\times K)$ is compact. Thus $p$ is proper. To see that $p$ is closed, take a closed subset $A\subseteq F$ and $y\notin p(A)$. For a compact neighborhood $C$ of $y$, the set $p(A\cap p^{-1}(C))$ is compact and does not contain $y$. The open set $\operatorname{int}C\setminus p(A\cap p^{-1}(C))$ contains $y$ and is disjoint from $p(A)$.
By Zorn's lemma, we choose a minimal closed subset $G\subseteq F$ with $p(G)=Y$. Let $(G_i)_i$ be a decreasing chain of closed subsets of $F$ with $p(G_i)=Y$. For each $y\in Y$, compactness of $p^{-1}(\{y\})$ gives $(\bigcap_i G_i)\cap p^{-1}(\{y\})\ne\varnothing$. Thus $p(\bigcap_i G_i)=Y$.

Suppose there are distinct points $a,b\in G$ with $p(a)=p(b)=y_0$. We choose disjoint open neighborhoods $W_1,W_2$ of $a,b$ in $G$, respectively. For $i=1,2$, put $U_i=Y\setminus p(G\setminus W_i)$. Since $p|_G$ is closed, $U_1,U_2$ are open. They are disjoint because every $z\in U_i$ satisfies $G\cap p^{-1}(\{z\})\subseteq W_i$.
For every open neighborhood $V$ of $y_0$, the set $W_i\cap p^{-1}(V)$ is nonempty and open in $G$. By the minimality of $G$, we find $z\in Y$ such that $G\cap p^{-1}(\{z\})\subseteq W_i\cap p^{-1}(V)$. Hence $z\in V\cap U_i$. Thus $y_0\in\overline{U_1}\cap\overline{U_2}$, a contradiction since in an extremally disconnected space disjoint open sets have disjoint closures.
Therefore $p|_G:G\to Y$ is a continuous closed bijection. We take $s=(p|_G)^{-1}$ and let $\pi_X:Y\times X\to X$ be the second projection. Then $h=\pi_X\circ s$ is continuous and $\mu_y(\{h(y)\})\ge m$ for every $y\in Y$.
For a compact set $D\subseteq X$, we choose $g\in C_c(X,\mathbb R)$ with $0\le g\le1$ and $g|_D=1$. Then $h^{-1}(D)\subseteq\{y\in Y:(Tg)(y)\ge m\}$. Since $h^{-1}(D)$ is closed and $Tg\in C_0(Y)$, $h^{-1}(D)$ is compact. Thus $h$ is proper and we obtain $m\le m_h(T)\le\inf_{y\in Y}\sup_{x\in X}\mu_y(\{x\})=m$.
\end{proof}

In Lemma~\ref{lem:extremally-disconnected-selection} we obtained a continuous proper map giving the least distance without the conditions on the supports of the measures. We now prove that the norm distance equality and the existence of such a map for every $X$ characterize extremally disconnected spaces $Y$.

\begin{theorem}\label{thm:extremally-disconnected-distance}
Let $Y$ be a nonempty locally compact Hausdorff space. These conditions are equivalent.
\begin{enumerate}
\item[(i)] $Y$ is extremally disconnected.
\item[(ii)] For every nonempty locally compact Hausdorff space $X$ and $T\in\cP(X,Y)$ with $m=\inf_{y\in Y}\sup_{x\in X}\mu_y(\{x\})>0$, there is $H_h\in\cH(X,Y)$ such that
\[
\min_{H\in\cH(X,Y)}\|T-H\|=\|T-H_h\|=2(1-m).
\]
\end{enumerate}
Under (i), for $X,T,m$ as in (ii) and every $0<r\le1$, $\min_{S\in\cA_r}\|T-S\|=\max\{0,1+r-2m\}$.
\end{theorem}
\begin{proof}
Suppose (i) holds. By Lemma~\ref{lem:extremally-disconnected-selection}, we choose a continuous proper map $h:Y\to X$ with $m_h(T)=m$. By \eqref{eq:hom-class}, $H_h\in\cH(X,Y)$. For every $H_k\in\cH(X,Y)$, $m_k(T)\le m$. We have $M(T)=m$ and, by \eqref{eq:norm-h}, $\|T-H_h\|=2(1-m)\le\|T-H_k\|$. By Theorem~\ref{thm:M-distance} and \eqref{eq:common-Ar-construction}--\eqref{eq:common-Ar-norm}, we obtain the equality for $\cA_r$.

Suppose (ii) holds. Let $U,V$ be disjoint nonempty open subsets of $Y$. For $W\in\{U,V\}$, let $X_W=(Y\times\{0,1\})/{\sim_W}$, where $(y,i)\sim_W(z,j)$ if $y=z$ and $(i=j\text{ or }y\notin W)$. Let $j_{W,i}:Y\to X_W$, $j_{W,i}(y)=[(y,i)]_W$, and $p_W:X_W\to Y$, $p_W([(y,i)]_W)=y$. The maps $j_{W,i}$ and $p_W$ are continuous. Distinct points with distinct images under $p_W$ have disjoint open neighborhoods. The sets $j_{W,0}(W)$ and $j_{W,1}(W)$ are disjoint and open in $X_W$. Thus $X_W$ is Hausdorff. For compact $C\subseteq Y$, $p_W^{-1}(C)=j_{W,0}(C)\cup j_{W,1}(C)$ is compact. Hence $X_W$ is locally compact. For compact $K\subseteq X_W$, $j_{W,i}^{-1}(K)$ is closed in $p_W(K)$, so $j_{W,i}$ is proper.

We take $X=X_U\sqcup X_V$ and $(Tf)(y)=\frac14\sum_{W\in\{U,V\}}\sum_{i=0}^{1}f(j_{W,i}(y))$. Then $T\in\cP(X,Y)$ and $m=1/2$. By (ii) and \eqref{eq:norm-h}, we obtain a continuous proper map $h:Y\to X$ with $\mu_y(\{h(y)\})\ge1/2$. For $y\in U$, the two points in $X_U$ have measure $1/4$ each, so $h(y)\in X_V$. For $y\in V$, $h(y)\in X_U$. The sets $h^{-1}(X_U)$ and $h^{-1}(X_V)$ are disjoint, open and closed. Thus we have $\overline U\cap\overline V=\varnothing$. For every open $U$ with $\varnothing\ne\overline U\ne Y$, take $V=Y\setminus\overline U$. Then $\overline U\subseteq Y\setminus\overline V=\operatorname{int}\overline U$. Thus $\overline U$ is open for every open $U$. We conclude (i).
\end{proof}

The condition $\mu_y(\{h(y)\})\ge m$ in Lemma~\ref{lem:extremally-disconnected-selection} does not imply $\mu_y(\{h(y)\})=\sup_x\mu_y(\{x\})$. The next example shows that an open proper surjection with compact inverse images of points cannot replace \eqref{eq:local-q-condition} in Theorems~\ref{thm:condition-B} and \ref{thm:idempotent-conditions}(iii).

\begin{example}\label{ex:compact-inverse-images}
Let $Y=\beta\mathbb N$ be the Stone--\v{C}ech compactification of the discrete space $\mathbb N$, $X=Y\times[0,2]$ and $q(y,x)=y$. Then $Y$ is compact and extremally disconnected, $q$ is a continuous open proper surjection and every $q^{-1}(\{y\})$ is compact. There is $T\in\cP(X,Y)$ with $\operatorname{supp}\mu_y\subseteq q^{-1}(\{y\})$ for every $y\in Y$ such that the function $y\mapsto\sup_{x\in X}\mu_y(\{x\})$ is discontinuous and no $h\in\Sect(q)$ satisfies $\mu_y(\{h(y)\})=\sup_{x\in X}\mu_y(\{x\})$ for every $y\in Y$.
\end{example}
\begin{proof}
By the extension property of the Stone--\v{C}ech compactification \cite[pp.~82--100]{GJ}, for every $A\subseteq\mathbb N$, the characteristic function $\mathbf1_A$ on $\mathbb N$ has a continuous extension to $Y$. Since $\mathbb N$ is dense in $Y$, this extension takes only the values $0,1$ and its set of value $1$ is $\overline A$. For every open subset $U$ of $Y$, $\overline U=\overline{U\cap\mathbb N}$ is therefore open. Thus $Y$ is extremally disconnected. The properties of $q$ follow from the product topology and the compactness of $X,Y$.

We take the continuous extensions $u_-,u_+:Y\to[0,2]$ of the functions $u_-(n)=1-1/(n+1)$ and $u_+(n)=1+1/(n+1)$ on $\mathbb N$. For $y\in Y\setminus\mathbb N$, $u_-(y)=u_+(y)=1$: $y\in\overline{\mathbb N\setminus F}$ for every finite $F\subseteq\mathbb N$, and $u_\pm(n)\to1$. For $f\in C_0(X)$, take
\[
(Tf)(y)=\tfrac25 f(y,0)+\tfrac3{10}f(y,u_-(y))+\tfrac3{10}f(y,u_+(y)).
\]
Then $Tf\in C_0(Y)$, $T\ge0$ and $\mu_y(X)=1$, with $\operatorname{supp}\mu_y\subseteq q^{-1}(\{y\})$. On $\mathbb N$, the three distinct points $(n,0),(n,u_-(n)),(n,u_+(n))$ have $\mu_n$ values $2/5,3/10,3/10$, respectively. For $y\in Y\setminus\mathbb N$, $\mu_y=\tfrac25\delta_{(y,0)}+\tfrac35\delta_{(y,1)}$.
We obtain $\sup_x\mu_y(\{x\})=2/5$ on the dense set $\mathbb N$ and $3/5$ on the nonempty set $Y\setminus\mathbb N$, so this function is discontinuous. If $h\in\Sect(q)$ satisfies $\mu_y(\{h(y)\})=\max_{x\in X}\mu_y(\{x\})$ for every $y\in Y$, then $h(n)=(n,0)$ on $\mathbb N$. Continuity gives $h(y)=(y,0)$ everywhere, contrary to $\mu_y(\{(y,0)\})=2/5<3/5$ on $Y\setminus\mathbb N$.
The compact extremally disconnected space $Y$ satisfies $(\mathrm B)$ and is a $U$-space. Condition \eqref{eq:local-q-condition} fails since each $q^{-1}(\{y\})=\{y\}\times[0,2]$ is infinite. For $h(y)=(y,0)$, $m_h(T)=m=2/5$. By Theorem~\ref{thm:extremally-disconnected-distance}, we obtain $\min_{H\in\cH(X,Y)}\|T-H\|=6/5$ and $\min_{S\in\cA_r}\|T-S\|=r+1/5$.
\end{proof}

The next example shows why Lemma~\ref{lem:extremally-disconnected-selection} needs $\mu_y(X)=1$: selection can fail even with $\sup_x\mu_y(\{x\})=2/5$ everywhere.

\begin{example}\label{ex:no-selection}
Let $Y=\beta\mathbb N$ be as in Example~\ref{ex:compact-inverse-images} and $X=\mathbb N\sqcup\{x_*\}$ with the discrete topology. For $f\in C_0(X)$ take
$(Af)(n)=\tfrac25 f(n)+(\tfrac25-\tfrac1{10n})f(x_*)$ for $n\in\mathbb N$,
and $(Af)(y)=\tfrac25 f(x_*)$ for $y\in Y\setminus\mathbb N$. Then $A$ is a positive contraction, $A\notin\cP(X,Y)$, and $\inf_y\sup_x(A^*\delta_y)(\{x\})=2/5$. There is no continuous map $h:Y\to X$ with $(A^*\delta_y)(\{h(y)\})\ge2/5$ for every $y\in Y$.
\end{example}
\begin{proof}
Since $f(n)\to0$, $(Af)(n)\to\tfrac25 f(x_*)$, so $Af$ is continuous on $Y$ by the extension property used in Example~\ref{ex:compact-inverse-images}. For $\nu_y=A^*\delta_y$, $0\le\nu_y(X)\le4/5$ and $\sup_x\nu_y(\{x\})=2/5$. We obtain $h(n)=n$ for any map satisfying $\nu_y(\{h(y)\})\ge2/5$. Every continuous map from compact $Y$ into discrete $X$ has finite image, a contradiction.
\end{proof}

The positive contraction $A=\tfrac12\delta_0$ on $X=\{0,1\},Y=\{0\}$ gives failure of the distance equalities in Theorems~\ref{thm:idempotent-conditions} and \ref{thm:extremally-disconnected-distance}. The equivalence of (i)--(iii) in Theorem~\ref{thm:idempotent-conditions} holds for positive contractions satisfying the support condition. The construction under (ii) uses only the continuous coefficients. The converse follows from \eqref{eq:idempotent-example}.

\section{Distances to other homomorphisms}
The uniqueness of a nearest homomorphism does not imply a strict separation of its distance from the distances to all other homomorphisms. We determine the infimum of these distances, first for the proper surjections of \eqref{eq:local-q-condition} and then for general pre-Markov operators on extremally disconnected $Y$.

\begin{theorem}\label{thm:second-homomorphism-distance}
Suppose $q$ satisfies \eqref{eq:local-q-condition} with $d\ge2$, $Y$ has a basis of compact open sets and $T\in\cP(X,Y)$ with $\operatorname{supp}\mu_y\subseteq q^{-1}(\{y\})$ for every $y\in Y$. Let $a$ and $m$ be as in Theorem~\ref{thm:condition-B}. Suppose there is $h\in\Sect(q)$ with $\mu_y(\{h(y)\})=a(y)$ for every $y\in Y$. Let $b(y)=\max_{x\in q^{-1}(\{y\})\setminus\{h(y)\}}\mu_y(\{x\})$, $B=\sup_{y\in Y}b(y)$ and $H=H_h$. Then $\min_{G\in\cH(X,Y)}\|T-G\|=\|T-H\|=2(1-m)$ and
\begin{equation}\label{eq:second-distance-other}
\inf_{\substack{G\in\cH(X,Y)\\G\ne H}}\|T-G\|=2(1-\min\{m,B\}).
\end{equation}
\begin{enumerate}
\item[(i)] $\|T-G\|>\|T-H\|$ for every $G\in\cH(X,Y)\setminus\{H\}$ if and only if $\operatorname{int}\{y\in Y:b(y)\ge m\}=\varnothing$.
\item[(ii)] The infimum in \eqref{eq:second-distance-other} is a minimum if and only if $\operatorname{int}\{y\in Y:b(y)\ge\min\{m,B\}\}\ne\varnothing$.
\end{enumerate}
\end{theorem}
\begin{proof}
We take $U,h_i,a_i$ as in the paragraph preceding \eqref{eq:local-atom-continuity}. Then $a|_U=\max_{1\le i\le d}a_i$ and $b|_U=\max_{1\le i<j\le d}\min\{a_i,a_j\}$. Thus $a,b\in C_b(Y,\mathbb R)$. Since $m_h(T)=m\ge1/d$ and $m_k(T)\le m$ for every $H_k\in\cH(X,Y)$, by \eqref{eq:norm-h}, $\|T-H_k\|\ge2(1-m)=\|T-H\|$.
For $H_k\in\cH(X,Y)\setminus\{H\}$, if $k\in\Sect(q)$, there is $y_0\in Y$ with $k(y_0)\ne h(y_0)$. Then $m_k(T)\le\mu_{y_0}(\{k(y_0)\})\le B$ and $m_k(T)\le m$. If $k\notin\Sect(q)$, then $m_k(T)=0$. By \eqref{eq:norm-h}, we obtain $\|T-H_k\|\ge2(1-\min\{m,B\})$.
For $\varepsilon>0$, we choose $y_0\in Y$ with $b(y_0)>B-\varepsilon$. For $U,h_i$ as above with $y_0\in U$, there is $k_0=h_i$ with $k_0(y_0)\ne h(y_0)$ and $a_{k_0}(y_0)=b(y_0)$. By \eqref{eq:local-map-continuity}, the set $O=\{y\in U:k_0(y)\ne h(y),\ a_{k_0}(y)>B-\varepsilon\}$ is open and contains $y_0$. For a nonempty compact open set $V\subseteq O$, let $k|_V=k_0|_V$ and $k|_{Y\setminus V}=h|_{Y\setminus V}$. Then $k\in\Sect(q)$, $k\ne h$ and $m_k(T)\ge\min\{m,B-\varepsilon\}$. By \eqref{eq:norm-h}, $\|T-H_k\|\le2(1-\min\{m,B-\varepsilon\})$.

For $0\le t\le m$, let $D_t=\{y\in Y:b(y)\ge t\}$. If $\operatorname{int}D_t\ne\varnothing$, for $y_0\in\operatorname{int}D_t$, there is an open neighborhood $U\subseteq\operatorname{int}D_t$ of $y_0$ and $h_i$ as above, with $h_1=h|_U$. For $2\le i\le d$, let $F_i=\{y\in U:a_i(y)\ge t\}$. By \eqref{eq:local-atom-continuity}, each $F_i$ is closed in $U$, and $U=\bigcup_{i=2}^d F_i$. Thus $\operatorname{int}_U F_i\ne\varnothing$ for some $i$. For a nonempty compact open set $V\subseteq F_i$, set $k$ as above with $k_0=h_i$. Then we obtain $k\in\Sect(q)\setminus\{h\}$ and $m_k(T)\ge t$.

Suppose $H_k\ne H$ and $\|T-H_k\|=2(1-m)$. Since $m>0$, $k\in\Sect(q)$. By \eqref{eq:norm-h}, we obtain $m_k(T)=m$. The set $\{y\in Y:k(y)\ne h(y)\}$ is nonempty, open and contained in $D_m$. Conversely, if $\operatorname{int}D_m\ne\varnothing$, take $k$ as above with $t=m$. By \eqref{eq:norm-h}, $\|T-H_k\|=2(1-m)=\|T-H\|$, with $H_k\ne H$.
For $c=\min\{m,B\}$, suppose $H_k\ne H$ and $\|T-H_k\|=2(1-c)$. If $k\in\Sect(q)$, then $\varnothing\ne\{y\in Y:k(y)\ne h(y)\}\subseteq D_c$. If $k\notin\Sect(q)$, then $c=0$ and $D_c=Y$. If $\operatorname{int}D_c\ne\varnothing$, choose $k$ as above with $t=c$. By \eqref{eq:norm-h} and \eqref{eq:second-distance-other} we obtain $2(1-c)\le\|T-H_k\|=2(1-m_k(T))\le2(1-c)$.
\end{proof}
\begin{corollary}\label{cor:second-distance-gap}
Under the assumptions of Theorem~\ref{thm:second-homomorphism-distance}, if $B<m$, then $\inf_{G\in\cH(X,Y)\setminus\{H\}}\|T-G\|-\|T-H\|=2(m-B)>0$. If $B=m$, then $\inf_{G\in\cH(X,Y)\setminus\{H\}}\|T-G\|=\|T-H\|$, and $\|T-G\|>\|T-H\|$ for every $G\in\cH(X,Y)\setminus\{H\}$ if and only if $\operatorname{int}\{y\in Y:b(y)\ge m\}=\varnothing$.
\end{corollary}
The next example gives $B<m$ in Theorem~\ref{thm:second-homomorphism-distance}, but $\inf_{G\ne H}\|T-G\|$ is not a minimum.

\begin{example}\label{ex:second-distance-first}
Let $Y=\mathbb N$, $X=Y\times\{1,2,3\}$ and $q(n,j)=n$. For $f\in C_0(X)$, take $(Tf)(n)=\frac35 f(n,1)+(\frac3{10}-\frac1{20n})f(n,2)+(\frac1{10}+\frac1{20n})f(n,3)$. As in Example~\ref{ex:unique-homomorphism}, $T\in\cP(X,Y)$. For $h(n)=(n,1)$, $a(n)=m=3/5$, $b(n)=3/10-1/(20n)$ and $B=3/10$. By Theorem~\ref{thm:second-homomorphism-distance}, $\|T-H_h\|=4/5$ and $\inf_{G\in\cH(X,Y)\setminus\{H_h\}}\|T-G\|=7/5$. Since $b(n)<B$ for every $n\in\mathbb N$, $\|T-G\|>7/5$ for every $G\in\cH(X,Y)\setminus\{H_h\}$.
The set $\{y:b(y)\ge\min\{m,B\}\}$ is empty, so the interior condition in Theorem~\ref{thm:second-homomorphism-distance}(ii) fails. The second distance cannot be a minimum.
\end{example}
The next example gives $B=m$, a unique nearest $H$, and $\inf_{G\ne H}\|T-G\|=\|T-H\|$.

\begin{example}\label{ex:second-distance-same}
Take $X,Y,q,h$ as in Example~\ref{ex:second-distance-first}. Take $(Tf)(n)=\frac25 f(n,1)+(\frac25-\frac1{10n})f(n,2)+(\frac15+\frac1{10n})f(n,3)$. As in Example~\ref{ex:second-distance-first}, $T\in\cP(X,Y)$, $a(n)=m=B=2/5$ and $b(n)=2/5-1/(10n)<m$. By Theorem~\ref{thm:second-homomorphism-distance}, $\|T-H_h\|=\inf_{G\in\cH(X,Y)\setminus\{H_h\}}\|T-G\|=6/5$. $\|T-G\|>6/5$ for every $G\in\cH(X,Y)\setminus\{H_h\}$.
Here $\{y:b(y)\ge m\}=\varnothing$. Thus uniqueness holds while the condition for a second minimum in Theorem~\ref{thm:second-homomorphism-distance}(ii) fails.
\end{example}
\begin{proof}
Take $g_n(k)=h(k)$ for $k\ne n$ and $g_n(n)=(n,2)$. Then $g_n\in\Sect(q)\setminus\{h\}$. By \eqref{eq:norm-h}, we obtain $\|T-H_{g_n}\|=6/5+1/(5n)\to6/5$.
\end{proof}

For Theorem~\ref{thm:second-homomorphism-distance} and Corollary~\ref{cor:second-distance-gap}, take $Y=\{0,1\}$, $X=Y\times\{1,2,3\}$, $q(y,i)=y$ and coefficients $(9/20,3/10,1/4)$ at $0$, $(7/20,29/100,0)$ at $1$ for a positive contraction $A$. Then $m=7/20$ and $B=3/10<m$. For $h(y)=(y,1)$, $\|A-H_h\|=11/10$, using $\|\mu-\delta_x\|=1+\mu(X)-2\mu(\{x\})$ for $\mu\ge0$, $\mu(X)\le1$. The map $k(0)=(0,1), k(1)=(1,2)$ has the same distance, since the distance on the second point is $53/50<11/10$. Both homomorphisms are nearest: each $x\in X$ satisfies $(A^*\delta_0)(\{x\})\le9/20$. The value $2(1-m)=13/10$ and the strict inequality in (i) fail; $\inf_{G\ne H_h}\|A-G\|=\|A-H_h\|$.

For Theorem~\ref{thm:homomorphisms-for-two-values} and Corollary~\ref{cor:two-values-cases}, take $Y=\{0\}$ and $u=1$. Replacing $T_u=\delta_{(0,0)}$ by $cT_u$, $0<c<1$, changes the two distances from $0,2$ to $1-c,1+c$. For $Y=\{0,1\}$ take $A$ equal to $T_u$ at $0$ and zero at $1$. For $i=0,1$, take $h_i(0)=(0,0)$ and $h_i(1)=(1,i)$. Both $H_{h_i}$ are nearest to $A$ at distance one, but $u=1$ has no zeros.

For extremally disconnected spaces, we omit the conditions on $q$ in Theorem~\ref{thm:second-homomorphism-distance}.

For general pre-Markov operators, the supremum of the values on singletons other than $\{h(y)\}$ need not be continuous in $y$. A different continuous map must differ from $h$ on a nonempty open set. Thus we study the existence of such an open set in the next theorem.

\begin{theorem}\label{thm:second-distance-ed}
Let $Y$ be extremally disconnected and $T\in\cP(X,Y)$ with $m=\inf_y\sup_x\mu_y(\{x\})>0$. Let $H_h$ be a nearest member of $\cH(X,Y)$ and suppose $\cH(X,Y)\setminus\{H_h\}\ne\varnothing$. For $0\le t\le1$, put $b_h(y)=\sup_{x\ne h(y)}\mu_y(\{x\})$ (with $\sup\varnothing=0$), $D_t(h)=\{y:b_h(y)\ge t\}$, $B_h=\sup\{t\in[0,1]:\operatorname{int}D_t(h)\ne\varnothing\}$ and $s_h=\min\{m,B_h\}$. Then
\begin{equation}\label{eq:second-distance-ed}
\inf_{G\in\cH(X,Y)\setminus\{H_h\}}\|T-G\|=2(1-s_h).
\end{equation}
The infimum is a minimum if and only if $\operatorname{int}D_{s_h}(h)\ne\varnothing$. The homomorphism $H_h$ is the unique nearest member if and only if $\operatorname{int}D_m(h)=\varnothing$.
\end{theorem}
\begin{proof}
By Theorem~\ref{thm:extremally-disconnected-distance} and \eqref{eq:norm-h}, $m_h(T)=m$. Let $0<t\le m$. If $H_k\ne H_h$ and $m_k(T)\ge t$, then the nonempty open set $\{y:k(y)\ne h(y)\}$ is contained in $D_t(h)$.

Conversely, suppose $O=\operatorname{int}D_t(h)\ne\varnothing$. Put $a_0=\inf_{y\in O}\mu_y(\{h(y)\})$ and choose $y_0\in O$ with $\mu_{y_0}(\{h(y_0)\})<a_0+t/2$. By \eqref{eq:regularity}, we take $f\in C_c(X,\mathbb R)$ with $0\le f\le1$, $f=1$ on an open neighborhood $V$ of $h(y_0)$ and $(Tf)(y_0)<a_0+t$. The open set $O\cap h^{-1}(V)\cap\{Tf<a_0+t\}$ contains $y_0$. Since $Y$ is locally compact and extremally disconnected, we choose a nonempty compact open set $C$ in this set. For $y\in C$,
$\mu_y(V\setminus\{h(y)\})\le(Tf)(y)-a_0<t$.
Since $b_h(y)\ge t>0$, some $x\in X\setminus V$ satisfies $\mu_y(\{x\})\ge t$.
As in the proof of Lemma~\ref{lem:extremally-disconnected-selection}, $F=\{(y,x)\in C\times(X\setminus V):\mu_y(\{x\})\ge t\}$ is compact and its projection onto $C$ is surjective. The argument with a minimal closed subset in that proof gives a continuous map $k_0:C\to X\setminus V$ with $\mu_y(\{k_0(y)\})\ge t$ on $C$. We set $k=k_0$ on $C$ and $k=h$ on $Y\setminus C$. Then $k$ is continuous and proper, $k\ne h$ and $m_k(T)\ge t$.
Thus, for $0<t\le m$, there is $H_k\ne H_h$ with $m_k(T)\ge t$ if and only if $\operatorname{int}D_t(h)\ne\varnothing$. By the definition of $B_h$ and \eqref{eq:norm-h}, we obtain \eqref{eq:second-distance-ed} and the condition for a minimum when $s_h>0$. If $s_h=0$, every $G\ne H_h$ has distance two from $T$ and $D_0(h)=Y$. We obtain the last conclusion by taking $t=m$.
\end{proof}

In Example~\ref{ex:compact-inverse-images}, for $h(y)=(y,0)$, $m=2/5$, $b_h=3/10$ on $\mathbb N$ and $b_h=3/5$ on $Y\setminus\mathbb N$. Since $\mathbb N$ is dense in $Y$, $B_h=3/10$, while $\sup_y b_h(y)=3/5$. By Theorem~\ref{thm:second-distance-ed}, $H_h$ is the unique nearest homomorphism, at distance $6/5$, and $\min_{G\ne H_h}\|T-G\|=7/5$. Thus $B_h$ cannot be replaced by $\sup_y b_h(y)$.

\section{Distances to pre-Markov operators and homomorphisms}
For positive bounded operators, the norm distance to pre-Markov operators need not be given by $\|e_Y-T^{**}e_X\|$ if $a(y)=\mu_y(X)$ is discontinuous. We determine the distance in terms of $a$ and its upper semicontinuous envelope and study the existence of one operator giving both norm and essential norm distances for positive contractions. We first note that if $\cP(X,Y)\ne\varnothing$ and $X$ is paracompact, then $Y$ is paracompact.

To see this, we take $P\in\cP(X,Y)$ and a continuous partition of unity $(f_i)_{i\in I}$ on $X$ with compact supports \cite{Engelking}. Put $p_i=Pf_i$. The finite sums of $f_i$ are at most $1$, and for each compact set one such sum is $1$ on that set. By \eqref{eq:regularity}, $\sum_{i\in I}p_i(y)=1$ for $y\in Y$, where the sum is the supremum over finite subsets of $I$. Since all $p_i$ are nonnegative and continuous, for every $y\in Y$ and $\varepsilon>0$ a finite subset $I_0\subseteq I$ satisfies $\sum_{i\notin I_0}p_i<\varepsilon$ on an open neighborhood of $y$. Thus $m=\max_{i\in I}p_i$ is continuous and positive. For $i\in I$ and $n\ge0$, take $V_{i,n}=\{y:p_i(y)>m(y)/2,\ 2^{-n-1}<m(y)<2^{-n+1}\}$. The sets $V_{i,n}$ are open, their union is $Y$, and $\overline{V_{i,n}}\subseteq\{p_i\ge2^{-n-2}\}$ is compact. Each point has an open neighborhood intersecting only finitely many $V_{i,n}$ by the preceding property of $(p_i)_{i\in I}$. Given a family of open sets with union $Y$, choose finitely many of its members with union containing each $\overline{V_{i,n}}$ and intersect them with $V_{i,n}$. Thus $Y$ is paracompact.

We now obtain the norm distance equality.

\begin{theorem}\label{thm:distance-pre-markov}
Suppose $\cP(X,Y)\ne\varnothing$ and $T:C_0(X)\to C_0(Y)$ is a positive bounded linear operator. For $y\in Y$, let $a(y)=\mu_y(X)$ and $a^*(y)=\inf_{U\ni y}\sup_{z\in U}a(z)$, where $U$ is open. Suppose $a$ is continuous or one of $X,Y$ is paracompact. Let $N=\sup_{y\in Y}(|1-a(y)|+a^*(y)-a(y))$. Then there is $S\in\cP(X,Y)$ such that
\begin{equation}\label{eq:distance-positive-pre-markov}
\|T-S\|=\min_{P\in\cP(X,Y)}\|T-P\|=N.
\end{equation}
If $\|T\|\le1$, let $D=1+a^*-2a$, $J=\sup_{y\in Y}(a^*(y)-a(y))$, $L=\inf_{E\subseteq Y\text{ compact}}\sup_{y\notin E}D(y)$, with $\sup\varnothing=0$, and $E_0=\max\{J,L\}$. Then $S$ can be chosen such that, for some $K\in\mathcal L(C_0(X),C_0(Y))$ with $\dim K(C_0(X))\le1$,
\begin{equation}\label{eq:ess-distance-positive-pre-markov}
\|T-S-K\|=\|T-S\|_{\ess}=\min_{P\in\cP(X,Y)}\|T-P\|_{\ess}=E_0.
\end{equation}
If $a$ is continuous, then $N=\|e_Y-T^{**}e_X\|$.

Without these hypotheses on $a,X,Y$, if \eqref{eq:distance-positive-pre-markov} holds for every positive contraction $T:C_0(X)\to C_0(Y)$, then for every such $T$ there is one $S$ giving \eqref{eq:distance-positive-pre-markov} and \eqref{eq:ess-distance-positive-pre-markov}, with $\dim K(C_0(X))\le1$.
\end{theorem}
\begin{proof}
For $S\in\cP(X,Y)$ and a compact operator $K:C_0(X)\to C_0(Y)$, let $\lambda_y=(T-S-K)^*\delta_y$ and $\kappa(y)=(K^*\delta_y)(X)$. As in the proof of Theorem~\ref{thm:outside-compact}, finite subsets of $C_0(Y)$ approximating $K$ on the closed unit ball give $\|K^*\delta_y-K^*\delta_z\|\to0$ as $z\to y$ and $\{y:\|K^*\delta_y\|\ge\varepsilon\}$ compact for $\varepsilon>0$. Thus $\kappa\in C_0(Y)$.
For $y\in Y$ and $\varepsilon>0$, by \eqref{eq:regularity}, we choose $f\in C_c(X,\mathbb R)$ with $0\le f\le1$ and $|\lambda_y(f)-\lambda_y(X)|<\varepsilon$ (using $|\lambda_y|$). Since $\lambda_y(X)=a(y)-1-\kappa(y)$, there is an open neighborhood $U$ of $y$ such that $|\lambda_z(f)-\lambda_y(X)|<2\varepsilon$ and $|\kappa(z)-\kappa(y)|<\varepsilon$ for $z\in U$. There is $z\in U$ with $a(z)>a^*(y)-\varepsilon$. We obtain
$\|\lambda_z\|\ge\left|\int_X f\,\mathrm d\lambda_z\right|+\left|\int_X(1-f)\,\mathrm d\lambda_z\right|\ge|a(y)-1-\kappa(y)|+a^*(y)-a(y)-6\varepsilon$.
For $\varepsilon\downarrow0$ we have
\begin{equation}\label{eq:positive-distance-lower}
\|T-S-K\|\ge |a(y)-1-\kappa(y)|+a^*(y)-a(y)\quad(y\in Y).
\end{equation}
For $K=0$, we obtain from \eqref{eq:positive-distance-lower} the lower bound in \eqref{eq:distance-positive-pre-markov}. If $\|T\|\le1$, for compact $K$ it gives $\|T-S-K\|\ge J$. For $\varepsilon>0$, there is a compact $E\subseteq Y$ with $|\kappa(y)|<\varepsilon$ for $y\notin E$. By \eqref{eq:positive-distance-lower}, $\|T-S-K\|\ge\sup_{y\notin E}D(y)-\varepsilon\ge L-\varepsilon$.

By the argument for \eqref{eq:adjoint-measure-integral}, $a$ is lower semicontinuous, and $a^*$ is upper semicontinuous by definition. Let $g_0=\max\{0,(1+a^*-N)/2\}$. Since $N\ge1+a^*-2a$ and $N\ge a^*-1$, $g_0\le\min\{a,1\}$. For $\|T\|>1$, set $g=g_0$. For $\|T\|\le1$, $D$ is upper semicontinuous. For $n\ge0$, the sets $F_n=\{y:D(y)-L\ge2^{-n}\}$ are compact by the definition of $L$. By \cite{Rudin}, we choose $\varphi_n\in C_c(Y,\mathbb R)$ with $0\le\varphi_n\le1$ and $\varphi_n|_{F_n}=1$. Let $w=\sum_{n\ge0}2^{1-n}\varphi_n\in C_0(Y,\mathbb R)$. For $0<t=D(y)-L\le2$, let $n=\min\{j\in\mathbb Z_{\ge0}:2^{-j}\le t\}$. Then $w(y)\ge\sum_{j\ge n}2^{1-j}\ge t$. Thus $w\ge(D-L)^+$. In this case, let $g=\max\{g_0,a^*-J,(1+a^*-L-w)/2\}\le a$. In both cases, $g$ is upper semicontinuous and $g\le\min\{a,1\}$.
If $a$ is continuous, we take $b=\min\{a,1\}$. Otherwise $Y$ is normal and by \cite[Theorem 1]{GS} there is $b\in C_b(Y,\mathbb R)$ with $g\le b\le\min\{a,1\}$. Since $a\le a^*$, $1+a-2b\le N$. If $\|T\|\le1$,
\begin{equation}\label{eq:positive-distance-upper}
a-b\le J,\qquad 1+a-2b\le N,\qquad 1+a-2b-w\le L.
\end{equation}

We construct $0\le R\le T$ with $(R^*\delta_y)(X)=b(y)$ for every $y\in Y$. If $a$ is continuous, we take $Rf=Tf/\max\{1,a\}$. For discontinuous $a$ and paracompact $Y$, let $0\le A\le T$, $h\in C_b(Y,\mathbb R)$, $0\le h(y)\le(A^*\delta_y)(X)$ and $\varepsilon>0$. By \eqref{eq:regularity}, there is $f_y\in C_c(X,\mathbb R)$ with $0\le f_y\le1$ and $(Af_y)(y)>h(y)-\varepsilon$. This inequality holds on an open neighborhood $U_y$ of $y$. By \cite{Engelking}, we choose a continuous partition of unity $(\theta_i)_{i\in I}$ with $\operatorname{supp}\theta_i\subseteq U_{y_i}$. For each $y\in Y$, there is an open $V\ni y$ with $\operatorname{card}\{i:V\cap\operatorname{supp}\theta_i\ne\varnothing\}<\infty$. Let $Bf=\sum_{i\in I}\theta_i A(f_{y_i}f)$ and $v=\sum_{i\in I}\theta_i Af_{y_i}$. Since $|Bf|\le A|f|$, $B$ maps into $C_0(Y)$, $0\le B\le A$ and $v(y)=(B^*\delta_y)(X)>h(y)-\varepsilon$. Multiplying $Bf$ by $\min\{1,h/v\}$ on $\{v>0\}$ and taking zero on $\{v=0\}$ gives $B_0$ with $0\le B_0\le A$. Continuity at $v=0$ follows from $|B_0f|\le v\|f\|_\infty$. Then $(B_0^*\delta_y)(X)=\min\{h(y),v(y)\}$.
We take $R_0=0$. For $n\ge1$, use the construction above with $A=T-R_{n-1}$, $h(y)=b(y)-(R_{n-1}^*\delta_y)(X)$ and $\varepsilon=2^{-n}$, and set $R_n=R_{n-1}+B_0$. Thus $0\le R_n\le T$ and $0\le b(y)-(R_n^*\delta_y)(X)\le2^{-n}$. For $k>n$, \eqref{eq:operator-measures-norm} gives $\|R_k-R_n\|\le2^{-n}$. The norm limit $R$ of $(R_n)$ has the required properties.
For $P\in\cP(X,Y)$ and $\|T\|>1$, let $S=R+(1-b)P$. Then $S\in\cP(X,Y)$ and $\|T-S\|\le\sup_y(1+a(y)-2b(y))\le N$. By \eqref{eq:positive-distance-lower}, we obtain \eqref{eq:distance-positive-pre-markov}. For $\|T\|\le1$, $x_0\in X$ and $c=\min\{1-b,w\}\in C_0(Y,\mathbb R)$, we take $(Sf)(y)=(Rf)(y)+(1-b(y)-c(y))(Pf)(y)+c(y)f(x_0)$ and $(Kf)(y)=-c(y)f(x_0)$. Since $S\ge0$ and $(S^*\delta_y)(X)=1$, $S\in\cP(X,Y)$, and $\dim K(C_0(X))\le1$. By \eqref{eq:operator-measures-norm} and \eqref{eq:positive-distance-upper}, $\|T-S\|\le\sup_y(1+a(y)-2b(y))\le N$ and
$\|T-S-K\|\le\sup_y(1+a(y)-2b(y)-c(y))\le\max\{J,L\}$,
since $1+a-2b-c=\max\{a-b,1+a-2b-w\}$. Using the lower bounds in \eqref{eq:positive-distance-lower}, we obtain both equalities with this choice of $S$. If $a$ is continuous, then $a^*=a$ and \eqref{eq:adjoint-measure-integral} gives $N=\|e_Y-T^{**}e_X\|$ (by linearity for complex measures).

For the last part, suppose \eqref{eq:distance-positive-pre-markov} holds for every positive contraction and let $T$ be such an operator. Fix $x_0\in X$ and put $e=E_0\le N$. If $e=N$, we take $S$ as in \eqref{eq:distance-positive-pre-markov} and $K=0$. If $e=0$, then $J=L=0$, $a=a^*$ and $1-a\in C_0(Y)$. We take $(Sf)(y)=(Tf)(y)+(1-a(y))f(x_0)$ and $K=T-S$. The two equalities hold by \eqref{eq:operator-measures-norm} and \eqref{eq:positive-distance-lower}.
Let $0<e<N$ and take $w$ as above. Put $\eta=w/(e+w)$ and $T_1=(1-\eta)T+\eta P$, with $P\in\cP(X,Y)$. Then $T_1$ is a positive contraction. For $a_1(y)=(T_1^*\delta_y)(X)$, we have $a_1=(1-\eta)a+\eta$ and $a_1^*=(1-\eta)a^*+\eta$. Thus $1+a_1^*-2a_1=(1-\eta)D\le e$. We obtain $S_1\in\cP(X,Y)$ with $\|T_1-S_1\|\le e$. Thus $\|(T-S_1)^*\delta_y\|\le e+2\eta(y)$.
Since $2(a^*-a)\le D$ and $L\le e$, the set $F_0=\{D\ge3e/2\}\cup\{\eta\ge(N-e)/2\}$ is compact. We choose a nonzero $\chi\in C_c(Y,\mathbb R)$ with $0\le\chi\le1$ and $\chi|_{F_0}=1$. Let $F=\operatorname{supp}\chi$. For $G\subseteq Y$, write $T_Gf=(Tf)|_G$ and $P_Gf=(Pf)|_G$. Since $F$ is compact and $P_F\in\cP(X,F)$, the first part gives $S_0\in\cP(X,F)$ and $c_0\in C(F,\mathbb R)$, $0\le c_0\le1$, such that $\|(T_F-S_0)^*\delta_y\|\le N$ and $\|(T_F-S_0)^*\delta_y+c_0(y)\delta_{x_0}\|\le e$ on $F$. The upper semicontinuous envelope on $F$ is at most $a^*|_F$, and $L=0$ for compact $F$.

Let $W=\{\eta(1-\chi)>0\}$. It is $\sigma$-compact, and $a^*-a<3e/4$ on $W$. If $W\ne\varnothing$, take compact neighborhoods $F_i\subseteq W$ and a continuous partition of unity $(\theta_i)_{i\in I}$ on $W$ with $\operatorname{supp}\theta_i\subseteq\operatorname{int}_W F_i$. On each $F_i$, take $S_i'$ and $c_i'$ as for $F$, with $3e/4$ in place of $e$. Put $S_Wf=\sum_i\theta_i S_i'f$ and $c_W=\sum_i\theta_i c_i'$. Then $S_Wf\in C_b(W,\mathbb C)$, $\|S_Wf\|_\infty\le\|f\|_\infty$, $(S_W^*\delta_y)(X)=1$ on $W$, and $c_W\in C_b(W,\mathbb R)$, $0\le c_W\le1$. We obtain $\|(T_W-S_W)^*\delta_y\|\le N$ and $\|(T_W-S_W)^*\delta_y+c_W(y)\delta_{x_0}\|\le3e/4$ on $W$.

Put $\tau=8\eta/(e+8\eta)$ and take $Sf=\chi S_0f+(1-\chi)(1-\tau)S_1f+(1-\chi)\tau S_Wf$ and $Kf=-cf(x_0)$, where $c=\chi c_0+(1-\chi)\tau c_W$. Products with functions on $F,W$ are extended by zero outside these sets; terms on $W$ are zero if $W=\varnothing$. The coefficients are continuous, and $\chi,\tau\in C_0(Y,\mathbb R)$. Thus $S\in\cP(X,Y)$, $c\in C_0(Y,\mathbb R)$ and $\dim K(C_0(X))\le1$. If $\chi(y)<1$, then $e+2\eta(y)<N$. Since $(1-\tau)(e+2\eta)+3e\tau/4=e$, the preceding inequalities give $\|T-S\|\le N$ and $\|T-S-K\|\le e$. By \eqref{eq:positive-distance-lower}, we obtain both equalities.
\end{proof}

The hypothesis $\|T\|\le1$ in \eqref{eq:ess-distance-positive-pre-markov} cannot be omitted with $D=|1-a|+a^*-a$. Take $X=Y=[0,1]$ and $T=cI$, where $I$ is the identity operator and $c>1$. Then $a=a^*=c$, $D=N=c-1$ and $J=L=E_0=0$. Since $C_0(X)$ is infinite dimensional, $\|I\|_{\ess}=1$: a compact operator at distance less than one from $I$ would be invertible. For every $S\in\cP(X,Y)$, $\|T-S\|_{\ess}\ge c-\|S\|_{\ess}\ge c-1$. As $\|T-I\|=c-1$, we obtain $\min_{S\in\cP(X,Y)}\|T-S\|_{\ess}=c-1>E_0$.

The example above shows that the contraction hypothesis in the essential norm equality cannot be omitted in general. For a positive weighted composition operator $W=wH_h$ with $H_h\in\cH(X,Y)$ we obtain both distance equalities without this hypothesis. The essential norm distance depends on the sets $h(\{w>1+t\})$, $t>0$, and the values of $w$ outside compact sets in $Y$.

\begin{theorem}\label{thm:weighted-distance}
Let $h:Y\to X$ be a continuous proper map and $w\in C_b(Y,\mathbb R)$, $w\ge0$. Take $W=wH_h$. Put $b=(w-1)^+$, $c=(1-w)^+$,
\[
B=\inf_{F\subseteq X\text{ finite}}\sup_{h(y)\notin F}b(y),\quad L=\inf_{E\subseteq Y\text{ compact}}\sup_{y\notin E}c(y),
\]
with $\sup\varnothing=0$. Then there is $S\in\cP(X,Y)$ and a compact operator $K$ such that
\[
\|W-S\|=\min_{P\in\cP(X,Y)}\|W-P\|=\|w-1\|_\infty,
\]
\[
\|W-S-K\|=\|W-S\|_{\ess}=\min_{P\in\cP(X,Y)}\|W-P\|_{\ess}=\max\{B,L\}.
\]
\end{theorem}
\begin{proof}
Let $P\in\cP(X,Y)$ and $K_0$ be compact. The function $a$ in Theorem~\ref{thm:distance-pre-markov} is $w$, and \eqref{eq:positive-distance-lower} gives $\|W-P\|\ge\|w-1\|_\infty$ and $\|W-P-K_0\|\ge L$, since $y\mapsto(K_0^*\delta_y)(X)$ belongs to $C_0(Y)$.
For $\varepsilon>0$ we choose finitely many measures $\lambda_1,\ldots,\lambda_n$ such that $\min_j\|K_0^*\delta_y-\lambda_j\|<\varepsilon$ for every $y$. Their existence follows from compactness of $K_0^*$ on the closed unit ball. For each $j$ the set $\{x:|\lambda_j|(\{x\})\ge\varepsilon\}$ is finite. Let $F$ be their union. Then $|(K_0^*\delta_y)(\{x\})|<2\varepsilon$ for $x\notin F$. Since $(P^*\delta_y)(X)=1$ and $P\ge0$, for $h(y)\notin F$ and $b(y)>0$ we have
$\|W-P-K_0\|\ge b(y)-2\varepsilon$. Letting $\varepsilon\downarrow0$, we obtain $\|W-P-K_0\|\ge B$.
By the definition of $L$, $d=(c-L)^+\in C_0(Y,\mathbb R)$. For $x_0\in X$ we take
$(Sf)(y)=(1-d(y))f(h(y))+d(y)f(x_0)$.
Then $S\in\cP(X,Y)$. For $w(y)\ge1$, $(W-S)^*\delta_y=b(y)\delta_{h(y)}$; for $w(y)<1$, $(S-W)^*\delta_y=(c(y)-d(y))\delta_{h(y)}+d(y)\delta_{x_0}$. By \eqref{eq:operator-measures-norm}, $\|W-S\|=\|w-1\|_\infty$.
Let $Kf=(b-B)^+H_hf-df(x_0)$. For $\varepsilon>0$, the image under $h$ of $\{b>B+\varepsilon\}$ is finite by the definition of $B$. Hence $f\mapsto (b-B-\varepsilon)^+H_hf$ has finite dimensional image and its distance to $(b-B)^+H_h$ is at most $\varepsilon$. Thus $K$ is compact. Since $bc=0$,
$W-S-K=(\min\{b,B\}-\min\{c,L\})H_h$.
We obtain $\|W-S-K\|\le\max\{B,L\}$ and, with the lower bounds, both distance equalities.
\end{proof}

For positive contractions we next characterize zero essential norm distance without topological restrictions.

\begin{corollary}\label{cor:zero-essential}
Let $T:C_0(X)\to C_0(Y)$ be a positive contraction and $a(y)=(T^*\delta_y)(X)$. These conditions are equivalent.
\begin{enumerate}
\item[(i)] $\inf_{S\in\cP(X,Y)}\|T-S\|_{\ess}=0$ (with $\inf\varnothing=+\infty$).
\item[(ii)] $1-a\in C_0(Y)$.
\item[(iii)] There is $S\in\cP(X,Y)$ with $S\ge T$ and $\dim((S-T)(C_0(X)))\le1$.
\end{enumerate}
Under (iii), $\|S-T\|=\|e_Y-T^{**}e_X\|$.
\end{corollary}
\begin{proof}
The lower bounds $J,L$ in the proof of Theorem~\ref{thm:distance-pre-markov} hold without additional topological assumptions. Thus (i) implies $J=L=0$, so $a=a^*$ is continuous and $D=1-a\in C_0(Y)$. If (ii) holds, for $x_0\in X$ we take $(Sf)(y)=(Tf)(y)+(1-a(y))f(x_0)$. Then $S\ge T$, $(S^*\delta_y)(X)=1$ and $\dim((S-T)(C_0(X)))\le1$. Thus $S\in\cP(X,Y)$. By the definition of the essential norm, (iii) implies (i). Under (iii), $S-T\ge0$ and $((S-T)^*\delta_y)(X)=1-a(y)$. By \eqref{eq:operator-measures-norm} and \eqref{eq:adjoint-measure-integral}, we obtain $\|S-T\|=\sup_y(1-a(y))=\|e_Y-T^{**}e_X\|$.
\end{proof}

The next conditions on $X,Y$ imply continuity of $a$ for every positive bounded operator.

\begin{corollary}\label{cor:cardinal-distance}
Suppose $\cP(X,Y)\ne\varnothing$ and there is an infinite cardinal $\kappa$ such that:
\begin{enumerate}
\item[(i)] Every union of at most $\kappa$ compact subsets of $X$ is contained in a compact subset of $X$.
\item[(ii)] For $A\subseteq Y$ and $y\in\overline A$, there is $B\subseteq A$ with $\operatorname{card}B\le\kappa$ and $y\in\overline B$.
\end{enumerate}
Then \eqref{eq:distance-positive-pre-markov} holds for every positive bounded operator, and for every positive contraction both \eqref{eq:distance-positive-pre-markov} and \eqref{eq:ess-distance-positive-pre-markov} hold with one $S$.
\end{corollary}
\begin{proof}
We show that $a$ is continuous for every positive bounded operator $T$. If $a$ is discontinuous at $y_0$, its lower semicontinuity gives $y_0\in\overline{\{y:a(y)>a(y_0)+\varepsilon\}}$ for some $\varepsilon>0$. By (ii), there is a subset $B$ of this set with $\operatorname{card}B\le\kappa$ and $y_0\in\overline B$. By \eqref{eq:regularity}, for each $y$ there are compact sets $K_{y,n}\subseteq X$ ($n\in\mathbb N$) with $\mu_y(X\setminus\bigcup_n K_{y,n})=0$. By (i), we choose a compact $F\subseteq X$ with $\mu_y(X\setminus F)=0$ for $y\in B\cup\{y_0\}$. For $f\in C_c(X,\mathbb R)$ with $0\le f\le1$ and $f|_F=1$, $(Tf)(y)=a(y)$ on $B\cup\{y_0\}$, contrary to the continuity of $Tf$. By Theorem~\ref{thm:distance-pre-markov}, we obtain both distance equalities.
\end{proof}

For $X=Y=[0,\omega_1)$ with the order topology, where $\omega_1$ is the first uncountable ordinal, $I\in\cP(X,Y)$ and (i), (ii) hold with $\kappa=\aleph_0$. Each compact subset is bounded by a countable ordinal, and each point has a countable neighborhood basis. This space is countably compact but not compact. Thus it is not paracompact by \cite{Engelking}.

The next example shows the need for the hypotheses in Theorem~\ref{thm:distance-pre-markov}. The lower bounds $N,E_0$ can be strictly less than the two distances with $\cH(X,Y)\ne\varnothing$.

\begin{example}\label{ex:distance-failure}
Let $\omega$ be the first infinite ordinal and $Z=([0,\omega_1]\times[0,\omega])\setminus\{(\omega_1,\omega)\}$ with the product of the order topologies. Put $A=\{\omega_1\}\times[0,\omega)$, $B=[0,\omega_1)\times\{\omega\}$, $Y=(Z\times\{0\})\cup(B\times[0,1])$, $U=Y\setminus(A\times\{0\})$, $V=B\times(0,1]$ and $X=Y\sqcup U\sqcup V$. Then $X,Y$ are locally compact Hausdorff spaces, and the restriction to the first copy of $Y$ belongs to $\cH(X,Y)$. For $f=(f_0,f_1,f_2)\in C_0(X)$, take $Tf=(\widetilde f_1+\widetilde f_2)/2$, where $\widetilde f_1,\widetilde f_2$ are the extensions by zero from $U,V$ to $Y$. Then $T$ is a positive contraction with $N=E_0=3/2$, but $\|T-S\|=\|T-S\|_{\ess}=2$ for every $S\in\cP(X,Y)$.
\end{example}
\begin{proof}
The set $B$ is closed in $Z$, so $Y$ is closed in $Z\times[0,1]$. The sets $U,V$ are open in $Y$, and $\overline U=Y$. Thus the extensions are in $C_0(Y)$. We have $a=(\mathbf1_U+\mathbf1_V)/2$, $a^*=(\mathbf1_Y+\mathbf1_{\overline V})/2$, and $J=1/2$. Since $D=3/2$ on the closed noncompact set $A\times\{0\}$ and $D\le3/2$ on $Y$, $N=L=E_0=3/2$.
Take $S\in\cP(X,Y)$ and $\nu_y=S^*\delta_y$. For $\beta<\omega_1$, let $U_\beta$ consist of the points $((\alpha,n),t)$ in the copy of $U$ with $\alpha>\beta$. Both $U_\beta$ and its complement are open in $X$. The function $s_\beta(y)=\nu_y(U_\beta)$ is continuous: $s_\beta$ and $1-s_\beta$ are lower semicontinuous by \eqref{eq:regularity}. For $y_n=((\omega_1,n),0)$, $n<\omega$, we choose $\beta<\omega_1$ with $s_\beta(y_n)=0$ for all $n$, since for each $n$ there are compact sets $K_j\subseteq U$ ($j\in\mathbb N$) with $\nu_{y_n}(U\setminus\bigcup_j K_j)=0$ and the first ordinals on each $K_j$ are bounded. For $\varepsilon>0$, continuity gives $\alpha_n<\omega_1$ such that $s_\beta(((\alpha,n),0))<\varepsilon$ if $\alpha_n<\alpha<\omega_1$. Let $\gamma>\max\{\beta,\sup_{n<\omega}\alpha_n\}$, $\gamma<\omega_1$. For $\gamma<\alpha<\omega_1$, continuity as $n\to\omega$ gives $s_\beta(((\alpha,\omega),0))\le\varepsilon$.

For $0<t\le1$, put $w_t=((\alpha,\omega),t)$. Let $u_t,v_t$ be its copies in $U,V$. Since $u_t\in U_\beta$, $\limsup_{t\downarrow0}\nu_{w_t}(\{u_t\})\le\varepsilon$. For $b=((\alpha,\omega),0)$, take $g\in C_c(X,\mathbb R)$ with $0\le g\le1$ and $(Sg)(b)>1-\varepsilon$ by \eqref{eq:regularity}. Since $v_t$ is outside $\operatorname{supp}g$ for small $t>0$, $\limsup_{t\downarrow0}\nu_{w_t}(\{v_t\})\le\varepsilon$. As $\mu_{w_t}=(\delta_{u_t}+\delta_{v_t})/2$, we obtain
$\|\mu_{w_t}-\nu_{w_t}\|\ge2-2\nu_{w_t}(\{u_t\})-2\nu_{w_t}(\{v_t\})$.
By \eqref{eq:operator-measures-norm} and $\varepsilon\downarrow0$, $\|T-S\|=2$.
If $K:C_0(X)\to C_0(Y)$ is compact, take a compact set $E\subseteq Y$ with $\|K^*\delta_y\|<\varepsilon$ on $Y\setminus E$ as in the proof of Theorem~\ref{thm:distance-pre-markov}. The first ordinals of the points in $E\cap(B\times[0,1])$ are bounded by a countable ordinal. We choose $\alpha$ above this ordinal and repeat the argument with $w_t\notin E$. We obtain $\|T-S-K\|\ge2-5\varepsilon$ and hence $\|T-S\|_{\ess}=2$.
\end{proof}

The next example has $\beta(T_t)=0$ but norm distance $2$ to the class of pre-Markov operators. It shows the need for the continuity condition on $a$ in the last identity of Theorem~\ref{thm:distance-pre-markov} and the pre-Markov hypothesis in Theorem~\ref{thm:nearest-semigroup}.

\begin{example}\label{ex:positive-semigroup}
Let $X_d=[0,\infty)\times\mathbb R^d$ ($d=0,1$, $\mathbb R^0=\{0\}$). For $t>0$, take the operator $T_t:C_0(X_d)\to C_0(X_d)$ given by $(T_tf)(x,z)=f(x/(1-tx),z)$ if $tx<1$ and $(T_tf)(x,z)=0$ if $tx\ge1$. Take $T_0=I$. Then $(T_t)_{t\ge0}$ is a strongly continuous semigroup of positive contractions, $\|T_t\|=1$ and $\beta(T_t)=0$. For $t>0$, $\|e_{X_d}-T_t^{**}e_{X_d}\|=1$, $\inf_{S\in\cP(X_d,X_d)}\|T_t-S\|=2$ and $\inf_{S\in\cP(X_d,X_d)}\|T_t-S\|_{\ess}=1+d$. Let $\operatorname{dom}A=\{f\in C_0(X_d):\lim_{s\downarrow0}s^{-1}(T_sf-f)\text{ exists in } C_0(X_d)\}$ and $Af=\lim_{s\downarrow0}s^{-1}(T_sf-f)$ on $\operatorname{dom}A$. If $C_c^1(X_d)$ denotes the continuously differentiable functions with compact support (with the right derivative at $x=0$), then $C_c^1(X_d)\subseteq\operatorname{dom}A$ and $Af(x,z)=x^2\partial_x f(x,z)$ for $f\in C_c^1(X_d)$.
\end{example}
\begin{proof}
For $tx<1$, $x/(1-tx)\ge x$ and $x/(1-tx)\to\infty$ as $x\uparrow1/t$. Thus $T_tf\in C_0(X_d)$. The identities $T_sT_t=T_{s+t}$ and $T_t(fg)=(T_tf)(T_tg)$ follow from the definition. For $f\in C_c(X_d)$ with $\operatorname{supp}f\subseteq[0,R]\times[-R,R]^d$, $\operatorname{supp}T_tf\subseteq[0,R]\times[-R,R]^d$ and $x/(1-tx)\to x$ uniformly on $[0,R]$ as $t\downarrow0$. By density, $\|T_tf-f\|_\infty\to0$ for every $f\in C_0(X_d)$. For $f\in C_c^1(X_d)$ and $tR<1$, we have $((T_tf)(x,z)-f(x,z))/t=\int_0^1\frac{x^2}{(1-stx)^2}\partial_x f(x/(1-stx),z)\,\mathrm ds$ on $[0,R]\times[-R,R]^d$. The integrand converges uniformly to $x^2\partial_x f(x,z)$. Hence we obtain $f\in\operatorname{dom}A$ and $Af(x,z)=x^2\partial_x f(x,z)$.

For $t>0$, $a(x,z)=\mathbf1_{[0,1/t)}(x)$ and $a^*(x,z)=\mathbf1_{[0,1/t]}(x)$. Thus $\sup D=2$, $J=1$ and $L=1+d$. By \eqref{eq:distance-positive-pre-markov}, \eqref{eq:ess-distance-positive-pre-markov} and \eqref{eq:adjoint-measure-integral}, we obtain the distances.
The function $a$ is discontinuous at $x=1/t$ and $T_t^{**}e_{X_d}\ne e_{X_d}$. In fact, $\|T_t^{**}e_{X_d}-e_{X_d}\|=1$ while the norm distance to $\cP(X_d,X_d)$ is $2$. Thus the continuity hypothesis cannot be omitted from the last conclusion of Theorem~\ref{thm:distance-pre-markov}. The zero essential norm distance in Corollary~\ref{cor:zero-essential} fails since $1-a\notin C_0(X_d)$. The pre-Markov assumption is necessary in Theorem~\ref{thm:nearest-semigroup}: $\beta(T_t)=0$, but at every $t>0$ every pre-Markov homomorphism has distance two from $T_t$. In particular, the identity and the composition operator $Hf(x,z)=f(2x,z)$ are distinct nearest pre-Markov homomorphisms. Thus the conclusion on uniqueness in Theorems~\ref{thm:near} and \ref{thm:nearest-semigroup} fails.
\end{proof}

Example~\ref{ex:positive-semigroup} shows that even for $\beta(T)=0$ the distance to pre-Markov homomorphisms may be two. Thus for positive contractions we study approximation by all bounded algebra homomorphisms. Let $\mathcal G(X,Y)$ denote the bounded algebra homomorphisms from $C_0(X)$ to $C_0(Y)$, including zero. The bilinear norm depends now on $\mu_y(X)$ and on the values of $\mu_y$ on singletons. We determine this norm and a bound for the existence of a unique nearest homomorphism.

\begin{theorem}\label{thm:contraction-hom}
Let $T:C_0(X)\to C_0(Y)$ be a positive contraction. Write $a(y)=\mu_y(X)$ and $m(y)=\sup_{x\in X}\mu_y(\{x\})$. Then
\begin{equation}\label{eq:contraction-beta}
\beta(T)=\sup_{y\in Y}\bigl[a(y)-(\max\{0,2m(y)-a(y)\})^2\bigr].
\end{equation}
If $\beta(T)<1/4$, there is a unique $H\in\mathcal G(X,Y)$ with $\|T-H\|=\min_{G\in\mathcal G(X,Y)}\|T-G\|$, and
\begin{equation}\label{eq:contraction-near}
\|T-H\|\le\frac{1-\sqrt{1-4\beta(T)}}2.
\end{equation}
The constant $1/4$ cannot be increased, and the bound cannot be reduced.
\end{theorem}
\begin{proof}
We first extend the bilinear norm equality in Lemma~\ref{lem:bilinear-norm} to measures $\mu$ with $\mu(X)=a\le1$. For such a positive Radon measure $\mu$, take $D$ as in the proof of that lemma. By the Cauchy--Schwarz inequality, $D(f)\ge0$ and $|\cB_\mu(f,g)|^2\le D(f)D(g)$. Taking $g=\overline f$ gives $\|\cB_\mu\|=\sup_{\|f\|_\infty\le1}D(f)$. By the density argument in Lemma~\ref{lem:bilinear-norm}, the supremum is unchanged when it is taken over $\{f\in L^\infty(\mu):\|f\|_{L^\infty}\le1\}$. The coefficient $\mu(E_j)(1-\mu(E_j))$ in that proof is nonnegative when $a\le1$. Thus we may take $|f|=1$, giving $\|\cB_\mu\|=a-\inf_{|u|=1}|\mu(u)|^2$. For $a>0$, by the argument for $\mu/a$ in that lemma, we obtain $\inf_{|u|=1}|\mu(u)|=\max\{0,2m(\mu)-a\}$. For $a=0$, $\cB_\mu=0$. We use this equality for $\mu_y$ to obtain \eqref{eq:contraction-beta}.

Let $b=\beta(T)<1/4$ and $\varepsilon=(1-\sqrt{1-4b})/2<1/2$. Then $b=\varepsilon(1-\varepsilon)$. Since $a(y)-(\max\{0,2m(y)-a(y)\})^2$ is at least $a(y)-a(y)^2$, each $a(y)$ lies in $[0,\varepsilon]\cup[1-\varepsilon,1]$. If $a(y)\le\varepsilon$, set $\chi_y=0$. Otherwise, by \eqref{eq:contraction-beta}, $2m(y)-a(y)\ge\sqrt{a(y)-b}\ge1-\varepsilon$. In this case there is a unique point $h(y)$ with $\mu_y(\{h(y)\})=m(y)\ge1-\varepsilon>1/2$; put $\chi_y=\delta_{h(y)}$. We have
$\|\mu_y-\chi_y\|\le\varepsilon$ in both cases, since in the second case $\|\mu_y-\delta_{h(y)}\|=1+a(y)-2m(y)$.

We take $D=\{y:a(y)\ge1-\varepsilon\}=\{y:a(y)>1/2\}$, which is open by lower semicontinuity of $a$. For $y\in D$, $\mu_y(\{h(y)\})>1/2$ and $\mu_y(X)\le1$. As in the proof after \eqref{eq:atom-map}, we obtain continuity of $h$ on $D$. Define $(Hf)(y)=\chi_y(f)$ for $f\in C_0(X)$. At $y_0\notin D$, for $f\in C_c(X)$ choose $g\in C_c(X,\mathbb R)$ with $0\le g\le1$, $g|_{\operatorname{supp}f}=1$. Since $(Tg)(y_0)\le\varepsilon<1/2$, the inequality $Tg<1/2$ holds on a neighborhood of $y_0$. There $Hf=0$, as $\mu_y(\{h(y)\})>1/2$ for $y\in D$. By density of $C_c(X)$ and $\|Hf\|_\infty\le\|f\|_\infty$, $Hf$ is continuous for every $f\in C_0(X)$. For $f\in C_c(X)$, $\{y:|Hf(y)|\ge\eta\}\subseteq\{y:(Tg)(y)\ge1/2\}$ for $\eta>0$; the latter is compact. Density gives $Hf\in C_0(Y)$ for every $f\in C_0(X)$. Since each $\chi_y$ is multiplicative, we have $H\in\mathcal G(X,Y)$ and obtain $\|T-H\|\le\varepsilon$ by \eqref{eq:operator-measures-norm}.

A nonzero bounded multiplicative functional $\chi$ on $C_0(X)$ equals $\delta_x$ for some $x\in X$. To see this, for $f\ge0$ suppose $\lambda=\chi(f)\notin[0,\|f\|_\infty]$. The function $g=f/(\lambda-f)$ belongs to $C_0(X)$ and $\lambda g-fg=f$. From multiplicativity of $\chi$ we obtain $0=\lambda$, a contradiction. Hence $\chi\ge0$. The support proof for \eqref{eq:hom-class} gives $\chi=c\delta_x$, $c>0$, and multiplicativity gives $c^2=c$. For distinct $H,G\in\mathcal G(X,Y)$, the functionals $H^*\delta_y$ and $G^*\delta_y$ are distinct elements of $\{0\}\cup\{\delta_x:x\in X\}$ for some $y$. Thus $\|H-G\|\ge1$. For $G\ne H$, $\|T-G\|\ge1-\varepsilon>\varepsilon\ge\|T-H\|$. We conclude that $H$ is the unique nearest element.

To show that the two constants cannot be improved, we take $X=Y=\{0\}$ and $T=cI$, $0<c\le1/2$. Then $\beta(T)=c(1-c)$, the two homomorphisms are $0,I$, and $\operatorname{dist}(T,\mathcal G(X,Y))=c$. For $c<1/2$ the bound in \eqref{eq:contraction-near} is equality, and for $c=1/2$ both homomorphisms are at distance $1/2$ from $T$.
\end{proof}

A strongly continuous semigroup $(T_t)_{t\ge0}$ on $C_0(X)$ satisfies $T_0=I$, $T_{s+t}=T_sT_t$ and $\|T_tf-f\|_\infty\to0$ as $t\downarrow0$ for each $f\in C_0(X)$.

In Theorem~\ref{thm:near} we obtained the nearest homomorphism for a fixed operator. For a strongly continuous semigroup we study the semigroup identity for the nearest homomorphisms and their strong continuity. The condition $\beta(T_t)<1$ implies the pointwise condition on the measures below.

\begin{theorem}\label{thm:nearest-semigroup}
Let $(T_t)_{t\ge0}$ be a strongly continuous semigroup of pre-Markov operators on $C_0(X)$. Suppose that for some $t_0>0$ and every $t\in[0,t_0]$, $y\in X$, there is $x\in X$ with $(T_t^*\delta_y)(\{x\})>1/2$. Then each $T_t$ has a unique nearest member $H_t$ of $\cH(X,X)$ on $[0,t_0]$. For $s,t\ge0$, $s+t\le t_0$, $H_{s+t}=H_sH_t$. The family $(H_t)_{0\le t\le t_0}$ extends uniquely to a strongly continuous semigroup of pre-Markov algebra homomorphisms. In particular, these conclusions hold if $\beta(T_t)<1$ for every $t\in[0,t_0]$.
\end{theorem}
\begin{proof}
We write $\mu_{t,y}=T_t^*\delta_y$ and take $h_t(y)$ such that $\mu_{t,y}(\{h_t(y)\})>1/2$. By the argument after \eqref{eq:atom-map}, $h_t$ is continuous and proper. For $H_tf=f\circ h_t$, we obtain $\|T_t-H_t\|\le1$ by \eqref{eq:norm-h}. For every $G\in\cH(X,X)\setminus\{H_t\}$, its map differs from $h_t$ at some $y\in X$, so $\|T_t-G\|>1$.

We show that $t\mapsto h_t(y)$ is continuous for each $y$. For $a\in[0,t_0]$ and an open neighborhood $V$ of $h_a(y)$, take $f\in C_c(X,\mathbb R)$ with $0\le f\le1$, $f(h_a(y))=1$ and $\operatorname{supp}f\subseteq V$. Since $(T_af)(y)>1/2$, strong continuity gives $(T_tf)(y)>1/2$ for $t$ in an open neighborhood of $a$ in $[0,t_0]$. Thus $h_t(y)\in V$.
Fix $a<t_0$ and $y\in X$. Put $z=h_a(y)$, $b=\mu_{a,y}(\{z\})$ and $\lambda=\mu_{a,y}-b\delta_z$. For $a+u\le t_0$, the semigroup identity gives $\mu_{a+u,y}=b\mu_{u,z}+T_u^*\lambda$. If $b=1$, then $h_{a+u}(y)=h_u(z)$. Suppose $b<1$. Since $\lambda(\{z\})=0$, by \eqref{eq:regularity} we choose $g\in C_c(X,\mathbb R)$ with $0\le g\le1$, $g=1$ on an open neighborhood of $z$ and $\lambda(g)<(1-b)/2$. For all sufficiently small $u\ge0$, $a+u\le t_0$, we have $g(h_{a+u}(y))=1$ and $\lambda(T_ug)<(1-b)/2$. Hence
$1/2<\mu_{a+u,y}(\{h_{a+u}(y)\})\le b\mu_{u,z}(\{h_{a+u}(y)\})+\lambda(T_ug)$.
We obtain $\mu_{u,z}(\{h_{a+u}(y)\})>1/2$, so $h_{a+u}(y)=h_u(h_a(y))$ for all sufficiently small $u\ge0$.

For $s<t_0$ and $y\in X$, put $E=\{v\in[0,t_0-s]:h_{s+v}(y)=h_v(h_s(y))\}$. The set $E$ is closed and $0\in E$. If $v\in E$, $v<t_0-s$, we use the preceding identity at $(s+v,y)$ and $(v,h_s(y))$. For all sufficiently small $u\ge0$,
$h_{s+v+u}(y)=h_u(h_{s+v}(y))=h_u(h_v(h_s(y)))=h_{v+u}(h_s(y))$.
Thus $[v,v+\varepsilon]\subseteq E$ for some $\varepsilon>0$. By closedness, $\sup\{v\in[0,t_0-s]:[0,v]\subseteq E\}=t_0-s$. Hence we obtain $H_{s+t}=H_sH_t$ when $s+t\le t_0$.
For $f\in C_0(X)$, $y\in X$ and $0\le t\le t_0$,
$\tfrac12 |(H_tf)(y)-f(y)|^2\le\int_X|f(x)-f(y)|^2\,\mathrm d\mu_{t,y}(x)$.
The right side is $T_t(|f|^2)(y)-2\operatorname{Re}(\overline{f(y)}(T_tf)(y))+|f(y)|^2$. Its supremum over $y$ tends to zero by strong continuity of $T_t$ and $\mu_{t,y}(X)=1$. Thus we obtain $\|H_tf-f\|_\infty\to0$ as $t\downarrow0$.
For $t\ge0$, we choose $n\in\mathbb N$ with $t/n\le t_0$ and define $\widetilde H_t=(H_{t/n})^n$. If $m$ is another such integer, the local semigroup identity gives $H_{t/n}=(H_{t/(mn)})^m$ and $H_{t/m}=(H_{t/(mn)})^n$. Thus the definition is independent of $n$ and $\widetilde H_t=H_t$ for $t\le t_0$. For $s,t\ge0$, take $n$ with $(s+t)/n\le t_0$. We have $H_{(s+t)/n}=H_{s/n}H_{t/n}=H_{t/n}H_{s/n}$, and hence $(H_{(s+t)/n})^n=(H_{s/n})^n(H_{t/n})^n$. Thus $\widetilde H_{s+t}=\widetilde H_s\widetilde H_t$. Each $\widetilde H_t$ is a pre-Markov algebra homomorphism, and $\widetilde H_0=I$. Strong continuity at zero and the semigroup law imply strong continuity for every $t\ge0$. Any semigroup extension must satisfy $\widetilde H_t=(H_{t/n})^n$. We obtain uniqueness. The conclusion about nearest homomorphisms is restricted to $[0,t_0]$. By Theorem~\ref{thm:near} and its proof, $\beta(T_t)<1$ implies the stated condition on $\mu_{t,y}$.
\end{proof}

The next example has $\beta(T_t)>0$ for all $t>0$, but its semigroup of nearest homomorphisms is constant.

\begin{example}\label{ex:two-state-semigroup}
Let $X=\{0,1\}$ and $(Pf)(i)=(f(0)+f(1))/2$ for $i=0,1$. Take $T_t=P+e^{-t}(I-P)$, $t\ge0$. Since $P^2=P$, this is a strongly continuous semigroup of pre-Markov operators. By Lemma~\ref{lem:bilinear-norm}, $\beta(T_t)=1-e^{-2t}$. Since $(T_t^*\delta_i)(\{i\})=(1+e^{-t})/2>1/2$ for $i=0,1$, Theorem~\ref{thm:near} gives $H_{T_t}=I$ for every $t\ge0$. The hypothesis of Theorem~\ref{thm:nearest-semigroup} holds for every $t_0>0$. Thus $\widetilde H_t=I$ for all $t\ge0$.
\end{example}

Example~\ref{ex:positive-semigroup} has multiplicative operators but does not consist of pre-Markov operators. In Example~\ref{ex:two-state-semigroup}, $T_t\ne I$ for $t>0$ but $H_{T_t}=I$ for every $t\ge0$. Thus the semigroup of nearest homomorphisms can be constant, but the initial semigroup need not be constant.

The results above give norm and essential norm distance equalities under different hypotheses. We consider questions about the existence of one operator giving both distances and the topological hypotheses for the existence of nearest operators.

\section{Questions}
\begin{enumerate}
\item Suppose $Y$ is normal and $\cP(X,Y)\ne\varnothing$. Does \eqref{eq:distance-positive-pre-markov} hold for every positive contraction $T:C_0(X)\to C_0(Y)$? By Theorem~\ref{thm:distance-pre-markov}, a positive answer gives \eqref{eq:ess-distance-positive-pre-markov} with the same $S$.
\item Under the hypotheses of Theorem~\ref{thm:distance-pre-markov}, suppose $\|T\|>1$. Is there $S\in\cP(X,Y)$ with $\|T-S\|=N$ and $\|T-S\|_{\ess}=\inf_{P\in\cP(X,Y)}\|T-P\|_{\ess}$? Theorem~\ref{thm:weighted-distance} gives both equalities for $T=wH_h$ with $H_h\in\cH(X,Y)$.
\item For $T\in\cP_{<1}$ and $0<r\le1$, is $\|T-Q_r(T)\|_{\mathrm{ess}}=\inf_{S\in\cA_r}\|T-S\|_{\mathrm{ess}}$? In particular, does the nearest homomorphism $H_T=Q_1(T)$ give the least essential norm distance to $\cH(X,Y)$?
\item Suppose $Y$ has a basis of compact open sets. Let $T\in\cP(X,Y)$ and $H_h$ be a nearest member of $\cH(X,Y)$ with $m_h(T)>0$ and $\cH(X,Y)\setminus\{H_h\}\ne\varnothing$. For $B_h,D_t(h)$ as in Theorem~\ref{thm:second-distance-ed}, take $s_h=\min\{m_h(T),B_h\}$. For which such spaces $Y$ do \eqref{eq:second-distance-ed} and the condition for a minimum in that theorem hold for every $X,T,H_h$ as above? If the isolated points of $Y$ are dense, both conclusions hold: for $0<t\le m_h(T)$ with $\operatorname{int}D_t(h)\ne\varnothing$, choose an isolated point $y$ in this interior and replace $h(y)$ by a point $x\ne h(y)$ with $\mu_y(\{x\})\ge t$.
\end{enumerate}

\section*{Declarations}
\noindent\textbf{Funding.} The authors received no funding for this work.\par
\noindent\textbf{Competing interests.} The authors declare no competing interests.\par
\noindent\textbf{Author contributions.} All authors contributed to the manuscript and approved its final version.\par
\noindent\textbf{Availability of research materials.} Not applicable.\par

\end{document}